\documentclass[11pt,letterpaper]{amsart}

\usepackage[T1]{fontenc}
\usepackage{lmodern}
\usepackage{hyperref}
\usepackage{cleveref}
\usepackage{etex}
\usepackage[shortlabels]{enumitem}
\usepackage{amsmath}
\usepackage{amsxtra}
\usepackage{amscd}
\usepackage{amsthm}
\usepackage{aliascnt}
\usepackage{amsfonts}
\usepackage{amssymb}
\usepackage{mathabx}
\usepackage{eucal}
\usepackage[all]{xy}
\usepackage{graphicx}
\usepackage{tikz-cd}
\usepackage{mathrsfs}
\usepackage{subfiles}
\usepackage{mathpazo}
\usepackage[colorinlistoftodos, textsize=tiny]{todonotes}
\usepackage{morefloats}
\usepackage{pdfpages}
\usepackage[utf8]{inputenc}
\usepackage{epigraph}
\usepackage{csquotes}
\usepackage[margin=1in]{geometry}
\usepackage{adjustbox}
\usepackage{scalerel}
\usepackage{stackengine}
\usepackage{stmaryrd}
\usepackage{amssymb}
\usepackage{comment}

\stackMath
\newcommand\reallywidehat[1]{%
\savestack{\tmpbox}{\stretchto{%
  \scaleto{%
    \scalerel*[\widthof{\ensuremath{#1}}]{\kern-.6pt\bigwedge\kern-.6pt}%
    {\rule[-\textheight/2]{1ex}{\textheight}}%WIDTH-LIMITED BIG WEDGE
  }{\textheight}% 
}{0.5ex}}%
\stackon[1pt]{#1}{\tmpbox}%
}
\usepackage[nointegrals]{wasysym}

\newcommand{\hexsub}{\text{\hexagon}}
\newcommand{\sqbig}{\scalebox{1.7}{$\scriptstyle\square$}}

\graphicspath{ {images/} }

\RequirePackage{color}
\definecolor{myred}{rgb}{0.75,0,0}
\definecolor{mygreen}{rgb}{0,0.5,0}
\definecolor{myblue}{rgb}{0,0,0.65}

\usepackage{color}

\usepackage{tikz-cd}
\usepackage{pgfplots}
\pgfplotsset{compat=1.18} 

\usepackage{hyperref}
\hypersetup{citecolor=blue}
\usepackage{tikz}
\usetikzlibrary{matrix,arrows,decorations.pathmorphing}

\theoremstyle{plain}
\newtheorem{theorem}{Theorem}[subsection]

\newaliascnt{speculation}{theorem}
\newtheorem{speculation}[speculation]{Speculation}
\aliascntresetthe{speculation}
\newaliascnt{recipe}{theorem}
\newtheorem{recipe}[recipe]{Recipe}
\aliascntresetthe{recipe}
\newaliascnt{slogan}{theorem}

\aliascntresetthe{slogan}
\newaliascnt{proposition}{theorem}
\newtheorem{proposition}[proposition]{Proposition}
\aliascntresetthe{proposition}
\newaliascnt{lemma}{theorem}
\newtheorem{lemma}[lemma]{Lemma}
\aliascntresetthe{lemma}
\newaliascnt{condition}{theorem}

\aliascntresetthe{condition}
\newaliascnt{corollary}{theorem}
\newtheorem{corollary}[corollary]{Corollary}
\aliascntresetthe{corollary}
\newaliascnt{situation}{theorem}

\aliascntresetthe{situation}
\newaliascnt{problem}{theorem}

\aliascntresetthe{problem}

\theoremstyle{definition}
\newaliascnt{definition}{theorem}
\newtheorem{definition}[definition]{Definition}
\aliascntresetthe{definition}
\newaliascnt{claim}{theorem}
\newtheorem{claim}[claim]{Claim}
\aliascntresetthe{claim}
\newaliascnt{remark}{theorem}
\newtheorem{remark}[remark]{Remark}
\aliascntresetthe{remark}
\newaliascnt{construction}{theorem}
\newtheorem{construction}[construction]{Construction}
\aliascntresetthe{construction}
\newaliascnt{example}{theorem}

\aliascntresetthe{example}
\newaliascnt{exercise}{theorem}

\aliascntresetthe{exercise}
\newaliascnt{counterexample}{theorem}

\aliascntresetthe{counterexample}
\newaliascnt{convention}{theorem}

\aliascntresetthe{convention}
\newaliascnt{question}{theorem}

\aliascntresetthe{question}
\newaliascnt{conjecture}{theorem}
\newtheorem{conjecture}[conjecture]{Conjecture}
\aliascntresetthe{conjecture}
\newaliascnt{goal}{theorem}

\aliascntresetthe{goal}
\newaliascnt{warn}{theorem}

\aliascntresetthe{warn}
\newaliascnt{fact}{theorem}

\aliascntresetthe{fact}

\theoremstyle{remark}
\newaliascnt{notation}{theorem}

\aliascntresetthe{notation}
\numberwithin{equation}{subsection}
\newcommand\nc{\newcommand}
\nc\on{\operatorname}
\nc\renc{\renewcommand}

\usepackage{booktabs}

\usepackage{comment}
\nc\mf\mathfrak
\nc\mc\mathcal
\nc\mb\mathbb
\nc\msf\mathsf
\nc\mscr\mathscr
\newcommand{\univ}{\on{univ}}
\newcommand{\unif}{\on{unif}}

\newcommand\dR{\on{dR}}
\newcommand\Dol{\on{Dol}}

\newcommand{\inq}{\overset{?}{\in}}
\newcommand{\eqq}{\overset{?}{=}}

\newcommand\KS{\on{KS}}

\newcommand{\Fr}{\mathrm Fr}
\newcommand{\Hitch}{\mathrm{Hitch}}

\newcommand{\C}{\mathbb C}
\newcommand{\Q}{\mathbb Q}
\newcommand{\R}{\mathbb R}
\newcommand{\PP}{\mathbb P}
\newcommand{\M}{\mathcal M}

\newcommand{\Des}{\operatorname{Des}}

\newcommand{\GL}{\mathrm{GL}_2^+(\R)}
\newcommand{\SL}{\mathrm{SL}_2}
\newcommand{\PSL}{\mathrm{PSL}_2}
\DeclareMathOperator{\Hom}{Hom}
\DeclareMathOperator{\Stab}{Stab}
\DeclareMathOperator{\Jac}{Jac}
\DeclareMathOperator{\divisor}{div}

\DeclareMathOperator{\ctrl}{ctrl}

\newcommand\reg{\mathrm{reg}}
\newcommand{\PGL}{\mathrm{PGL}}

\DeclareMathOperator\spec{\text{Spec}}

\newcommand*{\shom}{\mathscr{H}\kern -.5pt om}
\newcommand*{\stor}{\mathscr{T}\kern -.5pt or}
\newcommand*{\sext}{\mathscr{E}\kern -.5pt xt}

\makeatletter
\providecommand\@dotsep{5}
\renewcommand{\listoftodos}[1][\@todonotes@todolistname]{%
\@starttoc{tdo}{#1}}
\makeatother

\makeatletter
\newcommand{\customlabel}[2]{\protected@write \@auxout {}{\string \newlabel {#1}{{#2}{\thepage}{#2}{#1}{}} }\hypertarget{#1}{#2}}

\DeclareMathOperator{\face}{face}
\DeclareMathOperator\id{id}

\renewcommand\hom{\mathrm{Hom}}

\DeclareMathOperator\ord{ord}

\DeclareMathOperator\pic{Pic}

\DeclareMathOperator\codim{codim}

\DeclareMathOperator\spin{Spin}

\renewcommand\u{\mathrm{U}}

\DeclareMathOperator\Sym{Sym}
\DeclareMathOperator\s{s}

\newcommand{\dm}{\mathord{\scalerel*{\diamond}{\hexagon}}}
\newcommand{\dmd}{\dm}

\usepackage[nointegrals]{wasysym}

\usepackage{amsmath,booktabs,tabularx}
\usepackage{amssymb, graphicx}
\newcommand{\acts}{\mathrel{\reflectbox{$\righttoleftarrow$}}}

\usetikzlibrary{arrows.meta,decorations.markings}

\DeclareFontFamily{U}{wncy}{}
\DeclareFontShape{U}{wncy}{m}{n}{<->wncyr10}{}
\DeclareSymbolFont{mcy}{U}{wncy}{m}{n}
\DeclareMathSymbol{\Sha}{\mathord}{mcy}{"58}

\def\listtodoname{List of Todos}
\def\listoftodos{\@starttoc{tdo}\listtodoname}

\title{Invariant subvarieties, reflection groups, and non-abelian Hodge theory}

\author{Yeuk Hay Joshua Lam}

\usepackage{microtype}

\begin{document}

\begin{abstract} 
We construct two new invariant subvarieties for the $\GL$-action on strata of abelian differentials, which are related to  the reflection groups  $W(F_4)$ and $W(H_3)$ respectively.
As a result, we obtain an algebraic surface, which we call the \emph{Desboves locus}, inside $\mscr M_{3, 4}$ which is totally geodesic for the Teichm\"uller metric,  contains a dense set of new primitive Teichm\"uller curves, and whose universal cover is not isomorphic to any Teichm\"uller space; it is analogous to the flex locus in $\mscr M_{1,3}$ discovered by McMullen--Mukamel--Wright, which is related to the reflection group $W(G_2)$.  The $H_3$ invariant subvariety is conjecturally the one found experimentally by Delecroix--R\"uth. In the Desboves case, we find a hexagonal polygonal billiard tables with optimal dynamics, and we show that it is the unique billiard giving rise to a Teichm\"uller curve in this invariant subvariety. Using this billiard, we find a new series of explicit Teichm\"uller curves.

Our motivations come from non-abelian Hodge theory. Indeed,  we conjecture that the flex and Desboves loci are loci where the character variety contains extra \emph{motivic subvarieties}, or, more concretely, extra \emph{non-abelian  Hodge cycles}. This has  consequences on the bi-algebraicity and the Weil--Petersson geometry of the flex and Desboves loci: for example,  the flex and Desboves loci are conjecturally the first Weil--Petersson totally geodesic subvarieties which do not come from a covering construction.
We provide numerical evidence for these conjectures. We speculate that the flex and Desboves loci, along with their many remarkable properties, fit into a general class of invariant subvarieties. Finally, we state several conjectures on general non-abelian Hodge cycles. 
\end{abstract}

\maketitle

\setcounter{tocdepth}{1}
\tableofcontents

\section{Introduction}\label{sec:intro}
We study the $\GL$-action on the moduli spaces of abelian and quadratic differentials, and construct new examples of orbit closures of this action. While the relationship between such orbit closures and Hodge theory has been investigated extensively, we will draw a connection instead to \emph{non-abelian Hodge theory}. Perhaps one slogan for the current work is: \emph{(a class of) orbit closures for this $\GL$-action  cut out loci in $\mscr M_{g,n}$ with extra non-abelian Hodge cycles in non-abelian cohomologies,} and moreover such non-abelian Hodge cycles should be realizations of \emph{motivic subvarieties}. Conversely, this viewpoint on orbit closures could possibly lead to new examples, as it did here. See \autoref{tab:non-abelian-analogies} for a summary of the analogies between motives and non-abelian motives, and how the $\GL$-orbit closures show up.
\subsection{Strata and the $\GL$-action}
Let $\mscr M_{g,n}$ denote the moduli space of genus $g$ curves with $n$ marked points, and $Q\mscr M_{g,n}$ its cotangent bundle  with its zero section removed. In other words, it parametrizes $(\Sigma, D, q)$ where $(\Sigma, D)$ is a smooth projective genus $g$ curve with $n$ marked points $D=P_1+\cdots+ P_n$, and $q$ a non-zero quadratic differential with at worst a simple pole at each $P_i$. 
For a tuple of integers $(\kappa_1, \cdots, \kappa_s)$ we write
\[
Q\mscr{M}_{g,n}(\kappa)\subset Q\mscr M_{g,n}
\]
for those $(\Sigma, D, q)$ for which the zeroes and poles of $q$ are given by the $\kappa_i$'s: see \autoref{section: recall-strata} for the precise definition. For example, $\Omega\mscr M_{1,3}(-1^3 1^3)$ parametrizes genus one curves with three marked points $P_{1,2,3}$, and  $q$  with at worst simple poles at the $P_i$'s, and three simple zeroes elsewhere. In the case $\kappa_i=-1$ for each $i=1, \cdots, n$, we often drop these from the notation, so for example $Q\mscr M_{1,3}(1^3)$ also denotes the space just discussed.

Similarly, for a tuple $\kappa=(\kappa_i)_i$ of positive integers, we write $\Omega\mscr{M}_g(\kappa)$ for the moduli space of pairs $(\Sigma, \omega)$ of a genus $g$ curve $\Sigma$, equipped with a holomorphic differential $\omega$ with zeroes of orders $\kappa_i$. Both flavors of these moduli spaces are  referred to as \emph{strata}, while pairs $(\Sigma, \omega)$ are often called \emph{translation surfaces}. There is a remarkable action of $\mathrm{GL}_2^+(\mb R)$ on each of these moduli spaces, by acting on the periods of the differentials, and which is therefore very transcendental in nature. This action was  first studied for their applications to other dynamical systems, for example to interval exchange transformations by Masur \cite{Masur} and Veech \cite{Veech}, and to polygonal billiards \cite{kerckhoff1986ergodicity}. However, it was soon realized that this $\GL$-action has remarkable algebraic and arithmetic properties, through works of McMullen \cite{mcmullen2003billiards}, M\"oller \cite{moller2006variations}, Eskin--Mirzakhani \cite{Eskin-Mirzakhani-invariant-stationary-measure}, Eskin--Mirzakhani--Mohammadi \cite{Eskin-Mirzakhani-Mohammadi},  Filip \cite{Filip}, and many others. This culminated in the amazing theorem that the $\GL$-orbit closures are in fact algebraic subvarieties of the strata, defined over $\overline{\mb Q}$: we refer to such a subvariety as an \emph{invariant subvariety}, and in the literature it is sometimes also referred to as an \emph{affine invariant manifold}. The smallest possible  dimension for an invariant subvariety in $Q\mscr M_{g,n}(\kappa)$ or $\Omega\mscr M_{g,n}(\kappa)$  is two, and we call  the image of such an invariant subvariety  under the projection map to $\mscr M_{g,n}$, necessarily of dimension one, a \emph{Teichm\"uller curve}; these were intensively studied before the advent of higher dimensional invariant subvarieties, and again have many remarkable properties.  Invariant subvarieties also come with a numerical invariant known as its \emph{rank}: roughly, it measures how many
\emph{absolute periods} can vary independently on the invariant subvariety.

\subsection{Main results}
We now state our first result:
\begin{theorem}\label{thm:F4}
    There is a primitive invariant subvariety $\mc{N}_{F4}$ of $Q\mscr{M}_{3,4}(1^{12})$, of complex dimension four and rank two. Its projection to $\mscr{M}_{3,4}$ is a subvariety $\Des$ which is totally geodesic for the Teichm\"uller metric. If $\mscr T_{\Des}\subset\mscr T_{3,4}$ denotes any component of its pullback to the Teichm\"uller space, then $\mscr T_{\Des}$ is not isomorphic to any traditional Teichm\"uller space $\mscr T_{g', n'}$.

    The orientation double cover of $\mc{N}_{F4}$ is an invariant subvariety 
    \[
    \widetilde{\mc{N}}_{F4} \subset \Omega \mscr{M}_{13}(2^{12})
    \]
 in a genus 13 stratum of abelian differentials, and      is moreover defined over $\mb Q$ in period coordinates.
\end{theorem}
Here a translation surface $(X, \omega)$  is said to be \emph{primitive} if $\omega$  cannot be written as $\pi^*\omega'$  for a map $\pi$ of degree $>1$, and we define primitivity similarly for a surface with quadratic differential $(A, q)$; an invariant subvariety in $Q\mscr M_{g,n}$ or $\Omega \mscr M_{g,n}$ is said to be primitive if its generic point is.

\subsection*{\textbf{Context}} Due to their necessarily rigid nature, non-trivial, primitive, invariant subvarieties are rather hard to come by. Around ten years ago, McMullen--Mukamel--Wright found an example of a new  invariant subvariety, which they call the \emph{gothic locus}, of dimension four inside  $Q\mscr M_{1,3}(1^3)$. Miraculously, the gothic  invariant subvariety is even more special than the usual invariant subvariety: its projection to $\mscr M_{1,3}$ is an algebraic surface which contains a dense set of Teichm\"uller curves, and which is totally geodesic for the Teichm\"uller metric: these are sometimes referred to as \textbf{Teichm\"uller surfaces}. The latter condition suggests that this subvariety of $\mscr M_{1,3}$ should be thought of as some kind of exotic moduli space, and its universal cover as an exotic Teichm\"uller space: see the recent work \cite{arana-herrera-wright} of Arana-Herrera--Wright where this viewpoint is expounded upon, as well as  for new results in this direction. Subsequently, six more examples of invariant subvarieties were found by \cite{EMMW} %(five in Table 1 (excluding the case of $G_{1119}$, and one more in Theorem 1.6 of loc.cit.),  
three of which %(the cases $(1,1,2,12), (1,2,2, 15)$ in Table 1 of loc.cit.) 
again give rise to totally geodesic subvarieties of certain $\mscr M_{g,n}$, and one of which %($(1,1,2,8)$ 
contains a dense set of primitive Teichm\"uller curves. Of all these examples, only the  original McMullen--Mukamel--Wright example has both properties.
We summarize  these properties in \autoref{figure: venn-emmw-desboves} below. 

To sum up, \autoref{thm:F4} gives a new invariant subvariety that is very analogous to the McMullen--Mukamel--Wright one, satisfying all the same properties described above. The density of Teichm\"uller curves is an immediate consequence of  Eskin--Filip--Wright \cite[Theorem 1.7, Lemma 6.2]{EFW}, which we now record. As the authors of loc.cit. remark, this phenomenon was observed by McMullen in \cite[Thm. 7.2]{mcmullen2003billiards}.
\begin{corollary}\label{cor:curves}
The subvariety $\widetilde{\mc{N}}_{F4}$ contains a dense set of  primitive, non-arithmetic, Teichm\"uller curves.
\end{corollary}

As indicated by the notation, the invariant subvarieties $\mc N_{F_4}, \widetilde{\mc N}_{F4}$ are intimately related to the exceptional group $F_4$, and in particular to its root system. It turns out that it is the interpretation of the Weyl group $W(F_4)$ as a reflection group that is crucial: indeed, many known invariant subvarieties come with a reflection group!  For example, the reflection group associated with the flex locus of McMullen--Mukamel--Wright  is associated with $W(G_2)$, while the examples in the work of Eskin--McMullen--Mukamel--Wright \cite{EMMW} have attached dihedral groups; note that the flex locus example is contained in \cite{EMMW}, and indeed $W(G_2)$ is isomorphic to the dihedral group  $D_{12}$ with twleve elements. See \autoref{tab:reflection-group-constructions} for details on this.

One can then try to look at reflection groups which are not Weyl groups. It  turns out the case of $W(H_3)$, the reflection group associated with a dodecahedron, gives another invariant subvariety. 

\begin{theorem}\label{thm:h3}
    There exists an invariant subvariety $\mc{N}_{H3}\subset Q\mscr{M}_{4}(11,1)$ of complex dimension four, rank two, and  relative dimension zero. Its square root double cover is an invariant subvariety of $\Omega \mscr{M}_8(12, 2)$, defined over $\mb{Q}(\sqrt 5)$ in period coordinates.
\end{theorem}
\begin{remark}
By looking at unfoldings of triangles and quadrilaterals, Delecroix--R\"uth \cite{DR} found experimentally  invariant subvarieties in precisely the strata in \autoref{thm:h3}; they proved that the field of definition (in period coordinates) of such an invariant subvariety must be either $\mb Q$ or $\mb Q(\sqrt 5)$. 
We expect that the examples in \autoref{thm:h3} are exactly the ones found by Delecroix--R\"uth: indeed we found this example by trying to match the numerical data  in \cite{DR}.   However, we have not yet been able to verify this. Our example  has field of definition $\mb Q(\sqrt 5)$; note that this is the trace field of the reflection group $W(H_3)$: this is a pattern that occurs throughout.
\end{remark}
\begin{figure}[htbp]
  \centering
  % Input this file in the document body. The preamble needs \usepackage{tikz}.
% The density condition includes arithmetic Teichmuller curves.
\begin{tikzpicture}[
  every node/.style={align=center, inner sep=0pt, text=black},
  set heading/.style={font=\bfseries\fontsize{12}{14}\selectfont},
  entry/.style={font=\fontsize{13}{15}\selectfont},
  detail/.style={font=\fontsize{10}{12}\selectfont},
  shared entry/.style={font=\bfseries\fontsize{15}{17}\selectfont}
]
  \draw[black, line width=0.7pt] (-2.4,0) ellipse [x radius=4.7, y radius=2.76];
  \draw[black, line width=0.7pt] ( 2.4,0) ellipse [x radius=4.7, y radius=2.76];

  \node[set heading] at (-3.76,1.56) {Totally geodesic \\image in $\mscr M_{g,n}$};
  \node[set heading] at ( 3.85,1.56) {Dense set of\\Teichm\"uller curves};

  % Left bubble only
  \node[entry]  at (-3.97, 0.43) {$(1,1,2,12)$};
  \node[detail] at (-3.97,-0.02) {$F_{8,4}\subset\mscr M_{1,4}$};
  \node[entry]  at (-3.97,-0.90) {$(1,2,2,15)$};
  \node[detail] at (-3.97,-1.35) {$F_{10,5}\subset\mscr M_{2,1}$};

  % Intersection
  \node[shared entry] at (0, 0.88) {Flex};
  \node[detail]       at (0, 0.45) {$(1,1,1,9)$};
  \node[detail]       at (0, 0.07) {$F_{6,3}\subset\mathcal M_{1,3}$};
  \node[detail]       at (0, -0.2)
  {Gothic series};
  \node[shared entry] at (0,-0.78) {Desboves};
  \node[detail]       at (0,-1.22) {$\mathrm{Des}\subset\mathcal M_{3,4}$};
  \node[detail]       at (0,-1.52)
  {Corona series};

  % Right bubble only
  \node[entry]  at (3.97, 0.43) {$(1,1,2,8)$};
  \node[detail] at (3.97,-0.02) {Arabesque series};
  \node[entry]  at (4.39,-0.90) {$(1,1,2,2,12)$-pentagon};
  \node[detail] at (3.97,-1.35) {};
  \node[detail] at (4.25,-1.35) {\textit{arithmetic Teichm\"uller curves}};

  \node at (0,-3.4)
    {\textbf{Neither property}\qquad $(1,1,1,7),$\qquad $(1,2,2,11),$ \qquad $\mc N_{H3}$.};
\label{figure: venn-emmw-desboves}
\end{tikzpicture}
  \caption{Total geodesicity and abundance of Teichmüller curves for the EMMW invariant subvarieties  and those given by \Cref{thm:F4,thm:h3}. The labels such as $(1,1,2,12)$ are as in \cite[Table 1]{EMMW}}
  \label{figure: venn-emmw-desboves}
\end{figure}
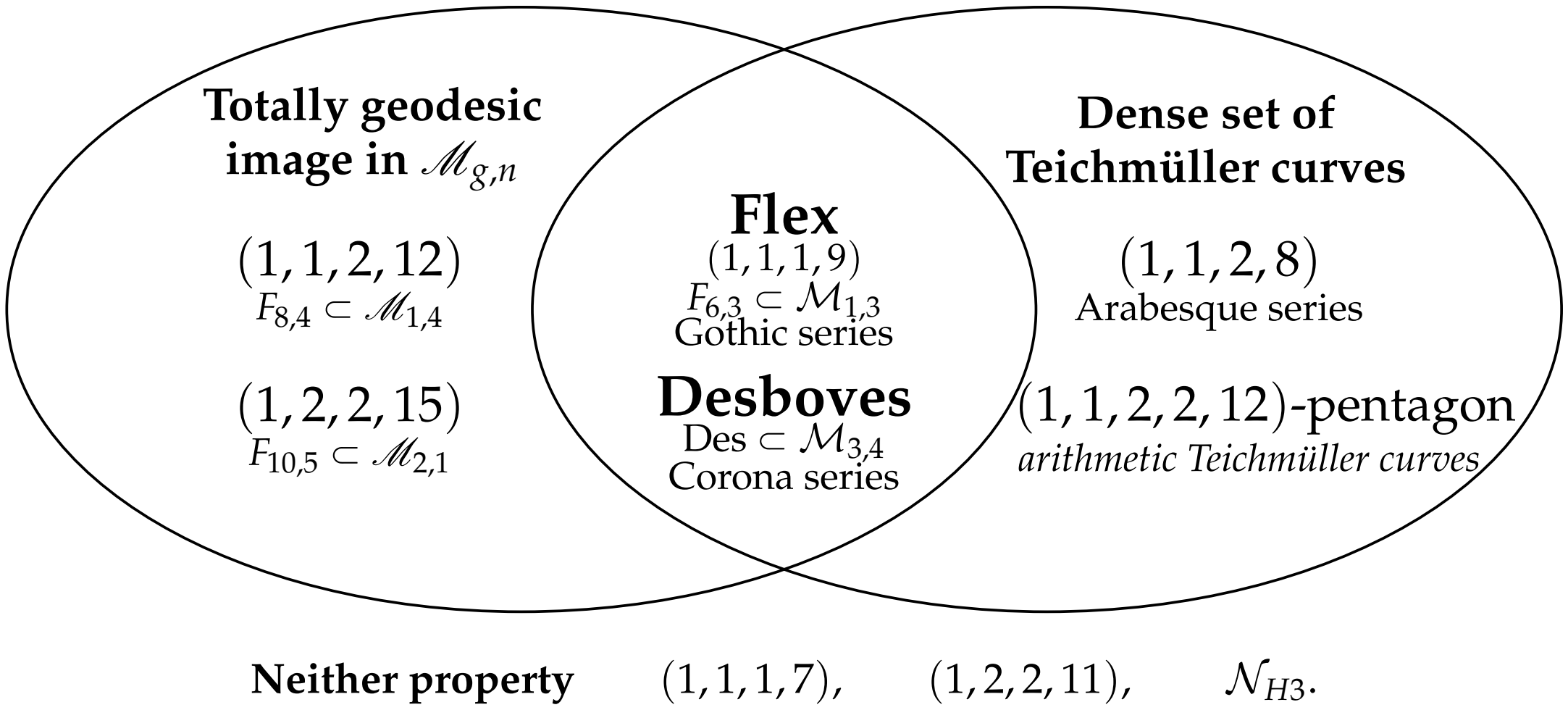

\subsection{Recollections on the flex and gothic loci}\label{section: recollection-flex}
In order to give a flavor of the construction of $\mc N_{F4}$,  we begin   by first recalling the geometry  surrounding the flex locus $F\subset \mscr M_{1,3}$.
\begin{definition}
    The flex locus $F_{\mathrm{MMW}} \subset \mscr M_{1,3}$ (or when the context is clear, we write simply $F$) consists of points $(A, P=P_1+P_2+P_3)\in \mscr M_{1,3}$ for which there exists a map $\pi: A\to \mb P^1$ such that 
    \[
    \pi^*\mscr O_{\mb P^1}(1)\simeq \mscr O_A(P), \quad \text{and} \quad P_1, P_2, P_3 \quad \text{are cocriical points of} \quad \pi.
    \]
    Here, a cocritical point of $\pi$ means that it lies on the fiber containing a critical point.
\end{definition}

The general $\pi$ has six branch values, and the $P_i$'s lie above three of them. Now for a general point $t\in \mb P^1$, there is, up to scaling, a unique quadratic differential $q$ with divisor 
\[
\divisor(q_t) = \pi^{-1}(t)-P.
\]
We write $(X, \omega)$ for the square root cover of $(A, q_t)$. These fit into a diagram 
\[
\begin{tikzcd}[row sep=large, column sep=large]
X \arrow[d, "\varphi"'] \arrow[dr, "f"] & \\
A \arrow[r, "\pi"'] & \mathbb{P}^1.
\end{tikzcd}
\]
\begin{remark}
    As $A$ varies in the flex locus and $t$ varies in $\mb P^1$, the translation surfaces $(X, \omega)$ cut out the \textbf{Gothic locus} in $\Omega \mscr M_{4}(2^3)$ (which is an invariant subvariety), so-named because representations of such $(X, \omega)$ as flat surfaces have shapes resembling gothic cathedrals. In a similar vein, we sometimes refer to $\widetilde{\mc N_{F4}}$ as the \textbf{Corona locus}, since their flat surface representatives resemble both crowns and spiky corona around the Sun: see \autoref{fig:desboves-hexagon-chain} and \autoref{fig:desboves-deformed-hexagon-chain}. I thank Curt McMullen for this suggestion!
\end{remark}
 It turns out that $X\xrightarrow[]{f}\mb P^1$ has monodromy group $W(G_2)$: this was already implicitly observed in \cite{EMMW}, in which the authors found invariant subvarieties consisting of translation surfaces $(X, \omega)$ where $X$ has a map to $\mb P^1$ with dihedral monodromy, and indeed $W(G_2)\simeq D_{12}$. We can further observe the following properties of this setup.  Let $Z$ be the Galois closure of $f: X\to \mb P^1$, and $H\subset W(G_2)$ be the stabilzier of a short root $\alpha$, and $\widetilde H\subset W(G_2)$ the stabilizer of the short root line $\mb R \alpha$. 

We record some further properties of this geometric setup:
\begin{itemize}
    \item we have
    \[
X=Z/H, \quad A=Z/\widetilde H. 
\]
Colloquially, the sheets of $f: X\to \mb P^1$ correspond to the short roots of $G_2$, while the sheets of $\pi: A\to \mb{P}^1$ correspond to the short root lines, 
\item the map $\pi$ has local monodromy induced by reflections in $W(G_2)$ at each of the six branch values. The map $f: X\to \mb P^1$ is further branched at $t$, since by definition $X\to A$ is branched at the zeroes of $q_t$, which live over $t$: the local monodromies of $f$ are again reflections at the six original branch points of $\pi$, and $-I$ at $t$.
\end{itemize}
\begin{remark}\label{rmk: flex-abelian-surface} 
 The latter condition implies immediately that the multiplicity of the standard representation in $H^1(Z)$ is four: see \autoref{f4:multiplicitylemma}. This multiplicity space has a natural polarized $\mb Q$-Hodge structure, giving rise to an abelian surface $B_X$, i.e. a two dimensional abelian variety: this number two is responsible for the invariant subvariety being rank two. 
\end{remark}

We will explain in \autoref{section: intro-g2-f4-hitchin}  a motivation from non-abelian Hodge theory for considering this hidden $G_2$-structure, as well as for further replacing $G_2$ by $F_4$, rather than, say, another exceptional group.

\subsection{The $F_4$-construction}\label{section: intro-f4-construction}
We now look for the exact $F_4$-analogue.  We will abuse notation and use the same notation as above, so we seek a diagram
\[
\begin{tikzcd}[row sep=large, column sep=large]
X \arrow[d, "\varphi"'] \arrow[dr, "f"] & \\
A \arrow[r, "\pi"'] & \mathbb{P}^1
\end{tikzcd}
\]
where the analogous properties hold, namely:
\begin{itemize}
    \item $f$ has monodromy $W(F_4)$ with Galois closure $Z$, and such that
    \[
    X=Z/H, \quad A=Z/\widetilde H,
    \]
    where $H, \widetilde H$ denote the stabilizers of a short root and short root line, respectively,  of $F_4$. 
    \item At all but one branch value of $f$, the local monodromy is a reflection in $W(F_4)$, while at the last one, it is $-I\in W(F_4)$. 
    \item The multiplicity of the standard representation of $W(F_4)$ in $H^1(Z)$ is four, as in the gothic case.
\end{itemize}
    These conditions force $\pi$ to be ramified at eight points. Without further ado, we give the construction.

    Let $\rho: \mb P^2\dashrightarrow B\simeq\mb P^1$ be the Hesse pencil of cubic curves, whose fiber at $t\in B$ is 
    \[
    E_t: \quad x^3+y^3+z^3-3txyz=0.
    \]
There is a remarkable rational map $\delta: \mb P^2\dashrightarrow \mb P^2$, first studied by Adolphe Desboves in 1886 \cite{desboves1886resolution},  given by 
\[
[x: y: z]\mapsto [x(y^3-z^3): y(z^3-x^3): z(x^3-y^3)].
\]
For smooth members $E_t$, after choosing any flex as the origin, $\delta$ induces $[-2]$, the multiplication by $-2$ map. The dynamics of deformations of this rational map was studied in a  beautiful paper \cite{BDM} of Bonifant, Dabija, and Milnor.

Now for a general line $\ell=\{ax+by+cz=0\}\subset \mb P^2$, write $A_{\ell}=\delta^{-1}(\ell)$; in other words, $A_{\ell}$ is the plane quartic 
\[
ax(y^3-z^3)+by(z^3-x^3)+cz(x^3-y^3) =0.
\]
This gives a net, i.e. a two dimensional projective linear system,  of quartics, which we call the \emph{Desboves net of quartics}. For general $\ell$ this gives a smooth genus three curve $A_{\ell}$, with four distinct  marked points $P=A_{\ell}\cap \ell$.  Geometrically, the points $P_i\in \ell$ are the four points where $\ell$ is tangent to a member of the Hesse pencil. 

We therefore obtain a two dimensional locus in $\mscr M_{3,4}$: we call the closure of this locus the \textbf{Desboves locus}. 
It remains to construct the quadratic differential $q$, and the square root cover $(X, \omega)$. The curve $A_{\ell}$ comes with a degree four map $\delta|_{A_{\ell}}: A_{\ell}\to \ell$, and we can form the degree twelve composition 
\[
A_{\ell}\xrightarrow[]{u:= \delta|_{A_{\ell}}} \ell \xrightarrow[]{g:= \rho|_{\ell}} B\simeq \mb P^1;
\]
this will be our map $\pi$. Then, as in the gothic case, for general $t\in B$, there is, up to scaling,  a unique quadratic differential $q_t$  with divisor
\[
\divisor(q_t)= \pi^{-1}(t)-P.
\]
Indeed, it is straightforward to see that the inclusion $A_{\ell}\subset \mb P^2$ is the canonical embedding, and therefore $\mscr O_{A_{\ell}}(2)\simeq K_{A_{\ell}}^{\otimes 2}$, and we can take 
\[
q_t = \frac{(x^3+y^3+z^3-3txyz)|_{A_{\ell}}}{(ax+by+cz)|_{A_{\ell}}},
\]
where this quotient is viewed as a section of  $\mscr O_{A_{\ell}}(2)$. Finally, we take $(X, \omega)$ to be the square root cover of $(A, q_t)$, which we prove to have $W(F_4)$-monodromy over $B$: see \autoref{f4:signedgroup}. The proof of this last claim, as well as the fact that the constructed locus in $\Omega \mscr M_{13}(2^{12})$ is indeed invariant under the $\GL$-action, use an auxiliary family of cubic surfaces and its twenty seven lines, and a criterion of McMullen--Mukamel--Wright: roughly, if $Z$ denotes the Galois closure of $X$, we must construct an abelian surface $B_X$ in the Jacobian of $Z$ on which $\omega$ is supported and such that the $W(F_4)$-orbit of $\omega$ form the short roots inside a standard representation of $W(F_4)$.
\begin{figure}[htbp]
  \centering
  \includegraphics[width=\linewidth]{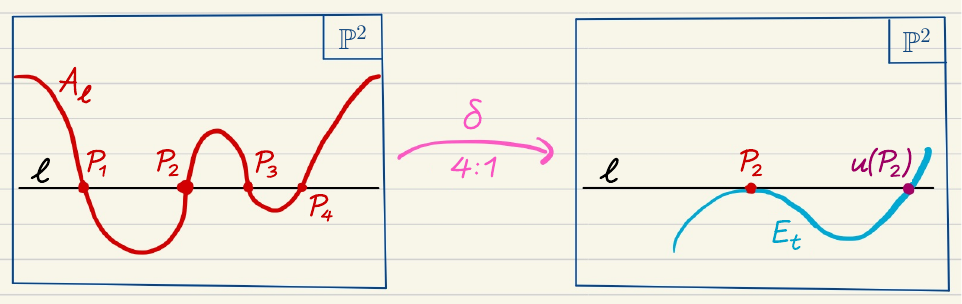}
  \caption{The degree-four Desboves map, a chosen line $\ell$, the Desboves quartic
    $A_\ell=\delta^{-1}(\ell)$.
    The four marked points are the intersections $P_{1,2,3,4}$ of $A_\ell$ with $\ell$. Here $u=\delta|_A$, and $g(P_2)=g(u(P_2))=t$, and $P_2$ is a point of tangency between the Hesse member $E_t$ and $\ell$.}
  \label{fig:desboves-map}
\end{figure}

\begin{remark}
    One can write the flex locus in a similar way: that is, there is a degree three rational map $\Phi: \mb P^2\dashrightarrow \mb P^2$ such that for a generic line $\ell \subset \mb P^2$, 
    \[
    (A_{\ell}, P_{\ell}):= (\Phi^{-1}(\ell),  \Phi^{-1}(\ell)\cap \ell)
    \]
    lies on the flex locus $F_{\mathrm{MMW}}\subset \mscr M_{1,3}$, and such that $\pi=\Phi|_{A_{\ell}}$; this follows essentially from the normal form for a point in $F_{\mathrm{MMW}}$ given in \cite[Equation 2.10]{MMW}. Explicitly, we can take 
    \[
    \Phi = (XY^2: Y^3+XZ(X-Z): Y^2Z).
    \]
    Presumably, the map $\Phi$ has an intrinsic definition, similar to that of the Desboves map.
\end{remark}
\subsection{Reye and Hesse--Salmon configurations}
There is a rather natural way to guess the above construction of $A_{\ell}$. Note that from the numerology and Riemann--Hurwitz, we expect that $A$ is a genus three curve; recall that for non-hyperelliptic genus three curves, the canonical embedding gives a plane quartic. In other words, we are looking for a special family of plane quartics. 

Now since we are looking for a degree twelve map $A\to \mb P^1$, it is natural to look for configurations of twelve points with some $F_4$-flavor. The most famous configuration of twelve points is perhaps the Reye configuration in $\mb P^3$, \cite[\S 7]{Dolgachev}. Dolgachev--Kondo   prove \cite[Prop. 3.1, Thm. 3.2]{dolgachev2025desmic} that the projective symmetry group of the Reye configuration is precisely $W(F_4)/\pm I$. Dolgacehv then proves \cite[\S 7.3-7.4]{Dolgachev} that projecting from a point in $\mb P^3$ gives a  \emph{Hesse--Salmon configuration}: these are the configurations of 12 points on an elliptic curve $E$ given by taking three points $a,b,c$ with $a+b+c=0$, and then taking 
\[
[-2]^{-1}(a), \quad [-2]^{-1}(b),\quad [-2]^{-1}(c).
\]
It is then natural to speculate that each  plane quartic we seek admits a pencil of such Hesse--Salmon configurations, from which we obtain the construction above involving the Desboves map.
\subsection{Billiards and the Corona series of Teichm\"uller curves}
Polygonal billiards provide particularly attractive and accessible examples of Teichm\"uller curves: see  \cite{mcmullen2003billiards}, \cite{EMMW}, as well as the survey \cite{mcmullen-survey-billiards}. One can ask whether there is an explicit polygonal billiard giving rise to a Teichm\"uller curve on the invariant subvariety $\widetilde N_{F_4}$. This amounts to asking whether there is a special point $(X, \omega) \in \widetilde{\mc N}_{F4}$ such that  $|\omega|$ descends to a \emph{coned sphere}, which moreover can be obtained by taking the double of a planar polygon. We find one by taking $\ell$ to be a special line in $\mb P^2$ with respect to the Hesse pencil, and taking the quadratic differential corresponding to a member $E_t$ with $j$-invariant 0. Taking the same $\ell$ with $E_t$ the member with $j$-invariant $1728$ gives an annular planar billiard: in this case, we find  a $(X, \omega)$ such that $|\omega|$ descends to a coned torus, which moreover is the double of a planar annulus.

\begin{figure}[htbp]
  \centering
  \includegraphics[width=0.8\textwidth]{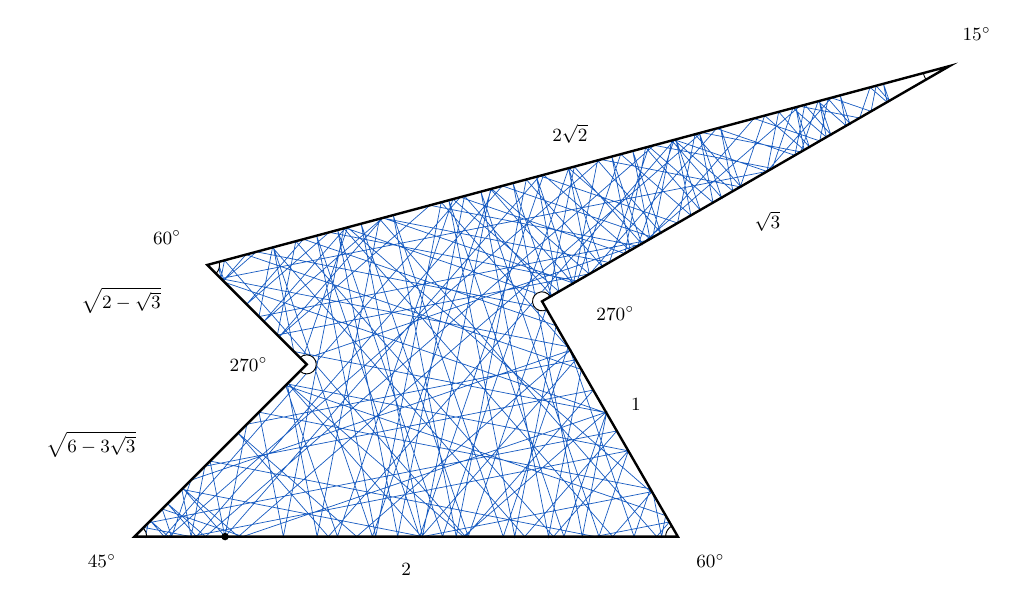}
  \caption{A  hexagonal billiard table and a periodic trajectory.
    The trajectory starts at the marked point, has initial slope $(4+\sqrt{3})/5$,
    it closes after  $200$ reflections. Note that the vertices can be arranged so that all their coordinates  lie in $\mb Q(\sqrt 3)$, closely related to the fact that we obtain a curve whose Jacobian has a factor with real multiplication by this field.}
    \label{figure: hexagon-intro}
\end{figure}

\begin{figure}[htbp]
  \centering
  \includegraphics[width=0.6\textwidth]{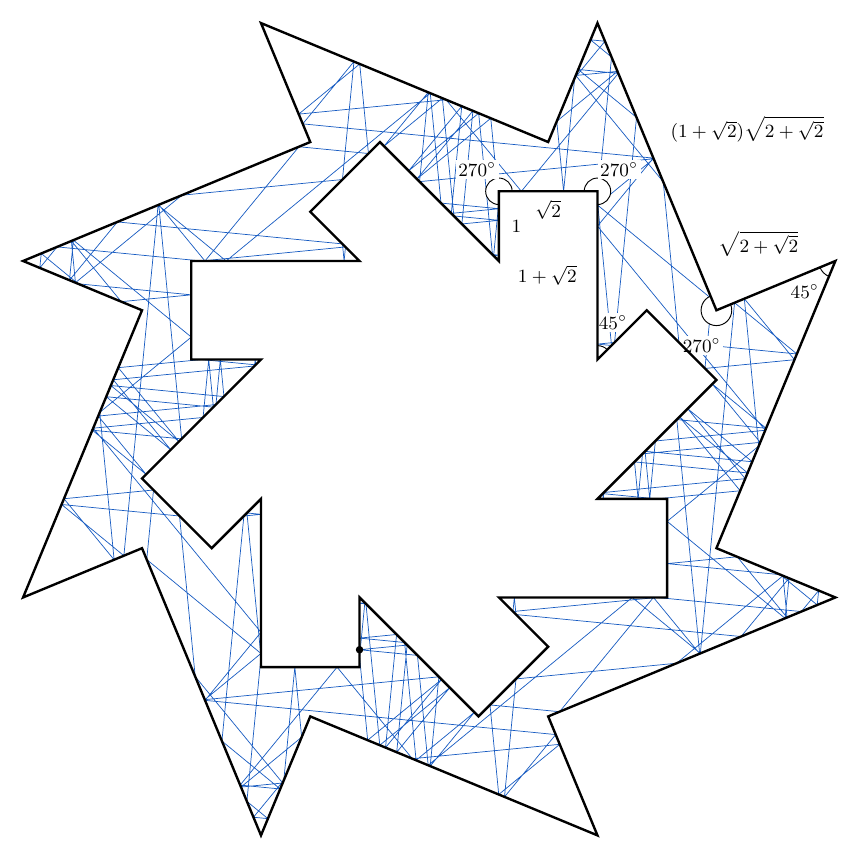}
  \caption{An annular billiard table and a periodic trajectory.
    The trajectory starts at the marked point, has initial slope $(\sqrt{2}-2)/6$,
     winds three times around the hole, and closes after 
    $200$ reflections. The vertices can be arranged to have coordinates all lying in $\mb Q(\sqrt 2)$.}
  \label{figure: annulus-intro}
\end{figure}

\begin{theorem}\label{thm: intro-billiards}
    There exists a plane hexagon, which we call the Yanwei, or swallowtail, hexagon\footnote{so named because the long pointed end resembles, at least to the author, the \emph{swallowtail ridge} in traditional Hokkien architecture (which, in turn, is of course named after the animal!): see 
\href{https://www.seetao.com/details/41077.html}{these pictures}  
in~\cite{seetao-swallowtail} for examples. The doubled hexagon, as in \autoref{fig:desboves-hexagon-coordinates}, also resembles the tail of a swallow}, as well as an annular polygon whose unfoldings give two  Teichm\"uller curves in $\widetilde{\mc N}_{F4}$: see \autoref{figure: hexagon-intro} and \autoref{figure: annulus-intro}. These Teichm\"uller curves map naturally to  Hilbert modular surfaces for $\mb Q(\sqrt 3)$ and $\mb Q(\sqrt 2)$, with the images of their fundamental groups being thin groups in $\SL(\mb Z[\sqrt 3])$ and $\SL(\mb Z[\sqrt 2])$ respectively. As a result of Veech's dichotomy\footnote{the original proof due to Veech \cite{Vee89} contained a gap, which was pointed out and fixed by McMullen in \cite[\S 2]{mcmullen2003billiards}, using a result of Masur's \cite{Masur-hausdorff-duke}}, these billiard tables have optimal dynamics: every trajectory is either periodic or  uniformly distributed. Moreover, the Yanwei hexagon is the unique planar polygon whose unfolding gives a Teichm\"uller curve in $\widetilde{\mc N}_{F4}$.

    Using the Yanwei hexagon, we can construct an infinite family of Teichm\"uller curves, which we call the corona series $C_D$.
\end{theorem}
These Teichm\"uller curves are so named because the resemblance of their generating polygons to both crowns and the solar corona: see \autoref{fig:desboves-hexagon-chain} and \autoref{fig:desboves-deformed-hexagon-chain}. For this reason, one might also refer to $\widetilde{\mc N}_{F4}$ as the \emph{Corona locus}, in the same way that the McMullen--Mukamel--Wright's genus four invariant subvariety $G\subset \mscr M_4$ is called the \emph{Gothic locus}. I am grateful to Curt McMullen for the suggestion of this name.

\begin{remark}\label{rmk: unique-billiard}
    The uniqueness of the planar polygon in \autoref{thm: intro-billiards} is somewhat surprising: in all  previously known examples of invariant subvarieties containing infinitely many Teichm\"uller curves, one can find infinitely many which come from unfoldings of planar polygons. These series of Teichm\"uller curves are the Weierstrass series $W_D$, the Bouw--M\"oller series $V_{p,q}$, and the gothic and arabesques series $G_D, A_D$: see \cite[pp. 196--197]{mcmullen-survey-billiards} for more details. Nevertheless, the corona series $C_D$ in genus 13 fit naturally into a family with the Weierstrass (one series in each genus $2, 3, 4$), gothic,  and arabesque series (both in genus $4$). 
\end{remark}
\begin{remark}
    By a recent theorem of McMullen's \cite[Theorem 1.1]{mcmullen2022billiards}, the slopes of periodic trajectories on these billiards tables are exactly $\{a+b\sqrt 3: a, b\in \mb Q\}\cup \infty$ in the hexagon case, and $\{a+b\sqrt 2: a, b\in \mb Q\}\cup \infty$ in the annular case. An interactive program for drawing trajectories on these billiard tables can be found on the author's \href{https://www.yhjlam.com/notes}{website}.
\end{remark}
\begin{remark}
    Annular billiards such as \autoref{figure: annulus-intro} have been studied by both mathematicians and physicists: see for example \cite{DembowskiEtAl2000} and \cite{hofferbert2005experimental} where the authors study the phenomenon of quantum tunneling on annular billiards,  and \cite{rebuzzini2011higher} where the authors study the winding  of a trajectory around the hole, as well as its higher moments. Note that it is straightforward to find annular billiards with trajectories on them that are neither closed, nor uniformly distributed; such trajectories do not exist on the billiard table \autoref{figure: annulus-intro} by Veech's dichotomy.
\end{remark} 
\begin{comment}
\begin{figure}[htbp]
  \centering
  \resizebox{0.8\textwidth}{!}{%
    \input{hexagon_dense_bw_tikz.tex}%
  }
  \caption{A hexagonal billiard with a periodic trajectory of slope $5/2$ with 1098 reflections}
  \label{figure: hexagon-intro}
\end{figure}

\begin{figure}[htbp]
  \centering
  \resizebox{0.6\textwidth}{!}{%
    \input{annulus_dense_bw_tikz.tex}%
    }
    \caption{An annular billiard, with  a periodic trajectory of slope $-7/4$ with 1296 reflections}
    \label{figure: annulus-intro}
\end{figure}
\end{comment}

\subsection{Digression: short-long root duality and satellites}\label{section: intro-short-long-duality}
We have presented $A$ as the quotient of its Galois closure $Z$ by the stabilizer of a short root line. One might ask what happens if we instead quotient out by the stabilizer of a long root line, and similarly in the $F_4$-case, so that we get a new map $A^{\vee}\to \mb P^{1}$. We can incorporate the differential $\omega$ as follows:
\begin{construction}\label{construction: intro-involution}
    Write $W$ for either $W(G_2)$ or $W(F_4)$. Consider the pullback $\omega_Z$ of $\omega$ to $Z$. Then the span of the Weyl group orbit $\langle W\cdot \omega_Z\rangle $ form a sub-representation 
    \[
    V_{\omega}\subset H^0(Z, K_Z),
    \]
    isomorphic to the standard representation: that is, we have a copy of the complexified root lattice inside $H^0(Z, K_Z)$, with the orbit of $\omega_Z$ being the short roots. Now take $\omega'\in V_{\omega}$ to be any long root and pass to the quotient by $H'=\Stab(\omega')$.
\end{construction}

\begin{proposition}
    After normalizing appropriately, \autoref{construction: intro-involution}  gives an involution $(X, \omega)\mapsto(X^{\vee}, \omega^{\vee})$ on each of the gothic invariant subvariety and $\widetilde{\mc N}_{F4}$. We refer to this involution as the \emph{short-long root duality}.
\end{proposition}
\begin{remark}
       We can describe the action on $(A, P)$ concretely in the gothic case as follows. In this case, $A$ and $A^{\vee}$ and the maps $\pi: A\to \mb P^1$ and $\pi^{\vee}: A^{\vee}\to \mb P^1$ stay the same, and the only thing that changes are the marked points. Recall that $\pi: A\to \mb P^1$ has six branch values, and $P$ are unramified points lying over three of them. The duality switches  $P$  to $P^{\vee}$ which are the unramified points over the other three branch values of $\pi$. 
       The differential is given explicitly by \[
q^\vee=\frac23\,\pi^*\on{Tr}_\pi(q)-q,
\]
where $\on{Tr}_\pi(\cdot)$ denotes the trace of a differential.

       In fact, this involution was essentially already observed by McMullen--Mukamel--Wright: see \cite[pp.964-965]{MMW}, where they observe that the six cocritical points come in two collinear pairs, lying on the satellite conic (which happens to be a union of two lines in this case). 

       Curiously, in the $F_4$ case, the underlying genus four curve $A$ again stays the same, but the map now $\pi$ changes.
\end{remark}
\begin{remark}
    \autoref{construction: intro-involution} is closely related to an involution discovered by Argyres--Kapustin--Seiberg \cite{argyres-g2-f4} of the $G_2$- and $F_4$-Hitchin bases of the base $\mb P^1$, with six and eight marked points respectively, in the context of $S$-duality, now known to be the physical duality responsible for the geometric Langlands duality \cite{kapustin-witten}. See \autoref{section: intro-g2-f4-hitchin} for more on this.
\end{remark}
\subsection{The $H_3$-example}
We now give a brief sketch of the construction of $\mc N_{H3}$ in \autoref{thm:h3}. The idea is to now replace $W(G_2)$ with $W(H_3)$, the group of symmetries of a dodecahedron. We again seek a cover $A\to \mb P^1$ with monodromy $W(H_3)/\pm I$, whose local monodromies around the branch points are given by reflections in $W(H_3)$, and which carries a (holomorphic) quadratic differential with appropriate zeroes: the numerical conditions were chosen to match with the experimentally found example of Delecroix--R\"uth's \cite{DR}. The curves $A$ now turn out to be of genus four and form a three dimensional family, and are normalizations of certain nodal plane sextics. Our construction is a slightly elaborate one involving an auxiliary quintic Chebyshev curve, which is responsible for the quadratic differential; there is surely a cleaner geometric construction similar to the $F_4$ case, but we have not been able to find it. Somewhat surprisingly, there is again a cubic surface in the picture, just as in the $F_4$ case! We  give a flavor of the geometry involved:  each curve $A$ is the normalization of a plane sextic $A_0\subset \mb P^2$ with six nodes for which the $W(H_3)/\pm I$ cover is the projection from a point $o$; blowing up $\mb P^2$ at the six nodes gives   a  cubic surface $S$ with $o$ as an Eckardt point, and we have a sequence of maps
\[
A\hookrightarrow{} S\hookrightarrow{} \mb P^3
\]
whose composition is the canonical embedding of  $A$. The cubic surfaces $S$ which arise from our construction form a one-parameter family, for which we only have a somewhat awkward characterization.

\subsection{The ansatz}
We give an ansatz for  the $G_2, F_4$,  and $H_3$ examples, which also cover the examples in \cite{EMMW}. It seems quite possible that there are more examples of invariant subvarieties given by this ansatz. 

In all the examples mentioned above, we have an invariant subvariety $\widetilde{\mc N}\subset \Omega\mscr M_{g,n}$ consisting of  translation surfaces $(X, \omega)$, each of    which comes with a map
\[f: X\to \mb P^1\] such that 
\begin{itemize}
    \item the Galois closure of $f$ has Galois group a  reflection group $W$, and the sheets of $X$ correspond to an orbit of vectors in the reflection representation.
    \item $f$ is given by a pencil of abelian differentials $\omega_t$ such that  $(X, \omega)\in\widetilde{\mc N}$ for all $t$.
    \item All branch values of $f$ except one have local monodromies which are reflections in $W$. 
    \item $\Jac(X)$ has an isogeny factor $B_X$ with real multiplication by $k_W$, the trace field of $W$, such that $\omega$ is  supported on $B_X$ and is an eigenform for the $k_W$-action.
\end{itemize}
\begin{remark}
    Amusingly, the  pattern of reflection groups and local monodromies as in the third bullet point above is rather similar to that appear in the our joint work with Landesman and Litt: see \cite[Proposition 4.3.3]{lll}. 
\end{remark}

\begin{table}[htbp]
\centering
\small
\setlength{\tabcolsep}{4pt}
\renewcommand{\arraystretch}{1.2}
\renewcommand{\tabularxcolumn}[1]{m{#1}}

% Seven columns:
\begin{tabular}{@{}l c c l c c c@{}}
\toprule
\shortstack[l]{Invariant\\subvariety in $\Omega \mscr M_{g,n}$}
& \shortstack{Reflection\\group}
& $\deg f$
& Sheets of $X$
& $b_{\mathrm{ref}}$
& $c_\infty$
& $k_{\mathrm{tr}}=k(\mathcal M)$ \\
\midrule

Flex/gothic
& \shortstack{$W(G_2)$\\$=D_{12}$}
& $6$
& Short roots of $G_2$
& $6$
& $-I$
& $\mathbb Q$ \\

\addlinespace
$\widetilde{\mathcal N}_{F_4}$ (\autoref{thm:F4})
& $W(F_4)$
& $24$
& Short roots of $F_4$
& $8$
& $-I$
& $\mathbb Q$ \\

\addlinespace
$\widetilde{\mathcal N}_{H_3}$ (\autoref{thm:h3})
& $W(H_3)$
& $12$
& Faces of an dodecahedron
& $7$
& $-u$
& $\mathbb Q(\sqrt{5})$ \\

\addlinespace
\shortstack[l]{Six EMMW\\quadrilaterals}
& \shortstack{$W(I_2(m))$\\$=D_{2m}$}
& $m$
& Vertices of a regular $m$-gon
& $6$
& $r^n$
& $\mb Q(\zeta_m +\zeta_m^{-1})$ \\

\bottomrule
\end{tabular}
\caption{Reflection groups, sheet orbits, local monodromies,
and fields of definition for the covers
$f\colon X\to\mathbb P^1$.}
\label{tab:reflection-group-constructions}
\end{table}
We  record the examples in \autoref{tab:reflection-group-constructions}. Here $b_{\mathrm{ref}}$ is the number of branch values whose
local monodromy is a reflection, and $c_\infty$ is the local
monodromy at the remaining branch value.
In the $H_3$ row, $u$ is a rotation of order five.
In the dihedral row, $D_{2m}$ has order $2m$ and $r$ is a
generating rotation. The field $k_{\mathrm{tr}}$ denotes the trace field of the reflection group, namely the field generated by the character values of the reflection representation. It is straightfoward to see that  it should agree with, under our ansatz, the field
 of definition $k(\mathcal M)$ of the corresponding affine
invariant manifold in period coordinates.

The EMMW quadrilaterals are indexed by 
\[
  (m,n)\in
  \{(5,3),(6,3),(6,4),(8,4),(8,5),(10,5)\},
\]
and $\zeta_m=e^{2\pi i/m}$. The flex/gothic construction is the case $(m,n)=(6,3)$
of the EMMW family.

\begin{remark}
    While we see no reason for this ansatz to cover all rank two examples of invariant subvarieties, we speculate that all invariant subvarieties in  a quadratic stratum with field of definition $\mb Q$ in its period coordinates, and with a totally geodesic projection to $\mscr M_{g,n}$, come with a rich host of extra structures, having to do with non-abelian Hodge theory, as described in the next section.
\end{remark}

\subsection{Motivations from non-abelian Hodge theory}
We now explain our starting point for considering the flex and Desboves loci: said indulgently, it has to do with a non-existent theory of \emph{non-linear motives}, though we first describe its Hodge realization, which is both more concrete and rigorous. 

Consider either algebraic surface $F_{\mathrm{MMW}}$ or $\Des$ inside $\mscr M_{1,3}$ and $\mscr M_{3,4}$, respectively. Recall that we have invariant subvarieties $QF_{\mathrm{MMW}}$ and $Q\Des=\mc N_{F4}$ inside the strata of quadratic differentials (these are simply the cotangent bundles of $F_{\mathrm{MMW}}$ and $\Des$ respectively, union the zero section), whose projections to the relevant $\mscr M_{g,n}$ are precisely the flex and Desboves loci, respectively. Therefore a point $x=(A, P)$ in $F_{\mathrm{MMW}}$ or $\Des$  comes with  a two dimensional space of quadratic differentials
\[
W_x\subset Q_x:= H^0(A, K_A^{\otimes 2}(P)),
\]
namely the fiber of $QF_{\mathrm{MMW}}$ and $Q\Des$ at $x$, union zero. 

The starting point for our discussion is that  $Q_x$ naturally appears in a very different context, namely  as the base of the \emph{Hithin fibration}; we now recall the relevant notions.  We consider $\mscr M_{\Dol, x}$, the moduli space of polystable rank two Higgs bundles on $(A, P)$ (with some extra conditions which can be ignored at first pass, see \autoref{thm: nah}, \autoref{rmk: 1/2-unipotent} for the detailed definition). This comes with a fibration 
\[
\Hitch: \mscr M_{\Dol, x}\to Q_x
\]
which has the structure of an \emph{integrable system}: this means that the generic fibers are abelian varieties of half the dimension, and there is a holomorphic symplectic form for which the fibers are Lagrangian subvarieties. Remarkably, $\mscr M_{\Dol,x}$ comes with two other natural algebraic structures: namely,  the moduli spaces of representations of $A\setminus D$, and the moduli spaces of vector bundles with connections on $(A, P)$ (again with extra conditions, see \autoref{defn: moduli-spaces} for details), for which we have   
\begin{equation}\label{eqn: CS, RH}
    \mscr M_{\Dol, x}\xrightarrow[\mathrm{CS}]{\sim} \mscr M_{B, x}\xleftarrow[\mathrm{RH}]{\sim}\mscr{M}_{\dR,x}.
\end{equation}

Here the map $\mathrm{CS}$ is a real analytic diffeomorphism, given by the \emph{Corlette-Simpson correspondence}, while $\mathrm{RH}$ is a complex analytic isomorphism but not an algebraic one, given by the \emph{Riemann--Hilbert correspondence}. These spaces can be thought of as \emph{non-abelian cohomologies}, a point of view pioneered by Simpson: slightly more precisely, they are the Dolbeault, Betti, and de Rham non-abelian cohomologies, respectively. If we have a family of smooth proper curves with marked points $(\mc C, D)\to S$, we can likewise form the relative moduli spaces 
\[
\begin{tikzcd}[row sep=large, column sep=small]
  \mscr M_{\Dol}\bigl((\mc C,D)/S\bigr) \arrow[dr]
  & &
  \mscr M_{\dR}\bigl((\mc C,D)/S\bigr) \arrow[dl] \\
  & S &.
\end{tikzcd}
\]
whose fibers at $s\in S$ recover the previous spaces.

For $q\in W_x$ with orientation cover $(X_q, \omega_q)$, write as before $Z$ for the Galois closure of $f: X_q\to B$.  The differential $\omega$ is supported on an isogeny factor of $\Jac(Z)$, as discussed in \autoref{rmk: flex-abelian-surface}. These fit into the diagram
\[
\begin{tikzcd}[row sep=large, column sep=large]
\mathcal{H}_{\mathrm{Dol},x}
    \arrow[r, hook]
    \arrow[d]
&
\mathcal{M}_{\mathrm{Dol},x}
    \arrow[d, "\Hitch"]
\\
W_x \arrow[r, hook]
&
Q_x
\end{tikzcd}
\]
where for a generic $q\in W_x$, the fiber of the lefthand map is precisely $B_X$.  Moreover, $\mc H_{\Dol, x}$ is a \emph{sub-integrable system} of $\mscr M_{\Dol, x}$: the restrictions of $\Hitch, \Omega$ give $\mc H_{\Dol, x}$ itself the system of an integrable system. That is, \textbf{the base and fiber of this integrable sub-system are precisely $W_x$ and the surfaces $B_{X_q}$}, which play crucial roles in the flat surface side of the story; see \autoref{tab:flat-surface-hitchin} for the dictionary between flat surfaces and  integrable systems. Moreover, $\mc H_{\Dol, x}$ is stable under the natural $\mb C^{\times}$-action on $\mscr M_{\Dol, x}$ (see \autoref{prop: sub-integrable-system}).

\begin{table}[htbp]
  \centering
  \begin{tabular}{@{}p{0.40\linewidth}p{0.52\linewidth}@{}}
    \toprule
    Flat surface & Integrable system $\mathcal H_{\mathrm{Dol},x}$ \\
    \midrule
    Fiber $W_x$ of  $QF_{\mathrm{MMW}}$ or $Q\Des$ at $x$ 
    & 
    Base of the integrable system\\[3pt]
    Quadratic differential $q$ on $A$
      &  $q \in$   base of the integrable system \\[3pt]
      Abelian surface $B_{X_q}$
      &  Fiber of the integrable system at $q$ \\[3pt]
    Square-root cover $\phi_q\colon X_q\to A$
      & Spectral curve at $q$ \\[3pt]
    Abelian differential $\omega_q$ on $X_q$
      & Liouville one-form/Seiberg--Witten differential  \\
    \bottomrule
  \end{tabular}
  \caption{Dictionary between  $\GL$-dynamics and integrable systems, at a fixed $x=(A, P)$}
    \label{tab:flat-surface-hitchin}
\end{table}

We can now state the main conjecture for these sub-integrable systems. Let $F$ denote either the flex locus in $\mscr M_{1,3}$ or the Desboves locus in $\mscr M_{3,4}$, with the latter as defined in \autoref{section: intro-f4-construction}, and let $(\Sigma^{\univ}, \mc D)$ be the universal $n$-marked genus $g$ curve over $\mscr M_{g,n}$ in either case, and write $(\Sigma^{\univ}_F, \mc D_F)\to F$ for its basechange to $F$. 
\begin{conjecture}\label{conj: motivic-subvar}
    For each $x\in F$, $\mc H_{\Dol, x}\subset \mscr M_{\Dol, x}$ is a \emph{motivic subvariety}. Concretely, it is algebraic in all three algebraic structures, giving rise to  subvarieties
    \[
    \mc H_{B, x}\subset \mscr M_{B, x}, \quad \mc H_{\dR, x}\subset \mscr M_{\dR, x}
    \]
    which correspond to each other under \eqref{eqn: CS, RH}.

    Moreover,   $\mc H_{B, x}\subset\mscr M_{B, x}$ is a subvariety preserved by the action of $\pi_1(F, x)$, where the latter acts on the character variety through the mapping class group. The family $\mc H_{\dR, x}$, as $x$ varies, forms a subvariety of the relative moduli space $\mscr M_{\dR}((\Sigma^{\univ}_F, \mc D_F)/F)$ of $\SL$-flat bundles, which is stable under the isomonodromic foliation.
\end{conjecture}
\begin{remark}
    The isomonodromic foliation is a foliation on $\mscr M_{\dR}((\Sigma^{\univ}_F, \mc D_F)/F)$, whose analytic leaves correspond to  flat bundles with locally isomorphic monodromy representations. It was constructed by Simpson and also referred to as the \emph{non-abelian Gauss--Manin connection} \cite{simpson-hodge-filtration}.  
\end{remark}
\begin{remark}[Motivic subvarieties]\label{rmk: motivic-subvarieties-defn}
Heuristically, a motivic subvariety of $\mscr M_{\Dol, x}, \mscr M_{B, x}$, or $\mscr M_{\dR, x}$ is a subvariety that is defined using algebraic geometry (e.g. loci arising as pullbacks  of local systems along a map to another variety), and therefore must exist in each of the Dolbeault, Betti, and de Rham incarnations. More fancifully, we can think of an underlying \emph{non-linear motive}, whose Dolbeault, Betti, and de Rham realizations give these conjectural subvarieties of $\mscr M_{\Dol}, \mscr M_{B}, \mscr M_{\dR}$. The motivic subvarieties of dimension zero should be precisely those local systems of \emph{geometric origin}.

    We can propose a rigorous definition of motivic subvarieties in $\mscr M_{\dR, x}$ as follows, using the spectral action in tamely ramified geometric Langlands. Heuristically, the idea is first to define \emph{motivic substacks} of the moduli stacks of local systems as those which correspond to $D$-modules of geometric origin under the (tame) geometric Langlands correspondence.  These are substacks of the stacks of local systems, and we can then  transfer them to our good moduli spaces $\mscr M_{\dR}$.  To keep the notation reasonable, we only make this precise in the case of $1/2$-unipotent $\SL$-local systems on a genus $g$ $n$-marked curve $(\Sigma, D)$ considered in this paper; it is straightforward to extend the definition to arbitrary moduli spaces of connections with tame ramifications. For the precise definition of $\mscr M_{\dR}$, see  \autoref{defn: moduli-spaces}.

    Write $G=\PGL_2$, which is   the Langlands dual group of $\SL$. We first define the stack $\mf M^{ss}$ of  semistable rank-two logarithmic connections on $(\Sigma,D)$, equipped with a horizontal trivialization of the determinant over $U:=\Sigma \setminus D$, and with residues, at each point $p\in D$,
\begin{equation}\label{eqn: local-monodromies}
\operatorname{Res}_p(\nabla)=\frac{1}{2}I +N_p,
\end{equation}
with $N_p^2=0$. 
    Now the GIT construction for semistable logarithmic connections
\cite[\S3, especially Theorem~3.5]{Nit93}, with these residue and
determinant conditions imposed, gives a good-moduli map
in the sense of
\cite{alper}:
    \[
    q: \mf M^{ss}\to \mscr M_{\dR}.
    \]
      Choose a Borel $B=TN\subset G$. At each puncture let $\chi_p$ be the
character $D$-module on $T\cong\mathbb G_m$ corresponding to the choices in \eqref{eqn: local-monodromies},
and set $T_D:= \prod_{P\in D}T$,  $\chi_D:=\boxtimes_{p\in D}\chi_p$. We have the moduli stack
    \[
    \mscr L_{\chi} = \mathrm{LocSys}(U, \chi_D)
    \]
     of flat connections  on $U$ with specified monodromies at infinity (with no semi-stability conditions): see \cite[\S 1.3.1-1.3.3]{faergeman2026motivic} for the detailed definitions.  We therefore have  a map of moduli stacks $r: \mf M^{ss}\to \mscr L_{\chi}$. Faergeman constructs, conditional on an upcoming joint work with Bogdanova,  the \emph{spectral action} (see \cite[Theorem 1.3.6.1]{faergeman2026motivic})
    \[
\operatorname{QCoh}(\mscr L_\chi)\curvearrowright
\mathcal A_\chi:=
D\!\left(\operatorname{Bun}_{G,N}(X,D)\right)^{T_D,\chi_D};
\]
this is the tamely ramified version of the usual spectral action constructed  by Drinfeld--Gaitsgory \cite[Corollary 1.8]{Gai10a}. Acting on the Whittaker sheaf (see \cite[Remark 1.5.3.1]{faergeman2026motivic}) $W_{\chi}$ we obtain a functor 
    \begin{equation}\label{eqn: spectral-functor}
    \mathrm{QCoh}(\mscr L_{\chi})\to \mc A_{\chi}.
    \end{equation}
    We say that a substack $\iota: \mf S\subset \mscr L_{\chi}$   
    is motivic if the image of $\iota_*\mscr O_{\mf S}$ under \eqref{eqn: spectral-functor} is a motivic $D$-module,  in the sense of \cite[5.1.4]{faergeman2026motivic}. We say that a subvariety of $\mscr M_{\dR}$ is motivic if it is  of the form $q(r^{-1}(\mscr S))$.
    
It seems likely that one can show that motivic subvarieties of $\mscr M_{\dR}$ in this sense are indeed algebraic in all three algebraic structures, which would then give rigorous definitions for motivic subvarieties in $\mscr M_{\Dol}$ and $\mscr M_{B}$ as well. This notion of motivic subvarieties has presumably been independently defined by many people, and for example it is already implicit in \cite{faergeman2026motivic}; I am grateful to Joakim Faergeman, Daniel Litt, and Peter Scholze for discussions on this. In particular, I understand that there is upcoming work of Ayoub and Scholze where, among other things,  the authors define motivic subvarieties in $\mscr M_{\dR}$ (without assuming the base is a curve)  via the action of a \emph{motivic Galois group}, using crucially the theory of Gestalten \cite{ScholzeGestalten}. 

As already mentioned, the most obvious examples of motivic subvarieties should be the loci of local systems arising via pullbacks. Other examples include loci obtained by (derived) pushforwards, or more generally pull-push operations, loci with constrained monodromies (e.g. for a subgroup $H\subset G$, the $H$-character variety inside the $G$-character variety), and cohomology jump loci; for the latter, see, among others, the works of Simpson \cite{Simpson-subspaces-moduli-spaces-rank-one} and Arapura \cite{Arapura2002}. Note that we see no reason for motivic subvarieties of $\mscr M_{\dR}(X)$ to be isomorphic to $\mscr M_{\dR}(Y)$ for some other $Y$, even abstractly (more naturally, one could  ask for an isomorphism respecting the extra structures on motivic subvarieties), though we know of no counterexamples. I thank Carlos Simpson for discussions related to examples of motivic subvarieties, though of course any mistakes are due to me.
\end{remark}
\begin{remark}[Non-abelian Hodge cycles, Hodge conjecture, and Hodge loci]\label{rmk: non-abelian-hodge-cycles-hodge-conj}
     %We can also define the moduli spaces in families. Working in case of the universal curve $\Sigma^{\univ}\to \mscr M_{g,n}$, we have moduli spaces $\mscr M_{\Dol}(\Sigma^{\univ}/\mscr M_{g,n}), \mscr M_{\dR}(\Sigma^{\univ}/\mscr M_{g,n})$, each living over $\mscr M_{g,n}$, whose fibers at $x\in \mscr M_{g,n}$ recover the previously defined moduli spaces $\mscr M_{\Dol, x}, \mscr M_{\dR, x}$.  
     As pioneered by Simpson, we should think of  $\mscr M_B$, along with its $\pi_1(\mscr M_{g,n})$-action, along with the comparison to $\mscr M_{\Dol, x}, \mscr M_{\dR, x}$ as $x$ varies, as a \emph{variation of non-abelian Hodge structures}. Then we think of the conjectural subvarieties $\mc H_{B, x}, \mc H_{\Dol, x}, \mc H_{\dR, x}$ as extra \emph{non-abelian Hodge cycles} appearing over the flex  and  Desboves loci. 
     
     For an a priori weaker notion, and a more faithful translation of the notion of usual Hodge cycles, we can make the following definition. For an arbitrary smooth projective variety $X$, we say that a $\mb Z$-subscheme of $\mscr M_B(X)$ (note that the latter is defined over $\mb Z$) is a \emph{$\mb{Z}$-non-abelian Hodge cycle}\footnote{for the conjectural equivalence with motivic subvarieties as defined in \autoref{rmk: motivic-subvarieties-defn}, one should use the more general notion of an $\mscr O_E$-non-abelian Hodge cycle, whose definition is evident}  if it  is faithfully flat over $\mb Z$, and invariant under the $\mb C^{\times}$-action, after transferring to $\mscr M_{\Dol}(X)$; if one believes the usual Hodge conjecture, then one can formulate the non-abelian version, namely that non-abelian Hodge cycles are motivic. This would be a generalization of Simpson's conjecture that $\mb Z$-PVHS are of geometric origin: see \cite[Conjecture 12.4]{simpson-hodge-filtration}. It seems likely that for $X$ a curve, once we know enough compatibilities for the geometric Langlands correspondence (in its Betti, de Rham, and Dolbeault incarnations),this \enquote{Hodge conjecture for non-abelian Hodge cycles} just follows from Simpson's conjecture applied to $\mathrm{Bun}_G(X)$.
     
     Now, viewing $\mc H_{B, x}, \mc H_{\Dol, x}, \mc H_{\dR, x}$ as extra Hodge cycles, the flex and Desboves loci inside $\mscr M_{1,3}, \mscr M_{3,4}$ respectively are then some kind of non-abelian analogue of the usual \emph{Hodge loci}, but this is very different from Simpson's notion of non-abelian Hodge loci in \cite[\S 12]{simpson-hodge-filtration} (in which they are called \enquote{non-abelian Noether--Lefschetz loci}) and \cite{engel-tayou}! Probably one should incorporate all these together into a notion of non-abelian Hodge loci.
\end{remark}
Note that it follows straightforwardly from \autoref{conj: motivic-subvar} and  \autoref{conj: intro-bi-alg-wp} that $\pi_1(F)$ preserves a subvariety $\mc H_{B, s}\subset \mscr M_{B,s}$, and acts with a Zariski-dense orbit. In fact, we expect the following general phenomenon. %which arose in discussions with Greg Baldi. 
We state it in the case of $\mathrm{GL}_r$-character varieties of smooth projective varieties, but the reader will have no problem extending the formulation to the case of character varieties of $X\setminus D$, where  $(X, D)$  is a pair consisting of a smooth projective variety and a simple normal crossings divisor $D$, as well as  character varieties for arbitrary reductive groups.
\begin{conjecture}\label{conj: pi_1-orbit-closures}
    Suppose  $\pi: \mf X\to S$ is a smooth projective family of complex varieties, and $X=\mf X_s$ is the fiber at $s\in S$. For any integer $r\geq 1$, let $\mscr M_{B, s}$ denote the moduli space of rank $r$ local systems on $X$, which is equipped with a real (respectively complex) analytic isomorphism to the moduli space of Higgs bundles $\mscr M_{\Dol, s}$ (respectively the moduli space of flat bundles $\mscr M_{\dR, s}$). Then for any $[\rho]\in \mscr M_{B, s}$, the Zariski closure of the orbit $\{\pi_1(S)\cdot [\rho]\}$ is algebraic in $\mscr M_{\Dol, s}$ and $\mscr M_{\dR, s}$, after applying the Corlette--Simpson and Riemann--Hilbert correspondences, respectively.  

    Moreover, this Zariski closure is totally geodesic for the natural hyperk\"ahler metric on $\mscr M_{B, s}$.
\end{conjecture}
We understand that there is upcoming work of Brown--Eskin--Filip--Rodriguez-Hertz in which the authors prove very strong results  for the analogous setting of compact group character varieties, and topological closure (which of course gives stronger results than Zariski closures). On the other hand, since the mapping class group action is properly discontinuous on the Teichm\"uller components of $\SL(\mb R)$-character varieties, it seems necessary to  use  Zariski closures on  non-compact character varieties.
\begin{remark}
    Note that the orbit closures in \autoref{conj: pi_1-orbit-closures} are not always motivic: indeed, any point in $\mscr M_{B, s}$ is an orbit closure if we take $S=s$! These orbit closures are more analogous to \emph{weakly special subvarieties} in the study of unlikely intersection theory.
\end{remark}

\begin{remark}
    The subvarieties $\mc H_{\Dol}\subset \mscr M_{\Dol}$ should also be examples of \emph{BBB-branes} studied by physicists,  corresponding to certain  boundary conditions in supersymmetric gauge theories: see \cite[\S 5.6]{kapustin-witten} for more details.
\end{remark}
 It turns out that for a family of curves $\mc C \to S$ (or indeed any family of smooth projective varieties with simple normal crossings divisor), the relative moduli space of Higgs bundles $\pi_{\Dol}: \mscr M_{\Dol}(\mc C /S)\to S$ carries a non-abelian Kodaira--Spencer map, which is a non-abelian analogue of the Higgs field. Concretely,  it is a map
 \[
 \pi^*T_S\to T_{\mscr M_{\Dol}(\mc C/S)/S},
 \]
 that is, a way to lift tangent vectors from the base $S$ to tangent vectors along the fibers of $\pi_{\Dol}$. This map was first written down by Chen \cite{chen2012associated}, and also plays an important role in the proof of many cases of the Ekedahl--Shepherd-Barron--Taylor conjecture \cite{LamLitt}. The following is then an auspicious sign, which led me to speculate that \autoref{conj: motivic-subvar} could be true: 
\begin{proposition}[Stability under non-abelian Kodaira--Spencer map]\label{prop: intro-non-abelian-ks}
Let $\Sigma^{\univ}\to \mscr M_{g,n}$ denote the unviersal $n$-marked curve, and let $\Sigma^{\univ}_F$ be its basechange to $F$. 
    By performing the construction of $\mc H_{\Dol, x}$ in families, we obtain a subvariety $\mc H_{\Dol}$:
\[
\begin{tikzcd}[row sep=1cm, column sep=0pt]
  \mc H_{\Dol}
    \arrow[rr, hook]
    \arrow[dr, start anchor=south east, end anchor=north west]
  &[1cm] &[1cm]
  |[inner xsep=1pt]| \mscr M_{\Dol}
    \arrow[dl, start anchor=south west, end anchor=north east, "\pi_F"]
  & |[inner xsep=0pt]| \bigl(\Sigma^{\univ}_F/F\bigr)
  \\
  & F
\end{tikzcd}
\]    
    where the right-hand side is the relative moduli space of Higgs bundle on $\Sigma^{\univ}_F/F$. 
Then $\mc H_{\Dol}$ is preserved by the non-abelian Kodaira--Spencer map:  the map $\pi_F^*T_F\to T_{\mscr M_{\Dol}(\Sigma_F^{\univ}/F)/F}$ factors through $T_{\mc H_{\Dol/F}}$. In other words, the lifting of tangent vectors from $F$ to $\mscr M_{\Dol}\bigl(\Sigma^{\univ}_F/F\bigr)$, after restricting to $\mc H_{\Dol}$, is actually tangent to the latter.
\end{proposition}
\begin{remark}[Transmutations]
 We can state \autoref{prop: intro-non-abelian-ks} equivalently as saying that $\mc H_{\Dol}$ descends to the Dolbeault stack $F^{\Dol}$ of $F^{\Dol}$. Similarly, the $\mc H_{\dR, x}$ should fit into a family 
    \[
    \mc H_{\dR}\subset \mscr M_{\dR}(\Sigma^{\univ}_F/F),
    \]
    where the right-hand side denotes the relative de Rham moduli space. Then the claim that the $\mc H_{\dR, x}$ are stable under the isomonodromic foliation is equivalent to saying that  $\mc H_{\dR}$ descends to the de Rham stack $F^{\dR}$.
\end{remark}

\subsection{$G_2$- and $F_4$-Hitchin systems}\label{section: intro-g2-f4-hitchin}
We make a digression to explain the main motivation for considering the $G_2$-structure of the flex locus, and subsequently the $F_4$-structure of the Desboves locus. 
After observing that there is a sub-integrable system $\mc H_{\Dol, x}$ stable under the non-abelian Kodaira--Spencer map, it is natural to speculate, as we do in \autoref{conj: motivic-subvar}, that this subsystem actually exists in all other incarnations of the moduli spaces; in the Betti realization, this would amount to a subvariety $\mc H_{B}$ of $\mscr M_{B}$ preserved by the action of $\pi_1(F)$. However, by the result of McMullen--Mukamel--Wright that the universal cover of the flex locus is not isomorphic to any traditional Teichm\"uller space, it is reasonable to guess that $\mc H_B$ is not simply the pullback of another $\SL$-character variety but something more exotic. There is a fascinating work of Boalch and Paluba \cite{boalch-g2} giving an exotic isomorphism between certain $\SL$-character varieties and $G_2$-character varieties, and it was natural to guess that this is also the case here. If that were the case, then the curve $X$ should be a spectral curve in a $G_2$-Hitchin system, which means precisely that it should have the kind of $W(G_2)$-Galois structure described in \autoref{section: recollection-flex}. 

Now among Hitchin systems, $G_2$ and $F_4$ ones are rather special: this is a phenomenon first observed  in the physics literature in Argyres--Kapustin--Seiberg \cite{argyres-g2-f4}, and subsequently studied by  \cite{HitchinG2}. For example, the so-called $S$-duality, responsible for geometric Langlands duality, acts by a non-trivial involution on the Hitchin base. An instance of this involution was already discussed in \autoref{section: intro-short-long-duality}. This connection to $G_2$- and $F_4$-Hitchin systems will be explored in future work.

\subsection{Bi-algebraic subvarieties of $\mscr M_{g,n}$ and Weil--Petersson geometry}
There are several consequences of \autoref{conj: motivic-subvar} that can be stated without any reference to non-abelian Hodge theory. 

Recall that, after picking a pants decomposition of a topological surface of type $(g, n)$ we obtain Fenchel--Nielsen coordinates $(\ell_i, \tau_i)\in (\mb R_{>0}\times \mb R)^{3g-3+n}$. We refer to the functions $e^{\ell_i}, e^{\tau_i}$ as exponentiated Fenchel--Nielsen coordinates. We say that a subvariety $S$ of $\mscr M_{g,n}$ is Fenchel--Nielsen bi-algebraic if one component of its preimage in $\mscr T_{g,n}$ is cut out by algebraic relations on the exponentiated Fenchel--Nielsen coordinates. 

It is straightforward to construct many examples by taking $S\subset \mscr M_{g,n}$ to be a covering locus, i.e. the locus of type $(g, n)$-Riemann surfaces admitting a finite \'etale cover to a type-$(g', n')$ Riemann surface, for some other $(g', n')$. Somewhat surprisingly, the loci considered in this paper seem to  furnish us with exotic examples of bi-algebraic subvarieties, which do not come from such a covering construction:
\begin{conjecture}\label{conj: intro-bi-alg-wp}
    Each of the flex locus and Desboves locus is Fenchel--Nielsen bi-algebraic. They are also totally geodesic for the Weil--Petersson metric.
\end{conjecture}
Recall that $\mscr M_{g,n}$ has two natural Riemannian metrics, namely the Teichm\"uller metric and the Weil--Petersson metric. The former has to do with flat structures on Riemann surfaces, while the latter is more naturally associated with the hyperbolic geometry of Riemann surfaces.

As mentioned above, this conjecture actually follows from \autoref{conj: motivic-subvar}; that the first statement follows from \autoref{conj: motivic-subvar} is not difficult to check, using the relation between Hitchin sections and Teichm\"uller theory: see \autoref{rmk: conj-motivic-implies-bi-alg}. One can then deduce Weil--Petersson total geodesicity from bi-algebraicity. This will appear in an upcoming work with Greg Baldi, where  we study in depth the Fenchel--Nielsen bi-algebraic varieties. In particular, we show that bi-algbraicity implies both Teichm\"uller and Weil--Petersson total geodesicity. This would therefore also provide answers to several questions of Serv\'an's  \cite[Questions 1.4, 1.9, 1.10]{servan2026local}, and the author of loc.cit. also suggested to study the examples of McMullen--Mukamel--Wright and Eskin--McMullen--Mukamel--Wright: in fact, the flex and Desboves loci would provide the first positive dimensional examples of algebraic subvarieties of $\mscr M_{g,n}$ which are totally geodesic for the Weil--Petersson metric, and which do not arise from a covering construction. In \autoref{section: wp-numerics}, we record  some numerical evidence for Weil--Petersson total geodesicity, in the case of the flex locus.
\begin{remark}
     The Fenchel--Nielsen bi-algebraic varieties  may be thought of as the analogue in $\mscr M_{g,n}$ of \emph{(weakly) special} subvarieties inside Shimura varieties.  We summarize the analogy between abelian and non-abelian variations of Hodge structures in \autoref{tab:non-abelian-analogies}. For the mod $p$ and $p$-adic realizations of these moduli spaces and some applications, see \cite{p-painleve}, \cite{LamLitt}, as well as   \cite{anschutz2026rational}, \cite{analytic-de-rham-stack-ff}, \cite{bhatt-p-non-abelian-hodge-survey}, \cite{heuer2022moduli} 
 for a very  incomplete  list of references for recent advances.
\end{remark}
\begin{table}[htbp]
  \centering
  \caption{Analogies between abelian and non-abelian motives.}
  \label{tab:non-abelian-analogies}
  \begin{tabularx}{\linewidth}{
    @{}>{\raggedright\arraybackslash}p{0.38\linewidth}
       >{\raggedright\arraybackslash}X@{}
  }
    \toprule
    \textbf{Abelian} & \textbf{Non-abelian} \\
    \midrule
    Motives, with realizations\newline
    $H_B^*(X),\ H_{\dR}^*(X),\ H_{\Dol}^*(X)$
    &
    Non-abelian motives, with realizations\newline
    $\mscr M_B(X),\ \mscr M_{\dR}(X),\ \mscr M_{\Dol}(X)$ \\
    \midrule
    Family $\mf X \to S$, $X=\mf X_s$ for some $s\in S$\newline
    Variation of Hodge structures, with monodromy
    $\pi_1(S,s)\curvearrowright H^*_B(X)$ 
    and  comparisons with $H^*_{\dR}(\mf X/S)$ and $H^*_{\Dol}(\mf X/S)$
    &
    Family $\mf X \to S$, $X=\mf X_s$ for some $s\in S$\newline
    Variation of non-abelian Hodge structures, with monodromy
    $\pi_1(S,s)\curvearrowright\mscr M_B(X)$ for $X=\mf X_s$
    and  comparisons with $\mscr M_{\dR}(\mf X/S)$
    and $\mscr M_{\Dol}(\mf X/S)$. \\
    \midrule
    Hodge loci in $S$
    &
    Non-abelian analogue,  such as Hurwitz loci, and conjectural exotic examples such as the flex locus
    $F_{\mathrm{MMW}}\subset\mscr M_{1,3}$ and the Desboves locus
    $\Des\subset\mscr M_{3,4}$. \\
    \midrule
    Extra Hodge cycles  in $H^*_{B, \Dol, \dR}(X)$
    &
    Extra non-abelian Hodge cycles $\mc H_{B, \Dol, \dR}$ in $\mscr M_{B, \Dol, \dR}(X)$. \\
    \midrule
    Bi-algebraicity of Hodge loci & Fenchel--Nielsen bi-algebraicity of \autoref{conj: intro-bi-alg-wp}\\
    \midrule
    Deligne's Theorem of the fixed part &
    Every Zariski-orbit closure of $\pi_1(S) \acts \mscr M_{B, s}$ is algebraic in $\mscr M_{\Dol, s}, \mscr M_{\dR, s}$ (\autoref{conj: pi_1-orbit-closures})\\
    \bottomrule
  \end{tabularx}
\end{table}

\begin{remark}[Other Teichm\"uller surfaces]
    In \cite{EMMW}, besides the flex locus, the authors found two other Teichm\"uller totally geodesic subvarieties, in $\mscr M_{1, 4}$ and $\mscr M_{2,1}$, respectively. We see no reason for these to be totally geodesic for the Weil--Petersson metric: indeed, the associated invariant subvarieties do not have fields of definition $\mb Q$ in period coordinates, and they therefore do not give rise to the  package in \autoref{conj: motivic-subvar}. Numerical experiments suggest that they are indeed not Weil--Petersson geodesic. 
\end{remark}
\begin{remark}[Modular embeddings]
    The definition of bi-algebraic subvarieties of $\mscr M_{g,n}$ is uninteresting for points: indeed, it makes every point in $\mscr M_{g,n}$ bi-algebraic, just as every point in a Shimura variety is weakly special. Instead, one can ask  for bi-$\overline{\mb Q}$ points: according to the Higgs version of Simpson's standard conjecture \cite[p. 372]{simpson1990transcendental}, these are precisely the points in $\mscr M_{g,n}$ corresponding to curves admitting \emph{modular embeddings}. Funnily enough,  a Teichm\"uller curve itself admits a modular embedding: that is the underlying curve of a Teichm\"uller curve $C$ corresponds to a bi-$\overline{\mb Q}$ point of $\mscr M_{g,n}$ in the above sense: note that, by virtue of being a Teichm\"uller curve, $C$ sits inside some $\mscr M_{g',n'}$ where $(g',n')$ has little to do with $(g,n)$.  Indeed most known modular embeddings come from Teichm\"uller curves;  note however that Teichm\"uller curves   are now playing a completely different role than in the rest of this paper! 
\end{remark}
%\subsection{Short-long root duality}
\subsection{Speculations and further questions}\label{section: intro-speculation}
Finally, we speculate that the flex and Desboves examples, along with their many special properties,  fit into a general class of invariant subvarieties. Suppose that $N$ is a totally geodesic subvariety of $\mscr M_{g,n}$ for the Teichm\"uller metric, and let $QN\subset Q\mscr M_{g,n}$ be the space of non-zero quadratic differentials generating Teichm\"uller disks which are contained in $N$. Then Wright shows that $QN$ is an invariant subvariety: see \cite[\S 2]{Wright2020TotallyGeodesic}.
\begin{speculation}
Let $i: N \subset \mscr M_{g,n}$ be a Teichm\"uller totally geodesic
algebraic surface such that $QN$ is defined over $\mathbb Q$ in period
coordinates.  For $x\in N$, let $W_x=Q_xN\cup\{0\}$ be the plane of
quadratic differentials generating Teichm\"uller disks which are contained in $N$. Then there exist 
\begin{itemize} 
\item 
a finite cover $\nu:N'\to N$, an integer $n'\geq n$, and
a morphism $j:N'\to\mathcal M_{g,n'}$ such that
$$
\operatorname{Forget}_{n'-n}\circ j=i\circ\nu,
$$
where $\operatorname{Forget}_{n'-n}: \mscr M_{g, n'}\to \mscr M_{g,n}$ is the map that forgets the last $n'-n$ marked
points,
\item a choice of cusp or cone data at the $n'$
marked points, and an algebraic
subvariety $\mc H_{B, j(x')}$ of the  relative $\mathrm{SL}_2$-character variety of $j(x')\in \mscr M_{g, n'}$  
\end{itemize}
such that 
\begin{enumerate}
    \item $\mc H_{B, j(x')}$ is preserved by the monodromy action of $\pi_1(N',x'_0)$, 
    \item the image of $\mc H_{B, j(x')}$ under the Corlette--Simpson and Riemann--Hilbert correspondences are algebraic subvarieties $\mc H_{\Dol, j(x')}\subset \mscr M_{\Dol, j(x')}$,  $\mc H_{\dR, j(x')}\subset \mscr M_{\dR, j(x')}$ 
    \item $\mc H_{\Dol, j(x')}$ contains the Hitchin section, and its Hitchin image   is precisely  $W_{\nu(x')}$; here, the latter is viewed in the Hitchin base at $j(x')$ by
regarding its elements as quadratic differentials on the same curve
with marked points.
\end{enumerate}
\end{speculation}
In the above, the passage to $\mscr M_{g,n'}$ is necessary, as can be seen by considering covering loci. Also, the cases $\dim N=1$ and $\dim N\geq 3$ are already known: the former case consists of arithmetic Teichm\"uller curves by our assumption that the field of definition $\mb Q$, and in the latter case it was recently proven by Jia \cite{Jia2026TotallyGeodesic} that all Teichm\"uller totally geodesic subvarieties of dimension $\geq 3$ are covering loci. On the other hand, the case of $\dim N=2$ seems potentially very rich, as demonstrated by the flex and Desboves loci.  It would of course be of great interest to find more examples of such invariant subvarieties!

One can also speculate that Weil--Petersson geodesic subvarieties of $\mscr M_{g,n}$ all arise as loci where $\mscr M_{\dR}$ (meaning a moduli space of rank two flat logarithmic connections, with appropriate residues at the marked points) contains extra weakly motivic subvarieties containing the uniformizing flat bundle. Here weakly motivic should mean tri-algebraic at  least, though we see no reason for there to be a motivic subvariety in the sense of \autoref{rmk: motivic-subvarieties-defn}. Of course, there is essentially no evidence for these speculations! It seems much more difficult to find Weil--Petersson geodesic subvarieties than Teichm\"uller geodesic ones (and indeed the Weil--Petersson metric seems harder to access than the Teichm\"uller one), and therefore the positive numerical evidence for the flex locus presented in \autoref{section: wp-numerics} is rather striking.

As mentioned already, there is no difficulty in extending the notion of motivic subvarieties to $G$-character varieties  for arbitrary reductive groups $G$, and similarly one has, for a family of varieties $\mf X\to S$, a notion of non-abelian Hodge cycles in this setting,  as in \autoref{tab:non-abelian-analogies}. One can certainly ask for analogues of all statements in  Hodge theory and variational Hodge theory in this non-abelian setting: for example, see \autoref{rmk: non-abelian-hodge-cycles-hodge-conj} for the analogue of the Hodge conjecture. The conjectural non-abelian Hodge cycles $\mc H_{\Dol, x}$ in \autoref{conj: motivic-subvar} are rather special in that they should contain uniformizing Higgs bundle, which is the $\mb C$-VHS with maximal energy: this is responsible for the (again conjectural) Weil--Petersson total geodesicity. In general, a non-abelian Hodge cycle $\mc H$ should contain $\mb C$-VHS loci, and one  therefore has a hierachy of non-abelian Hodge cycles by computing the maximal energy of $\mb C$-VHS loci in $\mc H$. The non-abelian Hodge loci for such cycles are presumably no longer totally geodesic for the Weil--Petersson metric, and one can ask if there is some other natural metric making all non-abelian Hodge loci totally geodesic. 

Perhaps most ambitiously, it would be of great interest to find a generalization of the $\GL$-action on strata to such a setting, since the dynamics of the $\GL$-action has been a great source of inspiration for dynamics, Teichm\"uller theory, and Hodge theory.

\subsection{Numerical evidence for \autoref{conj: motivic-subvar} and \autoref{conj: intro-bi-alg-wp}}
In \autoref{section: numerical-evidence} we collect some numerical evidence for our conjectures. 
\begin{enumerate}
    \item We fix a basepoint $x\in F$, and consider a nearby point $y$. We take the uniformizing local system for $y$ viewed as a point in $(\mscr E, \theta)\in \mscr M_{\Dol, x}$, and tested whether  $\Hitch([\mscr E, \theta])$ lies in $W_x\subset Q_x$.
    \item We tested whether $F$ is totally geodesic with respect to the Weil--Petersson metric, by computing the second fundamental form for this metric at various points in $F$.
    \item In the most delicate experiment, we tested whether the isomonodromic deformations of points of $\mc H_{\Dol, x}$ to nearby points $y$ lie in $\mc H_{\Dol, y}$. 
\end{enumerate}
In each case, we also performed tests for various controls. Our conjectures imply positive outcomes for each of these three tests, and indeed the results are consistent with this.

\subsection*{Acknowledgments} 
First and foremost, I am grateful to Curt McMullen for his informal dynamics seminar at Harvard, in which I first came into contact with the subject of flat surfaces and invariant subvarieties, as well as for his extensive comments and questions on the results presented here: in particular, the results on billiards and explicit Teichm\"uller curves were all prompted by  questions of his. I also thank him for sending me his program to compute billiard trajectories. Moreover, the current paper owes a large intellectual debt to the works of McMullen--Mukamel--Wright \cite{MMW} and Eskin--McMullen--Mukamel--Wright \cite{EMMW}. I would like to thank Arnav Tripathy for discussions on Hitchin systems and possible relations to flat surfaces. I have learned a huge amount from Daniel Litt on non-abelian cohomologies, through our joint works, and I am grateful to him; I also thank Mark Kisin from whom I first learned about the idea of non-abelian motives.  I have also benefited from discussions with  Greg Baldi, Joakim Færgeman,  Carlos Matheus,  Peter Scholze, and Carlos Simpson.  Additionally, I would  like to thank Vincent Delecroix and Julian R\"uth for their inspiring paper \cite{DR}, as well as correspondences on it, without which \autoref{thm:h3} would not exist. Finally, I hope it is evident the enormous influence  Hitchin's and Simpson's pioneering works have had on the investigations presented here.

After a draft of this paper was completed, I learned that Paul Apisa and Longsong Jia have independently constructed the invariant subvarieties appearing in this paper, using Apisa's previous work \cite{Apisa}. I thank them heartily for  agreeing to coordinate the releases of our papers.
\subsection*{LLM usage}
I have made extensive use of large language models (LLMs) to perform numerical tests for \autoref{conj: motivic-subvar} and \autoref{conj: intro-bi-alg-wp}. This includes devising the experiments, as well as writing programs to carry out these tests. I have done my best to check that the experiments do what they claim; the results are recorded in \autoref{section: numerical-evidence}, and I take full responsibility for the evidence presented there. The programs can be found at the GitHub repository \href{https://github.com/joshuayhlam/flex-locus-experiments/releases/tag/v1.0.0}{\texttt{flex-locus-experiments}}. Many of the figures are also produced with the help of LLMs. The mathematical content and writing are due to the author.

\section{The \texorpdfstring{$F_4$}{F4} invariant subvariety}
In this section we prove \autoref{thm:F4}. For the translation surfaces $(X, \omega)$ constructed from the Desboves quartics (as in \autoref{section: intro-f4-construction}),  we first identify the monodromy of the map $X\to \mb{P}^1$ with $W(F_4)$. Then, using this $W(F_4)$-action on the Galois closure $Z$ of $X\to \mb P^1$, we construct an algebraic cycle on $X\times X$ that acts as a projector $e$ of rank four.
We then prove that $e\omega=\omega$ and conclude invariance of the loci inside strata, by applying the
a criterion of McMullen--Mukamel--Wright.
%We work over $\C$, and take closures of differential loci inside the
%indicated strata.
\subsection{Recollections on strata}\label{section: recall-strata}
As in the introduction,  $Q\mscr M_{g,n}$ denotes the cotangent bundle to $\mscr M_{g,n}$ with its zero section removed.  It parametrizes $(\Sigma, D, q)$ where $(\Sigma, D)$ is a smooth projective genus $g$ curve with $n$ marked points $D=P_1+\cdots+ P_n$, and $q$ a non-zero quadratic differential with at worst a simple pole at each $P_i$. 
For a tuple of integers $(\kappa_1, \cdots, \kappa_s)$ where $s\geq n$ and 
\[
\kappa_1, \cdots, \kappa_n\geq -1, \quad \kappa_{n+1}, \cdots, \kappa_s\geq 1,
\] 
we write 
\[
Q\mscr{M}_{g,n}(\kappa)\subset Q\mscr M_{g,n}
\]
for those $(\Sigma, D, q)$ for which these exist further distinct points  $P_{n+1}, \cdots, P_s$ such that 
\[
\divisor(q)=\sum_{i=1}^s \kappa_i P_i.
\]
That is $Q\mscr{M}_{g,n}(\kappa)$ parametrizes quadratic differentials with at worst simple poles at the original marked points, and zeroes with  specified orders  at new points $P_{n+1}, \cdots , P_s$. In the case $\kappa_i=-1$ for each $i=1, \cdots, n$, we often drop these from the notation. %so for example $Q\mscr M_{1,3}(1^3)$ denotes the moduli of genus one curves with three marked points $P_1, P_2, P_3$, and a quadratic differential  $q$ with simple poles at each $P_{1,2,3}$, and three simple zeroes.
The case where all $\kappa_1, \cdots, \kappa_n=-1$ and all other $\kappa_i=1$ is called the \emph{principal stratum}: that is, it parametrizes quadratic differentials with simple poles and simple zeroes. 

Similarly, for a tuple $\kappa=(\kappa_i)_i$ of positive integers, we write $\Omega\mscr{M}_g(\kappa)$ for the moduli space of pairs $(\Sigma, \omega)$ of a genus $g$ curve $\Sigma$, equipped with a holomorphic differential $\omega$ with zeroes of orders $\kappa_i$.
\subsection{The Hesse pencil}
Write $B=\mb P^1$, and $\rho:\mb P^2\dashrightarrow B$ for the Hesse pencil
\[
 \rho=[x^3+y^3+z^3:3xyz],\qquad
 E_t=V(x^3+y^3+z^3-3txyz).
\]
This pencil has four singular fibers, namely at $t$ satisfying $t^3=1$ and $t=\infty$. At each of these values, the fiber is a triangle of lines in $\mb P^2$. For example, at $t=1$, the triangle is 
\[
(x+y+z)(x+\zeta y+\zeta^2 z)(x+\zeta^2y+\zeta z)=0
\]
for a primitive third root of unity $\zeta$. We will call these four triangles the \emph{Hesse triangles.} The vertices of the triangles are the twelve points
\[
[1:0:0], \ [0:1:0],\  [0:0:1],\ [\alpha: \beta: \gamma] \quad \text{where} \quad \alpha^3=\beta^3=\gamma^3=1.
\]
The Hesse pencil has nine basepoints, which are the common flexes of the $E_t$'s.
\subsection{The Desboves family of quartic plane curves}\label{section: desboves-fam}
As mentioned in the introduction, there is the following remarkable rational map, known as Desboves' map $\delta: \mb{P}^2 \dashrightarrow \mb{P}^2$: 
\begin{equation}\label{f4:desboves}
 \delta[x:y:z]=[x(y^3-z^3):y(z^3-x^3):z(x^3-y^3)].
\end{equation}
Geometrically, this is the \emph{tangent construction} of \cite[\S3]{BDM}: indeed,  for $p=[x:y:z]$ in a smooth member $E_t$, $\delta(p)$ is precisely the residual intersection of the tangent to $E_t$ at $p$ with $E_t$.  Thus $\delta|_{E_t}=[-2]$ is the multiplication by $-2$ map,  when any flex is chosen as the origin,
and $\rho\circ\delta=\rho$.

\begin{definition}\label{def:desboves-open}
    For a general line $\ell=V(ax+by+cz)$, put
\begin{equation}\label{f4:quartic}
 A_\ell=V\bigl(ax(y^3-z^3)+by(z^3-x^3)+cz(x^3-y^3)\bigr),
 \qquad P_\ell=A_\ell\cap\ell.
\end{equation}
We call this the \emph{Desboves net of plane quartics} (it is customary to call a projective linear system of dimension two a \emph{net}).   Let $U$ be the open set of lines $\ell$ for which $A_\ell$
is smooth, $P_\ell$ consists of four distinct points,
and the following conditions hold:
the restriction $\rho|_\ell$ is a degree-three morphism
with four simple branch values outside
$\Delta=\{1,\zeta_3,\zeta_3^2,\infty\}$,
and that at every vertex of each of the four Hesse triangles, $A_\ell$ is transverse to both  sides of the triangle. 

\end{definition}
\begin{remark}
    The base locus of the Desboves net of quartics is precisely the set of vertices of the Hesse triangles.
\end{remark}
  \begin{proposition}\label{prop: non-empty-quartics}
      $U$ is non-empty, and for each $\ell \in U$, $A_{\ell}$ has genus 3, and therefore we get a map $f_U: U\to \mscr M_{3,4}$ given by 
      \begin{equation}
           \ell\mapsto (A_{\ell}, P_{\ell}).
      \end{equation}
      A generic  $A_{\ell}$ is non-hyperelliptic, and the natural inclusion $A_{\ell}\subset \mb{P}^2$ is the canonical embedding of a non-hyperelliptic genus three curve as a plane quartic.  
  \end{proposition}

\begin{proof}
We only check non-emptiness of $U$, as the other assertions are straightforward. By Bertini's theorem, $A_{\ell}$ is smooth away
from the twelve base points of the net; at each base point of the net, its linear terms span the cotangent space and hence a general member $A_{\ell}$ is smooth there as well, and is transverse to the two sides of the triangle.
To see that generically the $P_i$ are distinct, we can simply check it for a specific $\ell$ such as $\{y=z\}$. Finally, taking any $\ell$ avoiding the nine basepoints of the Hesse pencil and the twelve triangle vertices, we see that $\rho|_{\ell}$ has generically four branch values, which are simple and lie outside $\Delta$. 
\end{proof}
\begin{remark}
    The two parameter family of quartics  in \eqref{f4:quartic}  also appear in
\cite[equation~(3)]{DPI}.
\end{remark}  

\begin{definition}
    Define $\Des\subset\M_{3,4}$ to be the Zariski closure of $f_U(U)$, the latter as defined in \autoref{prop: non-empty-quartics}.
\end{definition}

The Desboves map $\delta$ has twelve base points, the vertices of the four
singular triangles of the Hesse pencil. Its restriction to the smooth
curve $A_\ell$ extends uniquely to a morphism. We obtain
\begin{equation}\label{f4:towerA}
 A_\ell\xrightarrow[4]{\ u\ }\ell
       \xrightarrow[3]{\ g\ }\PP^1,
 \qquad u=\delta|_{A_\ell},\quad g=\rho|_\ell,
 \quad \pi=g\circ u=\rho|_{A_\ell}.
\end{equation}
Indeed a general fiber of $u$ consists of the four  preimages under
$[-2]$ on a smooth cubic. A general line avoids the nine base points
of the Hesse pencil, and so does $A_\ell$: those points are fixed by
$\delta$. Consequently $\pi$ has degree twelve and
\[
 \pi^{-1}(t)=A_\ell\cap E_t.
\]

\begin{lemma}\label{f4:branching}
For $\ell\in U$, the map $\pi$ has eight branch values: four of which are the points $t$ such that $E_t$ is tangent to $\ell$, and the other four are where $E_t$ is a triangle, i.e. $t=1, \zeta_3, \zeta_3^2, \infty$. Over the first four branch values, the inertia has
cycle type $2^4 1^4$, and over the latter four it has cycle type $2^3 1^6$.
The points of $P_\ell$ are unramified points over the first four
values, with precisely one over each value.
\end{lemma}
\begin{remark}\label{rmk: tangent-triangle}
    We will sometimes refer to the first four branch points of $\pi: A\to B$ in \autoref{f4:branching} as the \emph{tangency values}, and the latter four as the \emph{triangle values}.
\end{remark}
\begin{proof}
The degree-three map $g$ has four simple critical points, namely the tangencies of $\ell$ to smooth members of the Hesse pencil. If
$\ell\cdot E_t=2p+r$, then $\delta(p)=r$, and
\[
 \pi^{-1}(t)=2[-2]^{-1}(p)+[-2]^{-1}(r).
\]
This gives $2^4 1^4$. Also $p\in A_\ell\cap\ell$, and $p$ is in
the unramified quartet. Conversely a point of $A_\ell\cap\ell$
on a smooth cubic has its tangent contained in $\ell$, unless it
is a flex; the latter case is excluded by the choice of $\ell$.
These are therefore precisely the four marked points.

At a vertex of a singular Hesse triangle, a local parameter for the
pencil is a unit times the product of local equations of the two
sides. The general quartic in \eqref{f4:quartic} passes smoothly
through that vertex, transversely to both sides. Restriction to the
quartic has ramification index two. There are three vertices in
each of the four triangles, giving $2^3 1^6$. These twelve points
are also the simple ramification points of $u$, since $g$ is
unramified over the four singular members. They exhaust its
ramification: $2g(A_\ell)-2+2\deg u=12$.
The total ramification of $\pi$ is $4\cdot4+4\cdot3=28$, equal
to $2g(A_\ell)-2+2\deg\pi$, so there are no other branch values.
\end{proof}

\subsection{Quadratic differentials and their square root covers}\label{section: quad-diff-covers} By \autoref{prop: non-empty-quartics},  $K_A\simeq\mathcal O_A(1)$. Hence
$P\sim K_A$ and $\pi^{-1}(t)\sim3K_A$, and there is a quadratic
differential, unique up to non-zero scaling, with
\begin{equation}\label{f4:qdiv}
 (q_t)=\pi^{-1}(t)-P.
\end{equation}
Explicitly, we can take 
\[
q_t=\left.\frac{x^3+y^3+z^3-3txyz}{ax+by+cz}\right|_{A},
\]
viewed as a meromorphic section of $\mathcal O_A(2)\simeq K_A^2$.
\begin{definition}
    Let $W_{A,P}\subset H^0(A,K_A^2(P))$ be the two dimensional vector subspace of quadratic differentials arising as $t\in \mb{P}^1$ varies. Therefore the map $\pi: A\to \mb{P}^1$ is precisely given by the linear system $|W_{A, P}|$. 
\end{definition}

\begin{proposition}\label{f4:orientationcover}
Suppose that $t\in \mb{P}^1$ is such that $q$ has twelve simple zeroes and four simple poles. Taking a square root of $q$, we obtain a double cover $\phi: X\to A$, along with an abelian differential $\omega$:
\begin{equation}\label{f4:towerX}
 X\xrightarrow[2]{\ \phi\ }A\xrightarrow[12]{\ \pi\ }\PP^1,
 \qquad \phi^*q=\omega^2,
 \qquad f=\pi\circ\phi.
\end{equation}

    Then    $\phi$ has  the sixteen branch points $P\cup \pi^{-1}(t)$. Moreover, $g(X)=13$, and
$\omega$ is holomorphic (i.e. has no poles) and has double zeroes at each point in $f^{-1}(t)$.
\end{proposition}

\begin{definition}\label{defn: triples, qdes, omegades}
    For $\ell$ in $U$ as defined in \autoref{def:desboves-open}, $t\in \mb P^1$ disjoint from the branch values of $\pi$, write $(X_q, \omega_q)$ for the square root double cover of $(A, q_t)$, as given by \autoref{f4:orientationcover}. When the specified $q$ is clear, we sometimes just write $(X, \omega)$. 

Define $\mb T$ to be the moduli space of triples 
\begin{equation}\label{eqn: triples}
    \mb T:=\{(\ell, t_0 , q)|\ell\in U, \quad t_0\in \mb P^1\setminus \on{Br}, \quad \divisor(q)=\pi^{-1}(t_0)-P_{\ell}\}
\end{equation}
where $U$ is the space of lines  as defined in \autoref{def:desboves-open}, $\on{Br}$ denotes the eight branch values of $\pi$, and $q$ is a meromorphic quadratic differential on $A_{\ell}$.

Define $Q\Des$ to be the Zariski closure of the image of the map $\pi_{Q, \mb T}: \mb T\to Q\mscr M_{3,4}(1^{12})$ given by 
\[
(\ell, t_0, q)\mapsto (A_{\ell}, P_{\ell}, q),
\]

Finally, write $\Omega\Des\subset\Omega\M_{13}(2^{12})$ for the locus of square root covers $(X_q,\omega_q)$ of $(A, q)\in Q\Des$--that $X_q$ has genus $13$ is immediate from Riemann--Hurwitz.
\end{definition}

\begin{proposition}
    Each of $Q\Des, \Omega\Des$ is of dimension four.
\end{proposition}
\begin{proof}
     By the discussion at the beginning of \autoref{section: quad-diff-covers}, a $q$ satisfying the condition above is unique up to scaling. Then the space of triples \eqref{eqn: triples} is evidently  four-dimensional: $U$ contributes two dimensions, the choice of $t_0$ contributes one, and the scaling in $q$ contributes the last dimension. We first show that $\pi_{Q, \mb T}$ has finite fibers. Suppose therefore that $(A, P, q)\in Q\Des$ is in the image of this map. The canonical
embedding of $A$ recovers its plane model, and $P$ recovers $\ell$.
Multiplying $q$ by a linear form $L$ defining $\ell$ gives a section of
$K_A^3$. Since restriction is an isomorphism
\[
 H^0(\PP^2,\mathcal O(3))\xrightarrow{\sim}H^0(A,K_A^3),
\]
this section recovers the cubic $E_{t_0}$. An isomorphism of
$(A,P,q)$ therefore identifies the corresponding pairs
$(E_{t_0},\ell)$. The $j$-invariant is nonconstant on the Hesse
pencil, and a smooth plane cubic has only finitely many projective
automorphisms. There are consequently only finitely many possible
$(\ell,t_0,c)$ over a fixed differential. Therefore  $Q\Des$ is of
dimension four. The square root cover construction also has finite
fibers, since a curve of genus thirteen has finitely many
involutions, so $\Omega \Des$ is also of dimension four. 
\end{proof}

\subsection{Monodromy of a general Desbove quartic}
In this section we show that the monodromy group of a general Desboves quartic $\pi: A\to \mb P^1$ is $W(F_4)/\pm I$. More precisely, the action of $W(F_4)/\pm I$ on the fibers of $\pi$ is the action on the short roots of $F_4$. This will be the first hint of the hidden $F_4$-structure.

Note that $\pi^{-1}(t)$ are the twelve poins $[-2]^{-1}(E_t\cap \ell)$. Write  $T=E_t[2]\simeq\mathbf F_2^2$ and choose $p_1,p_2,p_3\in E_t$
whose images under $[-2]$ hit all three points of $E_t\cap\ell$, and such that $p_1+p_2+p_3=0$
 Therefore the twelve points in
 $\pi^{-1}(t)$ form three quartets 
 \[p_1+T, \quad p_2+T, \quad p_3+T.\]
 The sixteen triples
\begin{equation}\label{f4:configuration}
 (p_1+a,p_2+b,p_3+c),\qquad a+b+c=0,
\end{equation}
are collinear, forming sixteen lines. On the other hand,  at each point of $\pi^{-1}(t)$,  exactly four of these sixteen lines above pass through it: such an abstract configuration is called a $(12_4, 16_3)$-configuration. This particular configuration of points on an elliptic curve is known as the \emph{Hesse--Salmon configuration}, which is also abstractly
isomorphic to the \emph{Reye configuration}: 

\begin{proposition}[The Reye realization]\label{prop:reye-realization}
Let $t$ be a regular value of $\pi$ with $E_t$ smooth.
The twelve points of $\pi^{-1}(t)$, together with the sixteen
distinguished triples in \eqref{f4:configuration}, form an incidence
configuration isomorphic to the Reye configuration in $\mb P^3$, which (in its short-root realization)
consists of the twelve points given by the projectivizations of the twelve pairs of
opposite short roots of $F_4$. Thus, after choosing such an
identification, $W(F_4)/\{\pm I\}$ acts faithfully on
$\pi^{-1}(t)$ by permutations preserving the distinguished triples.
\end{proposition}

\begin{proof}
In \cite[\S\S7.3--7.4]{Dolgachev}, Dolgachev shows that projection from a general point of
$\mb P^3$ identifies the Reye configuration in the plane with precisely the Hesse--Salmon configuration. This gives the desired isomorphism of  configurations. The twelve points of the Reye configuration are precisely the projectivizations of the short roots of $F_4$ (i.e. under the map $\mb C^{4}\setminus 0\to \mb P^3$), and the
kernel of the $W(F_4)$-action on them is $\pm I$  \cite[Prop.~3.1 and proof of Thm.~3.2]{dolgachev2025desmic}. The induced action of $W(F_4)/\pm I$ on $\pi^{-1}(t)$ is projective, and hence preserves the sixteen collinear triples.
\end{proof}

\begin{proposition}\label{f4:projectivegroup}
The monodromy group of $\pi$ is $W(F_4)/\{\pm I\}$ via its action
on the twelve short-root lines.
\end{proposition}
\begin{proof}
Let $G$ be the subgroup of the group of permutations on $\pi^{-1}(t)$ preserving the sixteen unordered triples in \eqref{f4:configuration}. We claim that $G$ is
\begin{equation}\label{f4:configgroup}
 V_0\rtimes\bigl(\mathrm{GL}(T)\times S_3\bigr),
\end{equation}
where $V_0:=\{(a,b,c)\in T^3:a+b+c=0\}$.
To see this, note that the quartets are the three maximal sets in
which no two points occur in one of the distinguished triples of \eqref{f4:configuration}, and therefore
an automorphism  permutes the quartets. Each quartet is a torsor for $T$, and after trivializing each torsor by picking an origin in each quartet, preservation of the collinear triples says that the
three automorphisms of the quartets are the same element of $\mathrm{GL}(T)$: indeed, if an automorphism fixes the points of $p_1+T$ pointwise, as well as $p_2$, then it must fix pointwise $p_3-a$, for any $a\in T$, since the latter lies on the line containing $p_1+a, p_2$, and therefore fixes every point of $p_1+T, p_2+T, p_3+T$ pointwise.  Finally, the choice of an origin in each quartet is precisely $V_0$, and assembling these three actions gives the claim. 

The order of $G$ is $16\cdot6\cdot6=576$.
The Reye realization by short-root lines identifies this group with
$W(F_4)/\{\pm I\}$: the latter acts faithfully on that configuration
and has the same order. Thus the actual monodromy $\Gamma$ is a
subgroup of \eqref{f4:configgroup}. Let $Z_A\to \mb P^1$ be the Galois closure of $A$.

By construction, the surjection $\Gamma\to \mathrm{GL}(T)$ corresponds, after choosing a common flex,  to the Galois closure of the degree three cover  $C\to \mb {P}^1$ given by the three non-zero $2$-torsion points of $E_t$. On the other hand, the surjection $\Gamma\to S_3$ corresponds to the Galois closure of the degree three cover $g: \ell\to \mb P^1$. It is straightforward to check that each of these degree three covers is simply branched at their branch points and irredcucible, and hence have monodromy group $S_3$. Note that $\mathrm{GL}(T)\simeq S_3$, and hence $\Gamma$ surjects onto each of $\mathrm{GL}(T)$ and $S_3$. 

We claim that $\Gamma$ surjects onto the product  $\mathrm{GL}(T)\times S_3$; let $H$ denote the image of $\Gamma$ in $\mathrm{GL}(T)\times S_3$. Indeed, the branch values of $C\to \mb P^1$ are precisely the triangle values $t=1, \zeta_3, \zeta_3^2, \infty$ (i.e. where the Hesse member becomes a triangle). By our assumption in \autoref{def:desboves-open}, the branch values of $g: \ell\to \mb P^1$ are disjoint from these. That is,  $C\to \mb P^1$ is unramified above each branch value of $g$, and therefore $H$ contains $\{1\}\times S_3\subset \mathrm{GL}(T)\times S_3$. Since $H$ surjects onto $\mathrm{GL}(T)$ by the previous paragraph, we deduce that $H=\mathrm{GL}(T)\times S_3$, as claimed.
\begin{comment}
The first factor is
the monodromy of $g$, a connected simply branched cubic cover. The
second is the monodromy on the nonzero two-torsion points. For example,
choose the common flex $[1:-1:0]$. Its harmonic polar is $x=y$;
writing $r=z/x$ on that line gives the connected cubic cover
\[
 t=\frac{r^3+2}{3r}.
\]
Its four simple branch values are exactly the four singular Hesse
members. They are disjoint from the branch values of $g$. The two
types of small loops therefore give the two factors separately.
\end{comment}

Now the map $u$ is connected and simply branched, by \autoref{f4:branching}, and so its monodromy is $S_4$. Put $K=\Gamma\cap V_0$. It is invariant under  $\mathrm{GL}(T)\times S_3$. The module $V_0$ has no proper nonzero invariant subspace: from a nonzero vector, adding its image under an exchange of unequal coordinates gives $(d,d,0)$ with $d\ne0$; these vectors and their images span $V_0$. If $K=0$, then $|\Gamma|=36$, and the stabilizer of one quartet has order twelve. It cannot induce $S_4$ on that quartet, contrary to the monodromy of $u$. Hence $K=V_0$, proving
that $G=V_0\rtimes\bigl(\mathrm{GL}(T)\times S_3\bigr)=W(F_4)/\{\pm I\}$, with its action on the twelve short-root lines.
\end{proof}

\subsection{Cubic surfaces and monodromy}\label{f4:cubicsection}
In the previous section we shows that the monodromy of a generic Desboves quartic $\pi: A\to B$ is $W(F_4)/\pm I$. In this section we show that the monodromy of $X\to A\to B$ is $W(F_4)$. This requires the construction of a family of cubic surfaces over $B$, due to Dolgachev, which we now describe.

We keep the notation as in \autoref{section: desboves-fam} and \autoref{section: quad-diff-covers}. So we have the Hesse pencil $\rho: \mb P^2 \dashrightarrow  B$, whose fiber at $t\in B$ is denoted $E_t$.  Let us fix a line $\ell \subset \mb P^2$ and write $A=A_\ell$, $P=P_\ell$, along with the maps 
\[
\begin{tikzcd}[column sep=large]
A
  \arrow[r, "u=\delta|_A"]
  \arrow[rr, bend right=35, "\pi"']
& \ell \arrow[r, "\rho|_\ell"]
& B
\end{tikzcd}
\]
Fix $t_0\in \mb P^1$ with $t_0$ 
distinct from the eight branch values in \autoref{f4:branching}, and  a quadratic
differential $q$ on $A$ with zero divisor $\pi^{-1}(t_0)$. Let $X\to A$ be the square root cover of $A, q$, and write $\iota$ for the covering involution on $X$. We write $f$ for the composition 
\[
\begin{tikzcd}[column sep=large]
 X
  \arrow[r, "\varphi"]
& A \arrow[r, "\pi"]
& B
\end{tikzcd}
\]

The goal of this subsection is to construct a an auxiliary family of cubic surfaces over an open subset of $B$, whose lines will identify
the monodromy of $f$ and, subsequently, the summand of the the Jacobian of $X$ containing $\omega$.

Put
\[
 F_0=x^3+y^3+z^3,\qquad F_{\infty}=3xyz,\qquad F_t=F_0-tF_{\infty}.
\]
\begin{construction}\label{f4:cubicconstruction}
Fix a line $\ell$ avoiding the singular values of the Hesse pencil. Let $B=\PP^1$ be the base of the Hesse pencil, let
$\mathcal E\subset\PP^2\times B$ be its universal cubic, and let
$\Delta\subset B$ be the reduced divisor of its four singular members.
Take the double cover
\begin{equation}\label{f4:doubleplane}
 \mathcal Y\longrightarrow\PP^2\times B
 \quad\text{branched over}\quad
 \mathcal E+(\ell\times B)+\PP^2\times(\Delta+[t_0]).
\end{equation}
The branch divisor has class $(4,6)$, so this cover is defined by
a section of $\mathcal O(2,3)^{\otimes2}$.  So $\mc Y\to B$ is a family of double covers of $\mb P^2$, whose fiber at $t\in B$ is the double cover branched along $\ell \cup E_t$. 
%Thus the construction
%treats the four singular pencil members symmetrically.
Let $B^\circ$ be the complement of $t_0$ and the eight branch values
of $\pi$. For each $t\in B^\circ$, the singularities of the  fiber $\mc Y_t$ are precisely the ordinary double points living over $E_t\cap \ell$. We  resolve these singularities by blowing up along this locus, and contract the strict transform of
the ramification curve over $\ell$: this gives a family of surfaces $S^{}\to B^{\circ}$, whose fiber at $t\in B^{\circ}$ is given by blowing up the $\mc Y_t$ above at the singular points in $\mc Y_t$ lying above $\ell\cap E_t$.
\end{construction}

\begin{theorem}\label{thm: dolgachev-cubic-surface}
    \autoref{f4:cubicconstruction} gives a smooth
family of cubic surfaces $S\to B^\circ$, each with an Eckardt point $o_t$, namely, the image of the contracted (strict transform of the) ramification curve over the line $\ell\subset \mb P^2$.

On the chart $t\neq \infty$, we can write \begin{equation}\label{f4:cubic}
 S_t=\left\{Lw^2=\frac{t-t_0}{t^3-1}F_t\right\}\subset\PP^3.
\end{equation}
The projection map from the Eckardt point $o_t$
\[
\pi_{o_t}: S_t\dashrightarrow \mb P^2
\]
is precisely the double cover $\mc Y_t\to \mb P^2$, under their birational identification as given in \autoref{f4:cubicconstruction}. The involution of this double cover is given by $\tau: w\mapsto -w$.
\end{theorem} 
\begin{proof}
    The first claim follows from (the reversal of) a construction of Dolgachev's: see  \cite[\S9.1.4, discussion following
Proposition~9.1.23]{DolgachevCAG}, in which he constructs, from a cubic surface with an Eckardt point,  a double cover of a plane along the union of a non-singular cubic and a transversal line. 

For the equation of $S_t$, we work on the chart $t\neq \infty$. On this chart,
the double cover $\mc Y$ in \eqref{f4:doubleplane} is given by
\[
 v^2=L F_t(t-t_0)(t^3-1);
\]
note that the zeroes of $t^3-1$ are precisely the finite branch points of $\rho: \ell\to B$. 
Dividing $v$ by $L$ gives the contraction; now writing
$w=v/(L(t^3-1))$  gives precisely \eqref{f4:cubic}. The claims about projection from $o_t$ and the covering involution are straightforward to check.
\end{proof}

By definition of an Eckardt point, the tangent plane to $S_t$ at $o_t$ meets $S_t$ precisely at the three lines $D_1, D_2, D_3$--such a trio of lines is therefore sometimes called a \emph{tritangent trio}: see \cite[\S 9.1.1]{DolgachevCAG}. 

 Since $S_t$ is anti-canonically embedded, the divisor  $D_t:=D_1+D_2+D_3$ is an anti-canonical section of $S_t$, and the classes in $\pic{S_t}$ perpendicular to each of  $D_1, D_2, D_3$ form a $D_4$-lattice. Following the works of Looijenga and Bergvall--Gounelas, we can study a certain period map on this lattice; see especially \cite[p. 91]{BergvallGounelas} where the moduli of anti-canonical sections of this shape is denoted $\mc D_3^{\mathrm{tp}}$. We collect the properties of this family of cubic surfaces and its period map, which  will be crucial for proving the invariance of $\mc N_{F4}$ later on. Recall that a smooth cubic surface in $\mb P^3$ contains twenty-seven lines. 

\begin{proposition}\label{f4:cubicproperties}
For the family of cubic surfaces $S\to B^{\circ}$ in \autoref{thm: dolgachev-cubic-surface}, and any $t\in B^{\circ}$, the following hold:
\begin{enumerate}[label=\textup{(\roman*)}]
\item\label{f4:cubiclines} 
Consider the twenty four lines on $S_t$ distinct from $D_1, D_2, D_3$. The  involution $\tau$ as given in \autoref{thm: dolgachev-cubic-surface}, group them into pairs $C, C'=\tau C$.
Let $\pi_{o_t}: S_t\dashrightarrow \mb P^2$ denote the projection map from the Eckardt point, as in \autoref{thm: dolgachev-cubic-surface}; by the same theorem, the target naturally contains the curves $\ell, A=A_{\ell}, E_t$. The  images, as we range over these twenty-four lines, 
\[
\pi_{o_t}(C)=\pi_{o_t}(C')
\]
 are precisely the twelve tangents $T_pE_t$, with $p\in A\cap E_t$.
The cover of $B^\circ$ parametrizing these twenty-four lines of $S$ is
$f^{-1}(B^\circ)\to B^\circ$, where recall that $f: X\to B$ is the composition $X\xrightarrow[]{\varphi} A\xrightarrow[]{\pi} B$. Under this identification, $\tau$
induces the covering involution $\iota$ of $\varphi: X\to A$.

\item\label{f4:cubiclattice}
The lattice
\[
 \Lambda_t=\langle D_1,D_2,D_3\rangle^\perp
              \subset\operatorname{Pic}(S_t)
\]
is isometric to $D_4(-1)$. The orthogonal projections of the
twenty-four line classes are
\[
 v_C=\frac{[C]-[C']}{2}\in\Lambda_t^{\vee}.
\] 
These twenty-four classes  form the set of  short roots of $F_4$, with the pairing being the negative of the intersection pairing. 
\begin{equation}\label{f4:rootset}
 R=\{\pm e_i\}_{i=1}^4\cup
   \{(\pm e_1\pm e_2\pm e_3\pm e_4)/2\}.
\end{equation}
In particular, $v_{C'}=-v_C$, and $\tau$ acts as $-I$ on $\Lambda_t$.

\item\label{f4:cubicinertia}
Recall that, for a general Desboves quartic $A$, the map $\pi: X\to B$ has nine branch values, namely four \enquote{tangency values},  four \enquote{triangle values} (see \autoref{rmk: tangent-triangle}), as well as $t_0$; note that there is a monodromy action of $\pi_1$ of the complement of these branch values  on $\Lambda_t$. Then the local monodromy on $\Lambda_t$ is a reflection at each
of the four tangency values and each of the four triangle values,
and is $-I$ at $t_0$.

\item\label{f4:cubicperiods}
Restriction of line bundles to $D_t$ takes $\Lambda_t$ to
$\operatorname{Pic}^0(D_t)\simeq\mathbf G_a$. After normalizing this
isomorphism, it extends to a complex-linear map
\[
 \operatorname{per}_t:\Lambda_t\otimes\C\longrightarrow\C
\]
satisfying
\begin{equation}\label{f4:additiveperiod}
 \operatorname{per}_t(v_C)
       =\left.\frac{\omega}{df}\right|_{x_C},
\end{equation}
where $x_C\in f^{-1}(t)$ is the point corresponding to $C$.
Thus the coefficients of $\omega$ on a regular fiber are the
values of one linear functional on the short roots.
\end{enumerate}
\end{proposition}

\begin{proof}
(i) For $p\in A\cap E_t$, put $r=\delta(p)\in\ell$. The tangent
construction gives $T_pE_t\cdot E_t=2p+r$, and hence
\[
 T_pE_t\cdot(E_t+\ell)=2p+2r.
\]
The inverse image of this tangent in the double plane therefore
splits into two rational curves. After resolution and contraction
they are two lines $C,C'$ on $S_t$. The exceptional curves over
$E_t\cap\ell$ become the three lines through $o_t$, as in
\cite[\S9.1.4]{DolgachevCAG}. The twelve distinct tangents give
twenty-four lines, accounting for all lines other than the 
trio of lines $D_1, D_2, D_3$.

To identify the cover of $B^{\circ}$ given by  the twenty-four lines $\{C\subset S_t\}$, we use the tangent construction once
more. Let $\widetilde\delta:\mb C^3\to\mb C^3$ be a homogeneous quartic
lift of \eqref{f4:desboves}. Tangency implies that
\begin{equation}\label{f4:tangentcoefficient}
 \begin{split}
 &F_{\infty}(p)F_0(\lambda p+\mu\widetilde\delta(p))
       -F_0(p)F_{\infty}(\lambda p+\mu\widetilde\delta(p))\\
 &\hspace{20mm}=cF_{\infty}(p)(F_0(p)^3-F_{\infty}(p)^3)\lambda\mu^2
 \end{split}
\end{equation}
for a nonzero constant $c$. Indeed, the left side is a multiple of
$\lambda\mu^2$, whose coefficient is homogeneous of degree twelve
in $p$. It vanishes on each side of each  Hesse triangle:
specializing the tangent construction to a general point of a side
shows that $\delta$ preserves that side. The polynomial defining the union of the sides of the four Hesse triangles is $F_{\infty}(F_0^3-F_{\infty}^3)$, up to a constant. Now comparing 
 degrees proves \eqref{f4:tangentcoefficient}: note that  the coefficient $c$ is non-zero since a tangent to a smooth cubic is not contained in it.
We now rescale $\widetilde\delta$ so that $c=1$. On $E_t$ this gives
\begin{equation}\label{f4:tangentidentity}
 F_t(\lambda p+\mu\widetilde\delta(p))
   =F_{\infty}(p)^3(t^3-1)\lambda\mu^2.
\end{equation}

By adjunction and \eqref{f4:qdiv}, the square-root cover is given
on a local trivialization of $\mathcal O_A(1)$ by
\begin{equation}\label{f4:squarerootmodel}
 \zeta^2=\frac{F_{t_0}(p)}{L(p)}.
\end{equation}
Since $L(\widetilde\delta(p))=0$ on $A$, the two lines above
$T_pE_t$ in \eqref{f4:cubic} have parametrizations
\begin{equation}\label{f4:lineparam}
 [\lambda:\mu]\longmapsto
 [\lambda p+\mu\widetilde\delta(p):\mu b],\qquad
 b=F_{\infty}(p)\zeta.
\end{equation}
This follows from \eqref{f4:tangentidentity} and the equality
$F_{t_0}(p)=(t-t_0)F_{\infty}(p)$. It identifies the two choices of the preimage of $T_pE_t$
with the two square roots in \eqref{f4:squarerootmodel}, compatibly
with their involutions. This proves (i).

(ii) The standard description of the cubic-surface Picard lattice
\cite[\S9.1.1]{DolgachevCAG} identifies the orthogonal complement
of the trio  $\{D_1, D_2, D_3\}$  with $D_4(-1)$. If $C,C'$ meet $D_i$, the
plane containing them cuts out $C+C'+D_i$, so
\[
 [C]+[C']=[D_j]+[D_k],\qquad \{i,j,k\}=\{1,2,3\}.
\]
Their difference is orthogonal to every $D_i$, and therefore
$([C]-[C'])/2$ is the orthogonal projection of $[C]$ to
$\Lambda_t\otimes\Q$. The twenty-four projections are the minimal
vectors of $D_4^\vee$, namely \eqref{f4:rootset}. This proves (ii).
The action is also the standard action of the stabilizer of the
 trio $\{D_1, D_2, D_3\}$, which is $W(F_4)$ by
\cite[Theorem~9.1.9 and Remark~9.1.10]{DolgachevCAG}.

For (iii), apply the Picard--Lefschetz formula for a nodal surface
degeneration \cite[Chapter~1, \S2.5]{huybrechts1945geometry}. Recall that $\pi_{\ell}: A_{\ell}\to B$ has eight branch values, four at $t\in B$ where   $E_t$ is tangent to $\ell$ (the tangency values), and four at $t$ where $E_t$ is a triangle (the triangle values): see \autoref{rmk: tangent-triangle}. 

Let $t_*$ be a tangency value with $p\in E_{t_*}\cap \ell$ the point of tangency, and  $y$  a linear form so that $L=\{y=0\}$. Since $p$ is a point of simple tangency,  we can find a local coordinate $x$ on $\ell$ with $x(p)=0$  and such that  
\[
\frac{F_0|_{\ell}}{F_{\infty}|_{\ell}} -t_*=x^2. 
\]
Now extend $x$ to a local coordinate on the plane. Examining \eqref{f4:cubic}, we see that we can find a unit $u(x,t)$ (at $(p,t_*)\in \mb P^2\times B$), and a regular function\footnote{explicitly, we  take $u=\frac{t-t_0}{t^3-1}F_{\infty}(x,0),\  h=\frac{t-t_0}{t^3-1} \frac{F_t(x,y)-F_t(x,0)}{y}$} $h(x,y,t)$, such that $S_t$ is locally given by 
\[
yw^2-yh(x,y,t)=u(x,t)(x^2-(t-t_*)),
\]
and the  involution $\tau$ acts by $w\mapsto -w$. Then $z=(w^2-h)/u$, a locally defined function on $\mb P^3\times B$,  is a local coordinate near either point of $S_{t_*}$ above $(p, t_*)$, and $S_t$ is locally given by the equation 
\[
x^2-yz=t-t_*,
\]
and hence it has two ordinary double points which are exchanged by $\tau$. 
Let $\delta_{1,2}$ be the vanishing cycles at these nodes, and choose the signs so that $\tau\delta_1=\delta_2$. Since $\Lambda_t$ is the anti-invariant sublattice of
$\operatorname{Pic}(S_t)$, the product of the two Picard--Lefschetz
reflections acts on $\Lambda_t$ as the reflection in
$\delta_1-\delta_2$, as claimed.

We now come to the triangle values, namely the points  $t_*\in \Delta\subset B$. At such a $t_*$, we first consider the auxiliary double cover  gotten by omitting the divisor $\mb P^2\times \{t_*\}$ in \eqref{f4:doubleplane}. So, if $s$ is a local coordinate on $B$ centered at $t_*$, then locally $\mc Y$ is given by an equation 
\[
v^2=sLF_t,
\]
whereas the auxiliary double cover is given by 
\[
v'^2=LF_t.
\]
This auxiliary double cover is a cubic with three ordinary double points, one over each  vertex of the triangle at $t_*$. The three lines through the Eckardt point $o_t$ extend separately and avoid these
nodes, so the three orthogonal vanishing cycles belong to $\Lambda_t$. Their monodromy is $-1$ on their span and $+1$ on
its one-dimensional orthogonal complement. Including back the divisor $\mb P^2\times \{t_*\}$ composes this monodromy with $\tau=-I$ on
$\Lambda_t$, since $v=\sqrt{s}v'$. The result fixes the three-dimensional span pointwise, and acts by $-1$ on its complement, and hence is a reflection. The same argument  applies at the triangle at infinity. At $t_0$ (recall that $t_0$ was fixed at the beginning of \autoref{f4:cubicsection} and defines the quadratic differential $q$) the local family without the vertical
branch component is smooth, so the local monodromy is simply $\tau=-I$.

For (iv), restricting to an anticanonical section gives the usual period homomorphism for a rational surface; see
\cite[\S5.1]{BergvallGounelas}, following the same construction by Looijenga \cite[\S 1.7-1.15]{looijenga1993cohomology} for degree-two Del Pezzo surfaces. Here $D_t$ consists of three
concurrent lines, and
$\operatorname{Pic}^0(D_t)\simeq\mathbf G_a$ by
\cite[Proposition~4.2(6)]{BergvallGounelas}. Classes in $\Lambda_t$
have degree zero on each component, so their restrictions belong
to this group. %Since $\mathbf G_a$ is uniquely divisible, the
%homomorphism extends to rational classes and then complex-linearly.

It remains to check \eqref{f4:additiveperiod}. This will follow from
adjunction and the identity, for any invariant
differential $\nu_t$ on $E_t$, $[-2]^*\nu_t=-2\nu_t$. Let us choose coordinates  $(x: y: z)$ on $\mb P^2$ such that $\ell=\{z=0\}$; 
we keep the notation $F_0, F_{\infty}, F_t$ for the same cubic forms as before but in these coordinates, and therefore the quartic defining $A$ is $F_A=z\circ \tilde{\delta}$. On the chart $z=1$, setting $\eta=\frac{dx}{(F_A)_y}$, we can write
\[
 q=F_{t_0}\eta^2,\qquad \omega=\zeta\eta,
\]
with $\zeta$ the local coordinate on $X$ as in \eqref{f4:squarerootmodel}.
%This fixes the scaling ambiguities of $q$ in $\omega$; 
Note that scaling
$\omega$ will simply rescale the map $\on{per}_t$.
For $p\in A\cap E_t$, write
\[
 \widetilde\delta(p)=h(p)(1:v:0),\qquad b_t(v)=F_t(1,v,0).
\]
On $E_t$ we can take the invariant differential
$\nu_t=dx/(F_t)_y$ on the  chart $z=1$, and a straightforward computation shows that it is given by
\[
\nu_t=-dz/b_t'(v)
\]
at the points $(1: v: 0)\in A\cap E_{\ell}$. Put
\[
 J=(F_A)_x(F_t)_y-(F_A)_y(F_t)_x.
\]
Now on the $x=1$ chart of  $E_t$, the differential of $z\circ\delta$ at $p$ is given by
$dF_A/h(p)$: indeed, write $H=x\circ \tilde{\delta}$, so that $H(p)=h(p)$, and then  $z\circ\delta=F_A/H$, and furthermore
\[
d\left(\frac{F_A}{H}\right) = \frac{dF_A}{H} +  F_A d\left(\frac{1}{H}\right),
\]
where the last term vanishes at $p$ since $F_A(p)=0$ by assumption. 
Now $dF_A=J\nu_t$ and hence
\[
 \delta^*\nu_t=-\frac{J}{h(p)b_t'(v)}\nu_t=-2\nu_t.
\]
On $A$, adjunction gives $d\pi=-J\eta/F_{\infty}(p)$. Combining these
two identities gives
\begin{equation}\label{f4:periodcomparison}
 \left.\frac{\omega}{df}\right|_{x_C}
     =-\frac{F_{\infty}(p)\zeta}{2h(p)b_t'(v)}
     =-\frac{c_C}{2b_t'(v)},\qquad
 c_C=\frac{F_{\infty}(p)\zeta}{h(p)}.
\end{equation}
\begin{comment} By \eqref{f4:lineparam}, the intersection of $C$ with $D_t$ is
$[1:v:0:c_C]$, whereas $C'$ meets it at $[1:v:0:-c_C]$.
The residue generator of the dualizing sheaf of the plane cubic
$D_t=\{F_t(x,y,0)=0\}$ restricts to $dw/b_t'(v)$ on this
component. We normalize the identification
$\operatorname{Pic}^0(D_t)\simeq\C$ by minus one half of this
generator. The additive Abel map then sends
\[
 \left.\frac{[C]-[C']}{2}\right|_{D_t}
 \quad\text{to}\quad
 \frac12\int_{-c_C}^{c_C}-\frac{dw}{2b_t'(v)}
       =-\frac{c_C}{2b_t'(v)}.
\]
Together with \eqref{f4:periodcomparison}, this is
\eqref{f4:additiveperiod}. 
\end{comment}
Let $P=C\cap D_t$ and $P'=C'\cap D_t$. By \eqref{f4:lineparam},
these points lie on the same component of $D_t$, with
$w(P)=c_C$ and $w(P')=-c_C$. Thus $C-C'$ restricts to the divisor
$P-P'$ on $D_t$.

Let $\alpha_t$ be $-1/2$ of the residue differential on $D_t$,
so that on this component (i.e. the one containing $P, P'$) we have 
\[
\alpha_t=-dw/(2b_t'(v)).
\]
We can now use $\alpha_t$
to identify $\operatorname{Pic}^0(D_t)$ with $\mb C$, by sending the class of $P-P'$ to the integral
of $\alpha_t$ from $P'$ to $P$;  we write $\mathrm{per}_t$ for the composition 
\[
\Lambda_t\to \pic^0(D_t) \to \mb C,
\]
with the last map being the identification just discussed. Now 
\[
 \operatorname{per}_t([C]-[C'])
 =\int_{P'}^P\alpha_t
 =-\frac{w(P)-w(P')}{2b_t'(v)}
 =-\frac{c_C}{b_t'(v)}.
\]
Combining with \eqref{f4:periodcomparison}, we obtain
\[
 \operatorname{per}_t\!\left(\frac{[C]-[C']}{2}\right)
 =-\frac{c_C}{2b_t'(v)}
 =\left.\frac{\omega}{df}\right|_{x_C},
\]
as claimed.  This proves (iv).
\end{proof}

\begin{proposition}\label{f4:signedgroup}
For every $(\ell,t_0,q)\in T$ as in \autoref{defn: triples, qdes, omegades}, let
$Z\to B$ be the Galois closure of the degree-$24$ cover
$f=\pi_\ell\circ\phi_q\colon X_q\to B$.
Then $f$ has Galois group $G=W(F_4)$. If $V=\Q^4$ is the
reflection representation of $W(F_4)$ and $H$ is the stabilizer of  a short root, then
$X=Z/H$. The eight monodromy elements at the eight branch values of $\pi: A\to \mb P^1$ are reflections,
and the monodromy at additional branch value of $X\to \mb P^1$ (which is the image of the zeroes of $q$) is $-I$.
\end{proposition}
\begin{proof}
By \autoref{f4:cubicproperties}, the sheets of $f$ correspond to the
twenty-four short roots in the cubic-surface lattice. The monodromy action
preserves the set of three lines (though not necessarily each individual line) through the Eckardt point, and the stabilizer  in $W(E_6)$ of this unordered triple of lines is precisely
$W(F_4)$ \cite[Theorem~9.1.9 and Remark~9.1.10]{DolgachevCAG}.
Thus the monodromy group $G$ is a subgroup of $W(F_4)$, and its
action on antipodal pairs is the monodromy of $\pi$. This image
is all of $W(F_4)/\{\pm I\}$ by \autoref{f4:projectivegroup}.
Inertia at $t_0$ exchanges every pair, since $q$ has a simple zero
at each point of $\pi^{-1}(t_0)$. It is therefore $-I$, and
$G=W(F_4)$. A sheet stabilizer is the stabilizer of a short root,
so $X=Z/H$.

The remaining  assertions about local monodromies follow from
\autoref{f4:cubicproperties}. There are no other branch values,
since \autoref{f4:branching} gives the branch values of $\pi$ and
$\phi$ is branched precisely over $P$ and $\pi^{-1}(t_0)$.
\end{proof}

\subsection{A correspondence on $X\times X$}
It turns out that the differential $\omega$ on $X$, as defined in \autoref{f4:orientationcover}, when viewed as a differential on $\Jac(X)$, is supported on an isogeny factor that is an abelian surface. Up to isogeny, it is easy to describe this abelian surface: it is given by the polarized weight one Hodge structure
\[
M=\Hom_G(V, H^1(Z)),
\]
which turns out to be the Hodge structure of an abelian surface. 

However, it will be convenient for us to construct the abelian surface more geometrically, as the image of an algebraic
correspondence on $X$. On an unramified
fiber of $f$, label the sheets by \eqref{f4:rootset}. Define a
correspondence $D\subset X\times_{\PP^1}X$ by the condition
\[
 (x_r,x_s)\in D\quad\Longleftrightarrow\quad (r,s)=1/2,
\]
and take its closure. This is algebraic: it is the union of the
components corresponding to this monodromy-invariant orbit of ordered
pairs. It is symmetric and has degree eight over either factor.
Let $D_*\in\operatorname{End}(\Jac(X))$ be the endomorphism given by $D$, 
and let $\iota$ denote the orientation involution and its action on
the Jacobian.

\begin{proposition}\label{f4:projector}
The rational endomorphism
\begin{equation}\label{f4:e}
 e=\frac1{12}(1-\iota)(2+D_*\in\operatorname{End}^0(\Jac(X))
\end{equation}
is a symmetric (i.e. self-adjoint for the Rosati involution) idempotent. Its image
\begin{equation}\label{f4:BX}
 B_X=\operatorname{im}\bigl((1-\iota)(2+D_*):\Jac(X)\to\Jac(X)\bigr)
\end{equation}
is an abelian surface contained in $\operatorname{Prym}(X/A)$.
Writing $M_V=\Hom_G(V,H^1(Z,\Q))$, the cohomology of $B_X$ is the
polarized rational Hodge summand
\begin{equation}\label{f4:hodgeimage}
 eH^1(X,\Q)=(V\otimes M_V)^H,\qquad
 \dim_\Q M_V=4,\quad h^{1,0}(M_V)=h^{0,1}(M_V)=2.
\end{equation}
\end{proposition}
We postpone the proof of this proposition and first record some definitions for later use.
\begin{definition}\label{defn: sub-vhs, S_q}
    Let $\mb T$ be as in \autoref{defn: triples, qdes, omegades}, and let $p\colon\mathcal X\to \mb T$ be the family whose fiber over
$(\ell,t,q)$ is the square-root cover $X_q$. After passing to
a finite  cover of $\mb T$, the correspondence $D$ is defined
on this family. Its projector $e$ defines a two dimensional abelian subscheme $B_{\mc X}\subset \on{Jac}(\mc X/\mb T)$, and therefore a rank-four sub-variation of Hodge structures 
 $S=e(R^1p_*\mathbb Q)$ of $R^1p_*\mathbb Q$. The fiber of $S$ at $(\ell, t, q)$ is given by 
\[
  S_q=eH^1(X_q,\mathbb Q)\subset H^1(X_q,\mathbb Q)^-
\]
where the last inclusion follows from the claim in \autoref{f4:projector} that $B_{X_q}$ lies in the Prym. %The inclusion follows from $\iota e=-e$.
\end{definition}

We first record the multiplicity calculation in a form that also
applies to the other reflection groups in this paper.

\begin{lemma}\label{f4:multiplicitylemma}
Let $Z\to\PP^1$ be a connected $G$-Galois cover with inertia
generators $g_1,\ldots,g_b$. Let $K$ be a field. For a nontrivial absolutely irreducible
rational representation of $G$ on a $K$-vector space $V$,
\begin{equation}\label{f4:CW}
 m_V:= \dim\Hom_G(V,H^1(Z,K))
 =-2\dim V+\sum_{j=1}^b\operatorname{codim}V^{g_j}.
\end{equation}
If $K$ is a subfield of $\mb{R}$, then the multiplicity of $V\otimes \mb C$ in $H^{1,0}(Z)$ (and therefore also in $H^{0,1}(Z)$) is $m_V/2$.
\end{lemma}
\begin{proof}
See \cite[Lemma 2.1]{Apisa} for the statement concerning $m_V$ (loc.cit. only states the version with $\mb C$-coefficients but the proof translates identically to our setting). The second claim follows immediately from the assumption that $V$ is isomorphic to its complex conjugate.
%The multiplicity space is the first parabolic cohomology of the
%associated local system on the punctured sphere. Its extension by
%invariant stalks has Euler characteristic
%$(2-b)\dim V+\sum_j\dim V^{g_j}$. Its zeroth and second
%cohomology vanish, since $V$ is nontrivial and irreducible. Negating
%the Euler characteristic gives \eqref{f4:CW}. Complex conjugation
%exchanges the two Hodge summands and preserves the real representation
%$V$, proving equality of their dimensions.
\end{proof}

\begin{proof}[Proof of \autoref{f4:projector}]
Recall that $R$ denotes the set of short roots for $F_4$, as explicitly given in \eqref{f4:rootset}. Let $J$ be the antipodal permutation matrix on $\Q^R$, and let
$A_D$ be the matrix (with rows and columns both indexed by elements of $R$) recording roots with inner product $1/2$: that is 
\[
A_{r,s}=1 \quad \text{if} \quad \langle r, s\rangle =\frac{1}{2},
\]
and is zero otherwise.  A straightforward check shows that the  matrix
 $E:= (1-J)(2I+A_D)/12$ has $(r,s)$ entry $(r,s)/6$. The identity $\sum_{r\in R}rr^{\mathsf T}=6I$ then shows that
$E$ is the orthogonal projector onto the four-dimensional
space of functions $r\mapsto(r,v)$. Therefore $E$ is a symmetric matrix which is a projector   onto the standard constituent of $\Q[G/H]$; here $G=W(F_4)$ and $H$ is the stabilizer of a short root.

 This implies the same for $e$: that is, $e$ is symmetric for the Rosati involution,  and that it is an idempotent with
 \[
 eH^1(X, \mb Q)=(V\otimes M_V)^H,
 \]
 as in  \eqref{f4:hodgeimage}.

Now $M_V$ has a natural Hodge structure; using \autoref{f4:multiplicitylemma} and the fact that $Z\to \mb P^1$ has eight local monodromies which are reflections, and one central one, we deduce immediately
\[
\dim_{\mb Q} M_V=4.
\]
Moreover, since the standard representation $V$ of $W(F_4)$ is defined over $\mb Q$, \autoref{f4:multiplicitylemma} further implies $h^{1,0}(M_V)=h^{0,1}(M_V)=2$. Now, since $\dim V^H=1$, the image  $eH^1(X)=(V\otimes M_V)^H$ has dimension four, and therefore the image $B_X$ as defined in \eqref{f4:BX} is an abelian surface. 
%An image of a homomorphism of abelian varieties is connected; thus no choice of an isogeny factor is needed to define $B_X$. Symmetry of $D$ and commutationwith $\iota$ make $e$ Rosati self-adjoint. 
Finally,
$\iota e=-e$, and hence $B_X$ is contained in the Prym, as required.
\end{proof}

%The correspondence is compatible with variation in the family. After a finite marking cover, its cycle is defined relatively, and the projector gives a flat rational polarized subsystem $S\subset R^1p_*\Q$ of rank four. Equivalently, the image abelian surfaces form an abelian subscheme of the relative Jacobian on this open set. The construction therefore gives both a variation of Hodge structures and a family of abelian surfaces.

\subsection{The projector and the differential}
We now apply the restriction map constructed in
\autoref{f4:cubicproperties}. By \eqref{f4:additiveperiod}, on each
regular fiber the coefficients of $\omega$ are the values of the
linear functional $\operatorname{per}_t$ on the short roots. This
is the geometric input for both proofs below.

\begin{proposition}\label{f4:omegasupport}
The projector of \autoref{f4:projector} satisfies
$e\omega=\omega$. In particular, $\omega$ comes from a holomorphic
one-form on $B_X$, under the rational isogeny decomposition of
$\Jac(X)$.
\end{proposition}
Here and below the action on a differential means the action induced
by the corresponding rational endomorphism of the Jacobian.

\begin{proof}
For every short root $r$,
\[
 \sum_{\substack{s\in R\\(r,s)=1/2}}s=4r.
\]
Indeed the stabilizer of $r$ fixes the sum, so it is a multiple of
$r$; taking its inner product with $r$ gives $8/2=4$.
By \eqref{f4:additiveperiod}, the trace of $\omega$ under the
correspondence $D$ is therefore $4\omega$ on every regular fiber.
Hence $d\omega=4\omega$ everywhere. Since $\iota\omega=-\omega$,
formula~\eqref{f4:e} gives $e\omega=\omega$.
\end{proof}
\begin{comment}
\begin{proof}[Second proof]
Choose a base coordinate in which the central branch value $t_0$
is finite. The zero divisor of $\omega$ is the entire fiber
$f^*(t_0)$. Consequently
\[
 \beta=\frac{\omega}{f-t_0}
\]
is holomorphic. Every component of the correspondence defining $e$
lies over the base of $f$, so its action on meromorphic differentials
commutes with multiplication by functions of $f$. Thus
\[
 e\omega=(f-t_0)e\beta.
\]
The left-hand side is holomorphic and vanishes along $f^*(t_0)$.
Since $K_X-f^*(t_0)$ is trivial, this says $e\omega=\lambda\omega$
for a scalar $\lambda$. Idempotence gives $\lambda\in\{0,1\}$,
and $\lambda$ is locally constant on the connected family.

To exclude $\lambda=0$, it suffices to work at one regular fiber
of one member. Write $a_r=\operatorname{per}_t(r)$. This vector is
nonzero by \eqref{f4:additiveperiod}. The matrix of $e$ on the
fiber is $E_{rs}=(r,s)/6$, as shown in the proof of
\autoref{f4:projector}. The identity
$\sum_{s\in R}ss^{\mathsf T}=6I$ implies $Ea=a$ for every vector
of values of a linear functional on $R$. Hence $e\omega$ is nonzero
on this fiber, and $\lambda=1$ throughout the family.
\end{proof}

The second proof uses the restriction-period comparison only to
establish nonvanishing at one regular fiber. The canonical-divisor
argument and idempotence then determine the eigenvalue on the family.
\end{comment}
\begin{corollary}\label{f4:span}
The conjugates of the pullback of $\omega$ to $Z$ span a copy of
$V_\C$. Its stabilizer in $G$ is $H$.
\end{corollary}
\begin{proof}
The pullback lies in $(V_\C\otimes M_{V,\C})^H$ by
\autoref{f4:omegasupport}. Since $V^H$ is the line spanned
by the chosen short root $r_0$, it is $r_0\otimes m$ for some
nonzero $m$. Its conjugates span $V_\C\otimes m$, and its
stabilizer is exactly the stabilizer of $r_0$.
\end{proof}

\subsection{Period linearity and $\GL$-invariance}
We will use the following criterion of McMullen--Mukamel--Wright to prove $\GL$-invariance. Here a complex subspace of relative cohomology is said to be defined over a  number field $K$ if it is obtained by extension of scalars from a
$K$-subspace of $H^1(X,\Sigma;K)$.

\begin{theorem}[McMullen--Mukamel--Wright \cite{MMW}, Theorem~5.1]
\label{f4:MMW}
Let $M\subset\Omega\M_g(k_1,\ldots,k_n)$ be an algebraic
subvariety, and suppose every irreducible component of $M$ has
complex dimension at least $d$. Assume that each $(X,\omega)\in M$
admits a complex $d$-dimensional subspace
\[
 S_{X,\omega}\subset H^1(X,Z(\omega);\C)
\]
defined over a real number field and containing $[\omega]$.
Then $M$ has dimension $d$ and, in each sufficiently small period
chart, is a finite union of complex linear subspaces defined over
$\R$.
\end{theorem}

The field and the subspace in this statement may depend on
$(X,\omega)$. For a subvariety closed in its stratum, this local
linearity implies $\GL$-invariance, as explained in
\cite[equation~(5.1)]{MMW}.

\begin{proposition}\label{f4:invariance}
The loci $Q\Des \subset Q\mscr M_{3,4}(1^{12})$ and $\Omega\Des\subset \Omega\mscr M_{13}(2^{12})$ are
 invariant subvarieties. Each  is of rank two,
relative dimension zero, and has field of definition $\Q$ in period
coordinates.
\end{proposition}
\begin{proof}
Let $\mb T$ be as in \autoref{defn: triples, qdes, omegades}, and write $M$ for the image of $\mb T$ in $\Omega \Des$. For each $(X, \omega)\in M$, choose a triple in $\mb T$ mapping to it, and let $S=eH^1(X, \mb Q)$ be the four-dimensional summand of \autoref{defn: sub-vhs, S_q} for this triple. Then $S$ lies in the $(-1)$-eigenspace of the covering involution $\iota$. Write $\Sigma$ for the zeroes of $\omega$. Since, by construction,  $\iota$ fixes each point of $\Sigma$, it acts trivially on the  kernel $H^0(\Sigma;\Q)/\Q$ of
the map 
\[
H^1(X,\Sigma;\Q)\to H^1(X;\Q).
\]
Therefore this latter map induces an isomorphism of the $(-1)$-eigenspaces of $\iota$; write $S_{X, \omega}\subset H^1(X, \Sigma; \mb Q)$ for the lift of $S$  given by this isomorphism.

\begin{comment}Suppose $(X, \omega)\in M$, and let $\Sigma$ be the zeros of $\omega$. The kernel of
$H^1(X,\Sigma;\Q)\to H^1(X;\Q)$ is
$H^0(\Sigma;\Q)/\Q$. The covering involution of $X\to A$ fixes every point of $\Sigma$,
so this kernel is invariant, whereas $S$ is anti-invariant. Write $S\subset H^1(X, \mb Q)$ for the four-dimensional subspace defined in \autoref{defn: sub-vhs, S_q}. Since $S$ is anti-invariant with respect to $\iota$,
it has a canonical lift to relative cohomology: denote this by $S_{X, \omega}\subset H^1(X, \Sigma; \mb Q)$.
\end{comment}

By \autoref{f4:omegasupport}, the relative class of $\omega$
belongs to this lift. In a simply connected family chart its periods
therefore lie in a fixed rational four-plane. The dimension calculation
shows that its image contains an open subset of that plane.

We verify the support condition also at points of the stratum
closure. The image is algebraically constructible, so its closure
has a dense algebraic open contained in the image. In a small
period chart, take an irreducible analytic branch of the closure.
The smooth part of the branch away from the algebraic boundary
is connected after shrinking. Its period tangent plane is locally
constant and therefore equals one rational four-plane. The
identity theorem extends the equations of this plane across the
branch. Thus every point of $\Omega\Des$ has its relative period
class in a rational four-plane.

\autoref{f4:MMW} now applies to $M\subset\Omega\mscr M_{13}(2^{12})$,
$d=4$, and $S_{X, \omega}\subset H^1(X, \Sigma; \mb Q)$ as above. It gives local linearity of $M$, and therefore that the topological closure of $M$ is
$\GL$-invariant, which must then be precisely $\Omega\Des$. 

The same conclusion holds for $Q\Des$, since the
orientation-cover construction is equivariant and its local period
coordinates are the anti-invariant relative periods on $X$.

The  projection to absolute cohomology of $S_{X, \omega}$ is precisely $S$, of complex
dimension four, and the kernel of the map is trivial. Therefore the rank is
 two and the relative dimension is zero. Moreover $S_{X, \omega}\subset H^1(X, \Sigma; \mb Q)$ is a rational subspace and hence the field of definition is $\Q$.
\end{proof}
The following is an immediate consequence of \autoref{f4:invariance}.
\begin{corollary}\label{cor:desboves-projector-specialization}
Let $(X,\omega)\in\Omega\Des$ (possibly not in the image of $\mb T$), and fix a local analytic branch
$\mathcal B$ of $\Omega\Des$ at $(X,\omega)$ in a  period
chart. Along $\mathcal B$, the projector $e$ of
\autoref{f4:projector} extends uniquely to a flat rational
projector on absolute cohomology. Its value at $(X,\omega)$ is
a Hodge endomorphism of $H^1(X, \mb Q)$ whose image is a four-dimensional summand
of, which  contains $[\omega]$ after complexifying. In particular, this summand defines an abelian sub-surface of $\Jac(X)$.
\end{corollary}

\begin{corollary}\label{f4:geodesic}
The variety $\Des$ is a totally geodesic algebraic
surface in $\M_{3,4}$ for the Teichm\"uller metric.
\end{corollary}
\begin{proof}
Note that the  locus $Q\Des$ lies in the \emph{principal stratum}
$Q\M_{3,4}(1^{12})$, meaning that the generic differential has a simple pole at each marked point and simple zeroes elsewhere. The principal-stratum projection theorem of
Kahn--Wright \cite[Proposition 1.5]{KW} then applies to the invariant fourfold of
\autoref{f4:invariance}; the image of its projection to $\mscr M_{3,4}$ is therefore totally geodesic and has half that dimension, as required. 
%Labelling the poles is a finite etale operation on this stratum and does not change the local assertion.
\end{proof}

\subsection{Primitivity and Teichm\"uller curves}
\begin{proposition}\label{f4:primitive}
A very general point of $\Omega\Des$ is not the covering of a translation surface, with covering degree greater than one.
\end{proposition}
\begin{proof}
We may work  on the non-empty open subset of $\Omega \Des$ consisting of $(X, \omega)$ such that the map $f: X\to \mb P^1$ has full monodromy $W(F_4)$. In a marked period chart,
avoid the countably many proper subspaces
$S_\C\cap T_\C$, where $T\subset H^1(X,\Q)$ is rational and does
not contain $S$. Suppose that $\omega=p^*\theta$ for a map $p:X\to Y$; we aim to show $\deg p=1$.  Note that $T=p^*H^1(Y,\Q)$ contains $[\omega]$, and hence contains $S$.
As this is a Hodge inclusion, both holomorphic forms in $S^{1,0}$
descend to $Y$.

Now choose the coordinate on the base of $f$ so that its central
branch value is a finite number $a$. The form
$\beta=\omega/(f-a)$ is holomorphic: at a point of $\Sigma$ the
numerator and denominator both vanish to order two; at a pole of
$f$ division creates a zero. Multiplication by a base function
commutes with $G$, so $\beta\in S^{1,0}$. The independent forms
$\omega,\beta$ span this two-dimensional space. Their ratio shows
that $f=a+\omega/\beta$ factors through $Y$.

Let $Z$ be the Galois closure of $f$ and write $X=Z/H$.
The intermediate curve $Y$ corresponds to a subgroup $K\supset H$.
Because the actual differential descends to $Y$, $K$ fixes its
pullback to $Z$. By \autoref{f4:span} that stabilizer
is precisely $H$: it is the stabilizer of a nonzero short-root
vector, not merely its line. Thus $K=H$ and $\deg p=1$, as required.
%This proves period-generic primitivity. To obtain algebraic very generality, fix a degree and a topological covering type. The translation-cover locus is algebraically constructible using its Hurwitz space and the equation $\omega=p^*\theta$. It cannot be dense, since a dense constructible set contains an open subset, contrary to the argument above. Its algebraic closure is therefore proper. There are countably many such types; their proper closures, together with the complement of the full-monodromy open, give the required exceptional set.
\end{proof}

\begin{corollary}\label{f4:densecurves}
The locus $\Omega\Des$ contains a dense union of
closed $\GL$ orbits of nonarithmetic Teichm\"uller curves.
Infinitely many of these Teichm\"uller curves are  primitive: in fact, 
the primitive ones are already dense.
\end{corollary}
\begin{proof}
We work on the Zariski dense open of $\Omega \Des$ consisting of those $(X, \omega)$ where $f: X\to \mb P^1$ has full $W(F_4)$-monodromy. The rank-two, degree-one case of
\cite[Theorem~1.7 and Lemma~6.2]{EFW} gives a dense union of
codimension-two rank-one eigenform loci for real quadratic
multiplication on the rational rank-four support. Since the ambient
relative dimension is zero, each component has dimension two, and is one closed $\GL$ orbit; moreover, its field of definition has degree two, so the Teichm\"uller curve is
nonarithmetic.

To prove primitivity of such a Teichm\"uller curve, let $\omega$ be such an eigenform, and let $E\subset S_\R$ be
its two-dimensional real eigenspace, with $S\subset H^1(X; \mb Q)$ the four-dimensional subspace as in \autoref{defn: sub-vhs, S_q}. The real and imaginary parts
of $\omega$ span $E$. A rational subspace containing $\omega$
therefore contains $E_\C$, and  since its defining equations are
rational, it must also contain the Galois-conjugate of $E_{\mb C}$, and hence
all of $S$. The proof of \autoref{f4:primitive} now applies
at this point. 
\begin{comment}Primitivity is
preserved along a $\GL$ orbit. The dense eigenform union meets
every open subset of the full-monodromy open, and the resulting
primitive closed orbits are therefore dense in the fourfold.
A finite union of closed two-dimensional orbits cannot be dense
in a four-dimensional variety, proving infinitude.
\end{comment}
\end{proof}
\begin{proof}[Proof of \autoref{thm:F4}]
%and \autoref{cor:curves}] 
As readily anticipated by the reader, we take $\mc N_{F4}$ and $\widetilde{\mc N}_{F4}$ to be $Q\Des\subset Q\mscr M_{3,4}(1^{12})$ and $\Omega \Des\subset \Omega\mscr M_{13}(2^{12})$, respectively: these varieties are defined in \autoref{defn: triples, qdes, omegades}. That these are four dimensional invariant subvarieties, with rank two and field of definition $\mb Q$, is the content of \autoref{f4:invariance}. 

Now total geodesicity of $\Des$ is \autoref{f4:geodesic}, while primitivity follows from \autoref{f4:primitive}. It remains to check that $\mscr T_{\Des}$ is not isomorphic to any traditional Teichm\"uller spaces; this follows from the same argument as in \cite[\S 7]{MMW}, which proceeds by analyzing \emph{vertices of a norm}. For  dimension reasons, it suffices to check that $\mscr T_{\Des}$ is not isomorphic to $\mscr T_{0,5}\simeq
\mscr T_{1,2}$, and we now check this. 

At a general point $(A,P)\in \Des$,
the  space $W_{A,P}$ (i.e. the fiber of $Q\Des$ at $(A, P)$, union zero) carries the norm $\|q\|=\int_A|q|$,
and its members satisfy $(q_t)=\pi^{-1}(t)-P$. For each of the eight
branch values $t$ of \autoref{f4:branching}, choose a simple ramification
point $x$ over $t$; again by \autoref{f4:branching}, $\pi$ is unramified at the points of $P$, and hence $x\notin P$. We have $\operatorname{ord}_x(q_t)=2$
and $\operatorname{ord}_x(q_s)=0$ for $s\ne t$. Thus the norm fails to
be $C^2$ at these $q_t$'s by \cite[Lemma~7.2]{MMW}. Away from the eight lines spanned by these eight $q_t$'s,
all zeros and poles of the quadratic differentials are simple, so the norm is real-analytic. Hence the
 norm  $\|\cdot \|$ on $W_{A, P}$ has eight vertices, whereas at every point of
$\mscr T_{0,5}$ it has five \cite[Theorem~7.1]{MMW}. Since
$\mscr T_{\Des}$ is totally geodesic, its Teichm\"uller metric agrees
with its intrinsic Kobayashi metric, so a biholomorphism would preserve
the vertex count. We have therefore ruled out an isomorphism between $\mscr T_{\Des}$ and $\mscr T_{0,5}, \mscr T_{1,2}$, as required.
\end{proof}
\begin{proof}[Proof of \autoref{cor:curves}]
This is immediate from \autoref{f4:densecurves}.
\end{proof}
\section{Billiards and explicit Teichm\"uller curves}
In this section we construct a  planar  hexagon and a planar annulus whose unfolding give Teichm\"uller curves inside $\widetilde{\mc N}_{F4}$. These give rise to billiards with optimal dynamics. We prove that the hexagon billiard is the unique polygonal billiard whose unfolding is a Teichm\"uller curve on $\widetilde{\mc N}_{F4}$; this is somewhat surprising since in all previous known examples of an invariant subvariety densely populated by Teichm\"uller curves, one can find infintiely many  coming from billiards: see \autoref{rmk: unique-billiard} for details on such examples. From the  hexagonal billiard, we then construct in \autoref{section: explicit-teich-curves} a family of explicit Teichm\"uller curves, which we term the \emph{corona series}. 

We thank Curt McMullen for extensive questions and discussions about such polygonal billiards and explicit Teichm\"uller curves. The study of billiards is intertwined with that of flat surfaces from the very beginning, and there are many fascinating topics in this area. For example, Zorich's computer experiments with interval exchange transformations \cite{Zorich-interval-exchange} in the 90's led to the introduction of the Kontsevich--Zorich cocycle and the study of its Lyapunov exponents \cite{KontsevichZorich1997}, which have been intensively studied since; for more details, we refer the reader to Zorich's beautiful survey  \cite{Zorich-survey-flat-surfaces}, especially Section 2.1 therein.

\subsection{A special line $\ell$}\label{section: special-line}
Our first goal is to find a very symmetric point in $\Des$. Since $(A,P)\in \Des$ is determined by  a line in $\mb P^2$, our goal is to find a special line with respect to the Hesse pencil.  Recall that for a  smooth cubic and a chosen flex $O$ on it, the \emph{harmonic polar} with respect to $O$ is the line containing the three non-zero $2$-torsion points.    Then a natural candidate for a special line is recorded by the following 
\begin{proposition}\label{prop: harmonic-line}
    After choosing the common flex $O:=[0: 1: -1]\in \mb{P}^2$  of the cubic curves $E_t$, the line 
    \[
    \ell = \{y=z\}
    \]
    is the harmonic polar of every smooth member $E_t$. The  Hesse pencil has the commuting automorphisms 
\[
\sigma: [x:y:z]\mapsto [x: z: y], \qquad \tau: [x:y:z]\mapsto [\zeta_3x: y: z],
\]
    of order two and three respectively; here $\zeta_3=e^{2\pi i/3}$. More precisely, $\sigma$ acts as negation on each smooth $E_t$, with $O$ as origin, and $\tau$ sends $E_t$ to $E_{\zeta_3 t}$. Both $\sigma$ and $\tau$ preserve $\ell$. 
\end{proposition}

\begin{definition}
    We write $\ell_{\dmd}$ for the line ${y=z}$, and $(A_{\dmd}, P_{\dmd})$ for the corresponding genus three curve with four marked points:  
    \[
    (A_{\dmd}, P_{\dmd}):= (\delta^{-1}(\ell_{\dmd}), \delta^{-1}(\ell_{\dmd})\cap \ell_{\dmd})).
    \]
    It is straightforward to check that $A_{\dmd}$ is smooth, and that $P_{\dmd}$ consists of four distinct points.
\end{definition}

\begin{remark}
    We have chosen  the subscript $\dmd$ for its appearance in string harmonics notation. We hope the reader, especially more musically inclined ones, will forgive us for this.
\end{remark}
\begin{remark}
    Note that the map $\pi=\delta|_{A_{\dmd}}: A_{\dmd}\to \ell_{\dmd}$ has fiber over $\lambda \in \ell_{\dmd}$ the four points of the Hesse member $E_{\rho(\lambda)}$ of order exactly four. Consequently, the monodromy of $\pi$ actually drops from $W(F_4)/\pm I$ to $\SL(\mb Z/4\mb Z)$. So $(A_{\dmd}, P_{\dmd})$ is  a very special point of $\Des$ in the sense of monodromy also!
\end{remark}
\begin{proposition}
    The maps $\sigma, \tau$ of \autoref{prop: harmonic-line} induce automorphisms of $A_{\dm}$ of order two and order three, respectively. 
\end{proposition}
\begin{definition}
    Write $\rho$ for the automorphism of $A_{\dm}$ given by $\sigma \tau$. 
\end{definition}

\subsection{The hexagon differential}\label{section: hexagon-differential}
To specify the quadratic differential on $A_{\dmd}$, it suffices to pick a member $E_t$.  There are two evident choices, namely the ones with $j$-invariant $0$ and the one with $j$-invariant $1728$. It turns out that the former choice gives the planar hexagonal billiard, and the latter gives an annulus billiard. These members of the Hesse pencil are also called the \emph{equianharmonic cubics} and the \emph{harmonic cubics}, respectively: see \cite[p. 240]{dolgachev-hesse}. 

Another reason for looking at the equianharmonic cubics is that we want the resulting differential to be symmetric under $\sigma, \tau$, and so we should pick the $E_t$ which is invariant under $\tau$ (invariance under $\sigma$ is automatic), namely $E_0=V(x^3+y^3+z^3)$ (or $E_{-2}, E_{-2\zeta_3}, E_{-2\zeta_3^2}$ for a primitive third root of unity, all of which have $j$-invariant $0$). 
\begin{definition}\label{defn: hexagon-diff}
    Let $q_{\hexsub}$ be a quadratic differrential (which is unique up to scaling) with simple zeroes at $A_{\dmd}\cap E_0$ and simple poles at $P_{\dmd}$. Let $(X_{\hexagon}, \omega_{\hexagon})$ be the square root double cover of $(A_{\dm}, q_{\dm})$.

    If we work  in the  local coordinates 
\[
u:= \frac{x}{z}, \qquad v:= \frac{y}{z},
\]
then $A_{\dmd}$ has equation 
\begin{equation}\label{eqn: a-dmd-affine}
   u^3(v+1) = v^3+v, 
\end{equation}
and we will make the choice
\[
q_{\hexagon} = \frac{u^3+v^3+1}{9u^4(v-1)(v+1)^2} (dv)^2.
\]
Then the cover  $X_{\hexagon}\to A_{\dmd}$ may be written as
\begin{equation}\label{eqn: x-hexagon-affine}
    w^2=(v-1)(u^3+v^3+1).
\end{equation}

That is, the affine part of $X_{\hexagon}$ is given by $(u,v,w)$ satisfying both \eqref{eqn: a-dmd-affine} and \eqref{eqn: x-hexagon-affine}.
\end{definition}
\begin{proposition}\label{prop: twelve-differential}
    We have:  
    \begin{enumerate}
        \item $q_{\dmd}^6$ descends to a twelve differential $\xi_{12}$ on the  quotient $A/\langle\sigma, \tau \rangle \simeq \mb{P}^1_{s}$, and the canonical root cover of $\xi_{12}$ is precisely $(X_{\dmd}, \omega_{\dmd}).$
        \item The coned sphere has cone points and angles as specified in \autoref{table:cones}.
        \begin{table}[tb]
\centering
\caption{The quotient sphere, in cyclic order on $\PP^1(\R)$.}
\label{table:cones}
\begin{tabular}{c r c c}
\hline
Point $s$ & Order of $\xi_{12}$ & Cone angle & Polygon angle\\
\hline
$\infty$ & $-8$ & $2\pi/3$ & $\pi/3$\\
$-1-\sqrt3$ & $6$ & $3\pi$ & $3\pi/2$\\
$-2$ & $-11$ & $\pi/6$ & $\pi/12$\\
$0$ & $-8$ & $2\pi/3$ & $\pi/3$\\
$-1+\sqrt3$ & $6$ & $3\pi$ & $3\pi/2$\\
$2$ & $-9$ & $\pi/2$ & $\pi/4$\\
\hline
\end{tabular}
\end{table}
    \end{enumerate}

\end{proposition}

\begin{proof}
Consider the map  
\[
(u,v)\mapsto s:=v+\frac{1}{v}
\]
from $A_{\dm}$ to $\mb{P}^1_s$.
It is easy to check that this map has degree six, and $s$ is invariant under the $\rho$-action. Therefore $\mb{P}^1_s=A_{\dm}/\langle\rho\rangle$. 

Write $N(v):=v^4+2v^3+2v+1$. Then, on $A_{\dm}$, we have 
\[
F_0= \frac{N(v)}{v+1}, \qquad s^2+2s-2 = \frac{N(v)}{v^2}, \qquad ds = \frac{v^2-1}{v^2}dv. 
\]
It is straightforward to check that 
\[
q_{\hexagon}^6 = \frac{(s^2+2s-2)^6}{3^{12}s^8(s-2)^9(s+2)^{11}}(ds)^{12}, 
\]
and hence $q_{\hexagon}^{6}$ descends to $\mb{P}^1_s$.  We write $\xi_{12}$ for the right hand side of this equation. A twelve-differential of order $k$ induces a cone angle 
\[
2\pi \big( 1+\frac{k}{12}\big).
\]
It is immediate to check that the cone points, i.e. the zeroes of $\xi_{12}$, and the cone angles, are as shown in \autoref{table:cones}. Finally, since $q_{\hexagon}$ is not the square of a differential, the double cover $(X_{\hexagon}, \omega_{\hexagon})$ is precisely the canonical root cover of $\xi_{12}$.
\end{proof}
\begin{theorem}\label{thm: hexagon-teich-curve}
    The $\GL$-orbit closure of $(X_{\hexagon}, \omega_{\hexagon})$ is a Teichm\"uller curve. It lies on the locus of $\widetilde{\mc N}_{F4}$ consisting of $(X, \omega)$ with real multiplication by $\mb Z[\sqrt 3]$. 
\end{theorem}
\begin{proof}
    From the explicit equation for $X_{\hexagon}$ given in \autoref{defn: hexagon-diff}, we see that there is an order twelve automorphism $\tilde{\rho}$ of $X_{\hexagon}$ given by 
\[
\tilde \rho: (u,v,w) \mapsto 
\left(\frac{\zeta_3u}{v},\frac1v,-\frac{iw}{v^2}\right)
\]
 covering the order six automorphism $\rho=\sigma\tau$ of $A_{\dmd}$. It is straightforward to check that $\tilde \rho^*\omega_{\hexagon}=\zeta_{12}\omega_{\hexagon}$ for $\zeta_{12}=e^{2\pi i/12}$.

Computing directly from the Desboves map and the Hesse pencil,  the map $\pi: A_{\dmd}\to \mb P^1$ is given in affine coordinates by 
\[
(u,v)\mapsto t(u,v):= \frac{1+2r^3}{3r^2}
\]
where $r=-\frac{v}{u(v+1)}$. Again from the formula for $\tilde \rho$ above, it is straightforward to check that $\rho^*t=\zeta_3t$. Since the composition 
\[
X_{\hexagon}\xrightarrow[]{\varphi}A_{\dmd}\xrightarrow[]{\pi}\mb P^1
\]
 is precisely the pencil giving the abelian differentials $S^{1,0}$ in $\widetilde{\mc N}_{F4}$, we deduce that, after writing  $\omega_{\hexagon}':=t\omega_{\hexagon}$
 \[
 S^{1,0}=\mathrm{span}(\omega_{\hexagon}, \omega_{\hexagon}'),
 \]
 and that these are $\zeta_{12}$ and $\zeta_{12}^5$-eigenvectors of $\widetilde \rho$ respectively. Recall that $S^{1,0}$ is precisely $H^{1,0}(B_{X_{\hexagon}})$, where $B_{X_{\hexagon}}$ is the abelian surface as defined in \eqref{f4:BX}.

Therefore the endomorphism $T:=\tilde \rho+\tilde \rho^*$ (here $\tilde \rho^*$ denotes the adjoint of $\tilde \rho$) is an endomorphism on $\Jac X_{\hexagon}$ for which 
\begin{align}
      T^*\omega_{\hexagon}&=(\zeta_{12}+\zeta_{12}^{-1})\omega_{\hexagon}=\sqrt 3 \omega_{\hexagon}\\
       T^*\omega_{\hexagon}'&=(\zeta^5_{12}+\zeta^{-5}_{12})\omega_{\hexagon}'=-\sqrt 3 \omega_{\hexagon}'.
 \end{align}

In other words, $B_{X_{\hexagon}}$ has real multiplication by $\mb Z[\sqrt 3]$, for which $\omega_{\hexagon}$ is an eigenform. By \cite[Lemma 6.2]{EFW}, the locus in $\widetilde{\mc N}_{F4}$ is therefore an invariant subvariety of dimension one, i.e. a Teichm\"uller curve.
 
\end{proof}

\subsection{Development}\label{section: development-hexagon}
From \autoref{prop: twelve-differential}, we have a twelve-differential $\xi_{12}$ on $\mb P^1_s$, whose pullback to $X_{\hexagon}$ is $\omega_{\hexagon}^{12}$.
After restricting to $\mb H=\{\operatorname{Im}s>0\}\subset \mb P^1_s(\mb C)$ choose a branch of
$\xi_{12}^{1/12}$ and let $F$ be its primitive, giving a map 
\[
F: \mb H\to \mb C.
\]. 
This is an example of a Schwarz--Christoffel map. Up to a nonzero
constant,
\begin{equation}\label{eq:SC}
 F'(s)=
 (s+1+\sqrt3)^{1/2}(s+2)^{-11/12}s^{-2/3}
 (s+1-\sqrt3)^{1/2}(s-2)^{-3/4}.
\end{equation}

We call the following points of $\PP^1(\R)$
\begin{equation}\label{eqn: prevertices}
    (a_0,\ldots,a_5)
 =(\infty,-1-\sqrt3,-2,0,-1+\sqrt3,2).
\end{equation}

the \emph{prevertices} of $F$, since their images under $F$ will form the vertices of a polygon $F(\mb H)$. We use the following  criterion for injectivity of the development map:
\begin{theorem}[{\cite[Theorem~4]{ChuaquiPommerenke}}]\label{thm: chuaqui-pommerenke}
Let $a_0=\infty$ and let $a_1<\cdots<a_{n-1}$ be real.
Suppose that $\beta_0,\ldots,\beta_{n-1}\in\mathbb R$ satisfy
\[
  \sum_{j=0}^{n-1}\beta_j=1,
  \qquad
  \sum_{j=0}^{n-1}|\beta_j|\le 2.
\]
Then every primitive on $\mathbb H\subset \mb P^1_s$ of
\[
  \prod_{j=1}^{n-1}(s-a_j)^{-2\beta_j}ds,
\]
is injective on $\mathbb H$.
\end{theorem}

\setcounter{lemma}{1}
\begin{lemma}\label{lem:simple}
The development $F$ maps the compactified closed upper half-plane
homeomorphically onto a closed simple hexagon with the interior
angles as in \eqref{table:cones}. Its canonical unfolding is
$(X_{\hexagon},\omega_{\hexagon})$.
\end{lemma}

\begin{figure}[htbp]
  \centering
  \includegraphics[width=.8\linewidth]{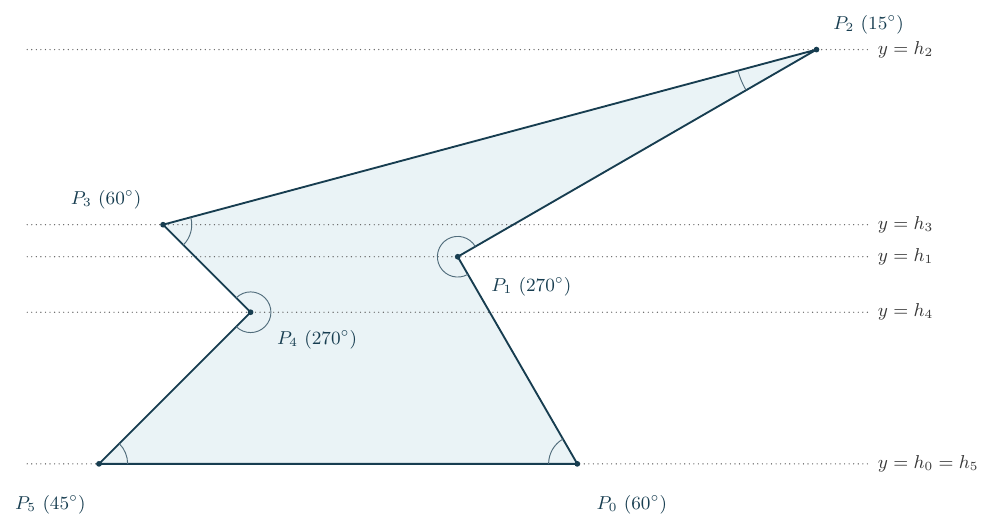}
  \caption{The developed hexagon with vertices $P_j=F(a_j)$
    and their interior angles. We have chosen to not label the edge lengths since the exact values are still conjectural.}
  \label{fig:hexagon-vertices}
\end{figure}

\begin{proof}
Every finite exponent in \eqref{eq:SC} is greater than $-1$,
and $F'(s)=O(s^{-4/3})$ at infinity. Hence $F$ extends continuously
to $\mb{H}\cup\PP^1(\R)$, and the two limits at infinity agree.
Its boundary image is a closed polygonal path with positive side
lengths: indeed, on each interval between consecutive prevertices, $F'$
has constant argument and nonzero modulus.

%Put $\beta_j=(\pi-\alpha_j)/(2\pi)$. 
From \autoref{table:cones}, on $\mb H\subset \mb P^1_s$, $\xi_{12}^{1/12}$ has the form $\prod_{j=1}^{n-1}(s-a_j)^{-2\beta_j}ds$ where the $a_j$'s are given in \eqref{eqn: prevertices}, and 
\[
 (\beta_0,\ldots,\beta_5)
 =\left(\frac13,-\frac14,\frac{11}{24},
         \frac13,-\frac14,\frac38\right), 
\]
which satisfy $\sum_j\beta_j=1,\quad \sum_j|\beta_j|=2$.  It follows from \autoref{thm: chuaqui-pommerenke} that $F$ is injective on $\mb H$.

We check  that the boundary of $F(\mb H)$ is simple. Write
$P_j=F(a_j)$. Since $F$ is a choice of a primitive, we may assume $P_0=0$, and, after a rotation and translation, that the directions
of the six oriented sides $P_jP_{j+1}$ are
\[
120^\circ,\quad30^\circ,\quad195^\circ,\quad
 315^\circ,\quad225^\circ,\quad0^\circ,
\]
where $P_6=P_0$: see \autoref{fig:hexagon-vertices} for an illustration. Writing $h_j=\on{Im}P_j$, positivity of the side lengths
and closure give
\begin{equation}\label{eqn: heights-ineq}
 P_5\in\R_{<0},\qquad
 0<h_1<h_2,\qquad 0<h_4<h_3<h_2.
\end{equation}
Consequently the base $P_5P_0$ meets the rest of the path only at
its endpoints. The chains
\[
 R=P_0P_1P_2,\qquad L=P_5P_4P_3
\]
are strictly increasing in height, so each is a graph over the
vertical coordinate. On the two segments of $R$ the slopes
$dx/dy$ are $-1/\sqrt3$ and $\sqrt3$. On $P_3P_2$ this slope
is $\cot(\pi/12)=2+\sqrt3$. Now the chain $R$ and $P_3P_2$ meet at
$P_2$, the latter lies strictly to the left of $R$ at every
common height below $h_2$. 

Therefore the segment $P_3P_2$ meets the chain $R$ at $P_2$, and lies strictly to the left of $R$, with no further intersections. Moreover, the heights ineqaulity in \eqref{eqn: heights-ineq} shows that $P_3P_2$ meets the chain $L$ only at $P_3$.

It remains to exclude an intersection between $R$ and $L$. If two 
sides of $R$ and $L$  meet at a point $Q$ in the interior of the segments, then the supporting lines at $Q$ are nonparallel and the two
local images of $\mb H$ are half-neighborhoods which overlap, contradicting injectivity of $F$. %The same argument applies if an intersection involves a vertex of either chain. 
On the other hadn, if an intersection of $R$ and $L$ involves a vertex of either chain, that vertex is $P_1$ or $P_4$, where the local image angle is $3\pi/2$; the other local image angle is $\pi$ or $3\pi/2$. These local images again overlap, since their angles have sum greater than $2\pi$; this again contradicts injectivity of $F$.  \begin{comment} In either case this contradicts injectivity on $\mb H$. Here the local image angles follow directly from
the expansion
\[
 F(s)-F(a_j)=c_j(s-a_j)^{\alpha_j/\pi}(1+O(s-a_j)),
 \qquad c_j\neq0,
\]
at a finite prevertex, and from regularity at an interior point
of a side. 
\end{comment}
Thus the boundary is a Jordan polygon, $F(\mb H)$ is its interior, and the
continuous extension of $F$ to $\overline{\mb H}$ is a homeomorphism onto the closed hexagon.

Finally, complex conjugation preserves the flat metric of
$\xi_{12}$. Doubling the hexagon along its sides therefore
recovers this flat sphere. The canonical translation unfolding
is its connected twelfth-root cover, which, by \autoref{prop: twelve-differential}, is  identified with
$(X_{\hexagon},\omega_{\hexagon})$.
\end{proof}

\begin{proposition}
    The vertices of the developed hexagon have coordinates lying in $\mb Q(\sqrt 3)$.
\end{proposition}
\begin{proof}
    Write $\mscr P$ for the hexagon in \autoref{fig:hexagon-vertices}. By construction, the unfolding of this hexagon gives the translation surface $(X_{\hexagon}, \omega_{\hexagon})$, with a cyclic group $C_{12}$-action whose quotient is the coned sphere, gotten by doubling $\mscr P$. In the presentation of $(X_{\hexagon, \omega_{\hexagon}})$ gotten by unfolding $\mscr P$ (see for example \autoref{fig:desboves-hexagon-chain}), the group action of $C_{12}$ is generated by rotation by $2\pi/12$, which we view as an automorphism $R$ of $X_{\hexagon}$; note that $R^*\omega_{\hexagon}=\zeta_{12}\omega_{\hexagon}$ for a primitive 12-th root of unity.   For each $i=0, \cdots, 5$, take a preimage of $P_i$ in $X_{\hexagon}$ and denote it by $\widetilde{P}_i$. Then each $\widetilde{P}_i$ has a non-trivial stabilizer in $C_{12}$, whose order can be read off from the angles at these points. For example, $P_2$ has angle $15^{\circ}$, and hence the doubled polygon has cone angle $30^{\circ}$, so  $\widetilde{P}_2$ is fixed by the entire $C_{12}$ (as $360^{\circ}/12=30$). Similarly  $P_3$ has angle $60^{\circ}$, and hence the stabilizer of $\widetilde{P}_3$ is $\langle R^4\rangle$, and so on.

    For each $i$, let $k_i$ be an integer such that $R^{k_i}$ is non-trivial and fixes $\widetilde{P}_i$. On the plane containing $\mscr P$, take  the straight line segment $\gamma_i$
    \[
    P_i \rightarrow P_2;
    \]
then $\gamma-R^{k_i}\gamma$    lifts to a class in the absolute homology of $X_{\hexagon}$. Let $V\subset \mb C$ be the periods obtained by integrating $\omega_{\hexagon}$ against classes in $H_1(X_{\hexagon}, \mb Q)$; by \autoref{cor:desboves-projector-specialization}, this is at most a four dimensional $\mb Q$-vector space. Note that $\omega_{\hexagon}$ is an $\zeta_{12}$-eigenform for the $R$-action on $\Jac(X_{\hexagon})$, and from $[Q(\zeta_{12}: \mb Q)]=4$ we deduce that $V=\mb Q(\zeta_{12})\cdot v$ for a single number $v\in \mb C$. 

Therefore 
\begin{equation}
   (1-\zeta_{12}^{k_i})(P_2-P_i) = \int_{\gamma-R^{k_i}\gamma} \omega_{\hexagon} \in \mb Q(\zeta_{12})\cdot v,
\end{equation}
   where $P_2-P_i$ is viewed as a complex number. Normalizing the developing map so that $P_0=0, P_5=-2$, so that $P_0P_5$ has length two  (to match  our previous conventions), we deduce that all coordinates of the $P_i$'s lie in $\mb Q(\zeta_3)$, since $\mb Q(\zeta_{12})=\mb Q(\zeta_3)+i\mb Q(\zeta_3)$, as required. 
\end{proof}
\begin{remark}[Conjectural coordinates of the Yanwei hexagon]\label{rmk: conj-hexagon-coordinates}
    The computed numerical values of the vertex coordinates are as in \autoref{fig:desboves-hexagon-coordinates}, which would also imply the many nice geometric features of the hexagon. The displayed coordinates have not been proven to agree with  those in our developing map from \autoref{section: development-hexagon}, though this should not be difficult to do.
\begin{figure}[htbp]
  \centering
  \includegraphics[width=\linewidth]{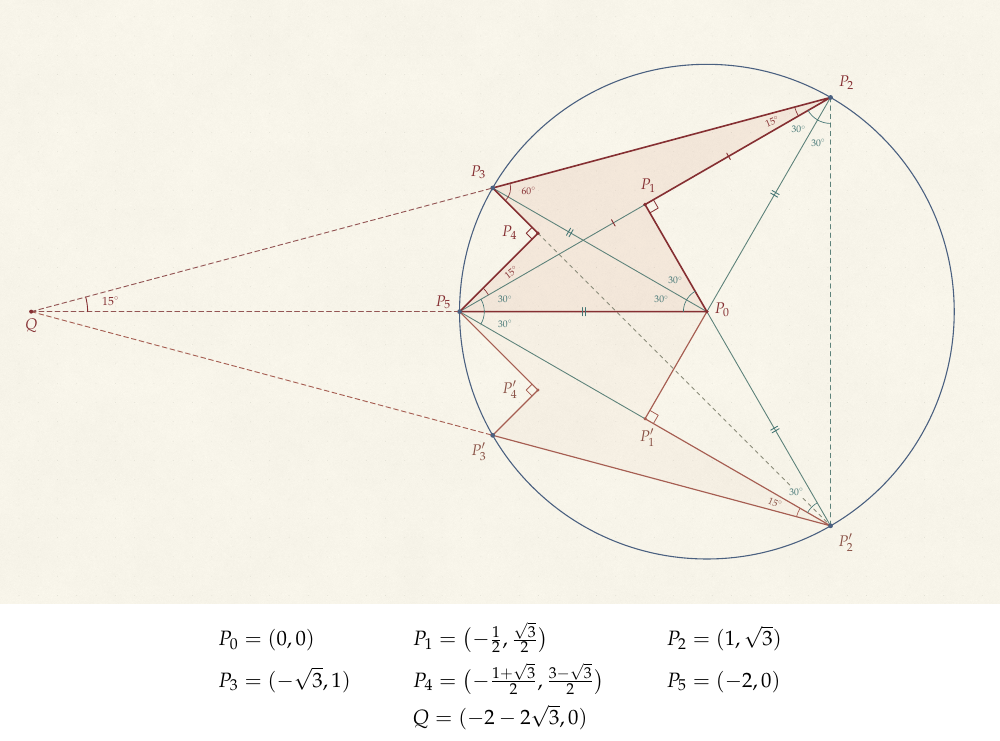}
  \caption{The Yanwei hexagon and its reflection across \(P_0P_5\), with their conjectural coordinates.
    The lines \(P_2P_3\) and \(P'_2P'_3\) meet at \(Q\), where
    \(\angle P_3QP_5=\angle P_5QP'_3=15^\circ\).}
  \label{fig:desboves-hexagon-coordinates}
\end{figure}
    
\end{remark}
\subsection{An annular billiard}\label{section: annular-billiard}
We keep the same $A_{\dmd}, P_{\dmd}$ as in \autoref{section: special-line}. For the quadratic differential, we now take instead the harmonic cubic $E_{1+\sqrt 3}$, which has $j$-invariant $1728$; write $t_{\sqbig}= 1+\sqrt 3$. As in the hexagonal case, we could also have taken $t=\zeta_3^k(1\pm \sqrt 3)$, for $k=0,1,2$, where the $E_t$'s also have $j$-invariant $1728$. Then take a quadratic differential $q_{\sqbig}$ on $A_{\dm}$ with simple zeroes at $A_{\dm}\cap E_{t_{\sqbig}}$ and simple poles at $P_{\dm}$. With affine coordinates $u=x/z, v=y/z$ as above, we can take the normalization 
\begin{equation}\label{eq:qlambda}
 q_{\sqbig}=
 \frac{u^3+v^3+1-3 t_{\sqbig} uv}{9u^4(v-1)(v+1)^2}(dv)^2.
\end{equation}
Then let $(X_{\sqbig}, \omega_{\sqbig})$ be the square root double cover of $(A_{\dm}, q_{\sqbig})$. 
\begin{proposition}
    $X_{\sqbig}$ is invariant under an  order eight symmetry $\tilde \tau$which covers the degree four symmetry of $A_{\sqbig}$ given by
   \[
\tau[x:y:z]
=
[x+y+z:\ x+\zeta^{2}y+\zeta z:\ x+\zeta y+\zeta^{2}z].
\]
The quotient $X_{\sqbig}/\tilde \tau$ is an elliptic curve $E_*$, and furthermore $\omega_{\sqbig}^8$ descends to an eight-differential $\xi_8$ on  $E_*$. Explicitly, $E_*$ is isomorphic to the curve 
\[
r^2=s(1+6s-3s^2),
\]
and $\xi_8$ has zeroes and poles as given in \autoref{table: annulus}.
\end{proposition}

\begin{table}[htbp]
\centering
\caption{Singularities of $\xi_8$ on $E'$.}
\label{table: annulus}
\begin{tabular}{@{}lccc@{}}
\toprule
Points on $E'$ & Number & Order of $\xi_8$ & Cone angle\\
\midrule
$s=1\pm2\sqrt3/3,\ r=0$
  & $2$ & $-6$ & $\pi/2$\\
$s=-1/3,\ 1\pm2\sqrt2/3,\ r=1/3-s$
  & $3$ & $4$ & $3\pi$\\
\bottomrule
\end{tabular}
\end{table}
\begin{proposition}
    The flat coned elliptic curve $(E_*, |\xi_8|^{1/8})$ can be obtained by taking the double of the coned annulus as shown in the right figure of \autoref{fig: annulus-billiard}. The latter has an eightfold cover which is the annulus in the left figure.
\end{proposition}
\begin{figure}[htbp]
  \centering
  \resizebox{\textwidth}{!}{%
    \input{annulus_figure_radicals_tikz.tex}%
  }
  \caption{The annular billiard and its eightfold planar cover. The lengths are numerically matched to the exact values  shown here and not yet proven.}
  \label{fig: annulus-billiard}
\end{figure}

We then get a Teichm\"uller curve from $(X_{\sqbig}, \omega_{\sqbig})$, whose proof is essentially the same as that of \autoref{thm: hexagon-teich-curve} and we therefore omit:
\begin{theorem}\label{thm: annular-teich-curve}
    The $\GL$-orbit closure of $(X_{\sqbig}, \omega_{\sqbig})$ is a Teichm\"uller curve. It lies on the locus of $\widetilde{\mc N}_{F4}$ consisting of $(X, \omega)$ with real multiplication by $\mb Z[\sqrt 2]$. 
\end{theorem}
\subsection{Classification of polygonal billiards}
In this section, we prove the following classification result:
\begin{theorem}\label{thm: hexagon-is-unique}
    The hexagon in \autoref{fig:hexagon-vertices} is the only polygon whose unfolding gives a Teichm\"uller curve in $\widetilde{\mc{N}}_{F4}$.
\end{theorem}

Recall that in \autoref{defn: triples, qdes, omegades} we defined $Q\Des$ to be the Zariski closure of the map $\pi_{Q, \mb T}: \mb T\to Q\mscr M_{3,4}(1^{12})$, where recall that 
\begin{equation}\label{eqn: triples}
    \mb T=\{(\ell, t_0 , q)|\ell\in U, \quad t_0\in \mb P^1\setminus \on{Br}, \quad \divisor(q)=\pi^{-1}(t_0)-P_{\ell}\}.
\end{equation}
In fact, it is straightforward to check that the same description applies for each point of $Q\Des$:
\begin{lemma}
    Any point $(A, q)\in Q\Des$ has a presentation where $A\subset \mb P^2$ is a canonically embedded plane quartic, and the zeroes of $q$ are $A\cap E$ where $E$ is a smooth cubic curve. 
\end{lemma}

Suppose now that $(X, \omega)$ is the canonical unfolding of a rational planar polygon $\mscr P$. Suppose that the angles of the $\mscr P$ are $\{\frac{a_1\pi}{n}, \frac{a_2\pi}{n}, \cdots, \frac{a_k\pi}{n}\}$, where the $a_i$ are integers, and $n$ is the smallest integer for which this presentation of the angles is possible. 

Then $X$ admits the action of a cyclic group $C_n=\langle R\rangle$, whose quotient is the coned sphere $\mscr S$ gotten by gluing two copies of $\mscr P$. Write $\varphi: X\to A$ for the usual degree two cover so that $\omega^2$ descends to a quadratic differential $q$ on $A$, and write $\iota: X\to X$ for the covering involution. 

\begin{lemma}\label{lemma: smooth-A-presentation}
    We keep the notation in the previous paragraph. The automorphism $R$ descends to an automorphism $R_A$ of $A$. Moreover $n$ is one of $6, 8$, or $12$, $\iota =R^{n/2}$,  $\ord{R}=2\ord{R_A}$, and the map $X\to \mscr S$ factors as 
    \[
    X\xrightarrow[]{\varphi} A\xrightarrow[]{/R_A}\mscr S.
    \].
\end{lemma}
\begin{proof}
    Consider the involution $R\iota R^{-1}$ of $X$. By definition, $\iota$ fixes each of the twelve zeroes $Z(\omega)$ pointwise, and $R$ preserves this set; hence $R\iota R^{-1}$ also fixes $Z(\omega)$ pointwise, which means $R\iota R^{-1}=\iota$. In other words, $R$ and $\iota$ commute, and $R$ therefore descends to an automorphism of $A$, which we denote by $R_A$. 

Note that, by \autoref{lemma: smooth-A-presentation}, $A$ is canonically embedded, and therefore $R_A$ extends to a projective automorphism of $\mb P^2$. Moreover, again by \autoref{lemma: smooth-A-presentation}, $Z(q)=A\cap E $ for a smooth cubic curve $E$, and hence $R_A$ acts projectively on $E$; note that the orders  of $R_A$ acting on $\mb P^2$, $A$, and $E$, are all the same, and abusing terminology we simply call this the \enquote{order of $R_A$}, and write it as $\ord R_A$. Recall that any projective automorphism of a cubic curve in $\mb P^2$ has order $1,2,3,4, $ or $6$. On the other hand, the action of $R_A$ is non-trivial on $A$ and also cannot have order two since $A$ is not hyperelliptic by \autoref{lemma: smooth-A-presentation}. Hence $\ord R_A= 3, 4$, or $6$.

    We now claim that $\iota\in \langle R\rangle$. Suppose not; then we have 
    \begin{equation}\label{eqn: order-small}
    n=\ord{R} = \ord{R_A}\leq 6.
    \end{equation}
    On the other hand, by our assumption, $\iota$ descends to  a non-trivial involution on the coned sphere $\mscr S$, which must have two fixed points $\{\alpha, \beta\}$. Therefore the sixteen branch points of $X\to A$ (corresponding to the four simple poles and twelve simple zeroes of $q$) lie above $\alpha, \beta$, and hence $2n\geq 16$, contradicting  \eqref{eqn: order-small}. Hence $\iota\in \langle R\rangle$, as claimed, which proves the rest of the lemma.
\end{proof}

\begin{proof}[Proof of \autoref{thm: hexagon-is-unique}]We split into  three possible cases, depending on the order of $R_A$.\\
    \textbf{Case 1}: $\ord{R_A}=4$. In other words, $R_A$  is a projective automorphism of $\mb P^2$, of order four, and  preserving $E$ and $A$. Note that $R_A^2$ has order two, and hence the eigenvalues of its linearization can be chosen as $\{1, 1, -1\}$, and hence the fixed point locus of $R_A^2$ on $\mb P^2$ is a line union a point. This implies that $\mathrm{Fix}(R_A^2|_E)$ has size at most four. A straightforward Riemann--Hurwitz argument for the map  $A\to \mscr S$ tells us that $R_A|_E$ has at least four fixed points. This implies that the linearization of $R_A$ has a repeated eigenvalue, and after a change of coordinates we can write $R_A$ as 
    \begin{equation}
        (x: y: z)\mapsto (\zeta_4 x: y: z),
    \end{equation}
    for $\zeta_4$ a primitive fourth root of unity. 

    Now $E\subset \mb P^2$ is a smooth cubic on which $R_A$ acts non-trivially: this is impossible, since it implies that the degree of $x$ in each monomial of the cubic equation is the same and non-zero, which means that $E$ is reducible.\\
\textbf{Case 2: $\ord R_A=3$.} Note that, by our assumption,  $E$ is one of the Hesse members with $j$-invariant $1728$: see the first parapgraph of \autoref{section: annular-billiard}. The same argument as above shows that after a change of coordinates $T: \mb P^2\to \mb P^2$, we can write $R_A$ as 
    \begin{equation}\label{eqn: order-3-automorphism-P^2}
        (x: y: z)\mapsto (\zeta_3 x: y: z),
    \end{equation}
    for $\zeta_3$ a primitive third root of unity.  In fact, it is straightforward to check that we can choose our change of coordinates $T$ such that $E$ is the image of the Fermat cubic $x^3+y^3+z^3=0$, $R_A$ is the projective automorphism given by \eqref{eqn: order-3-automorphism-P^2}, and the Desboves map $\delta$ is still given by 
    \[
    (x: y: z)\mapsto (x(y^3-z^3): y(z^3-x^3): z(x^3-y^3).
    \]
    Now $A$ is the quartic $\delta^{-1}\ell$ for a line $\ell\subset\mb P^2$, and since $A$ is preserved by $R_A$ with non-trivial induced action, $L$ is given by an equation $by+cz=0$ for some constants $b, c$. 

    Now the quotient map
    \begin{equation}\label{eqn: quotient-A-coned-sphere}
    A\xrightarrow[]{/R_A}\mscr S
    \end{equation}
    is  given by projection from $[1:0:0]$ (i.e. the projection map $(x:y:z)\mapsto (y: z)$): indeed, the fibers of this projection map are precisely the orbits of  $R_A|_A$. The branch points of \eqref{eqn: quotient-A-coned-sphere} are given by the zeroes of 
    \[
    B(y,z)=by^4-2cy^3z+2byz^3-cz^4.
    \]
    That $\mscr S$ is gotten by doubling a planar polygon implies that the cross ratio (in any ordering) of the four zeroes of $B(y,z)$ is real. Now for  any quartic  
    \[
    a_0x^4+4a_1x^3+6a_2x^2+4a_3x+a+4,
    \]
    the six possible cross ratios of its four roots are the roots of 
    \[
    \frac{(\lambda^2-\lambda+1)^3}{\lambda^2(\lambda -1)^2}=\frac{I^3}{I^3-27J^2},
    \]
    where $I= a_0a_4-4a_1a_3+3a_2^2$, $J=a_0a_2a_4+2a_1a_2a_3-a_0a_3^2-a_1^2a_4-a_2^3$. In our case, the coefficients are
    \[
    (a_0, a_1, a_2, a_3, a_4)=(b, -\frac{c}{2}, 0, \frac{b}{2}, -c),
    \]
    and hence we have $I=0$, and therefore the cross ratio is a root of $\lambda^2-\lambda+1=0$, which cannot be real. Therefore the case $\ord{R_A}=3$ is also impossible.\\
    \textbf{Case 3: $\ord{R_A}=6$}. This case is very similar to the above two cases, and we therefore leave it to the reader: the only solution is the hexagon in 
    \autoref{section: hexagon-differential}.
\end{proof}

\subsection{Explicit Teichm\"uller curves: the Corona series}\label{section: explicit-teich-curves}
Despite the uniqueness of billiards given by \autoref{thm: hexagon-is-unique}, one can still ask for explicit polygonal representations of the infinitely many Teichm\"uller curves on $\widetilde{\mc N}_{F4}$. More precisely, we seek $(X, \omega)\in \widetilde{\mc N}_{F4}$ which can be represented by polygons in the complex $z$-plane, with edges  identified via maps of the form 
\[
z\mapsto z+c,
\]
and such that $\omega =dz$ in this presentation. For the invariant subvarieties in $\Omega \mscr M_4(2^3)$ and $\Omega \mscr M_4(3^2)$ found by McMullen--Mukamel--Wright and Eskin--McMullen--Mukamel--Wright respectively, one has  explicit series of Teichm\"uller curves given by such polygons (these have the stronger property that they arise by unfolding billiard tables): these are the \emph{gothic} and \emph{arabesque}  series respectively--sample pictures can be found in \cite[Figure 8.1]{mcmullen-survey-billiards}, which also explain where the names come from.

We now give an explicit series of polygons in the case of $\widetilde{\mc N}_{F4}$. In fact, strong hints as to where to find such polygons already appeared in the proof of \autoref{thm: hexagon-is-unique}: more precisely, in the two cases where $\ord{R_A}=4$ and $\ord{R_A}=3$, even though no billiard tables exist, one can still  build polygons of the desired form. One can think of such objects as billiards on a polygon with some interior cone angles.

\begin{recipe}\label{recipe: hexagon-chain}
Take the hexagon in \autoref{figure: hexagon-intro} with the bottom right angle placed at $z=0$; we will refer to this vertex as $P_0$, and label the other vertices $P_1, \cdots, P_5$ going counterclockwise. Form the chain of hexagons by repeatedly reflecting in the edges, to get the picture \autoref{fig:desboves-hexagon-chain}. It is straightforward to check that each    coordinate of each vertex of this chain of hexagons lies in $\mb Q(\sqrt 3)$, i.e. is of the form $a+b\sqrt{3}$.

Now deform the picture by deforming  each vertex using 
\[
a+b\sqrt{3}\mapsto a+bs
\]
for $s\in \mb R$ close to $\sqrt{3}$. For such $s$ distinct from $\sqrt{3}$, this produces four copies of three non-congruent hexagons: indeed, two hexagons differing by a $90^{\circ}$ turn deform to congruent hexagons. This deformed hexagon chain is illustrated in \autoref{fig:desboves-deformed-hexagon-chain}, with $I, II, III$ labeling the three non-congruent deformed hexagons. 

\begin{figure}[htbp]
  \centering
  \begin{tikzpicture}[
  x=.070\linewidth,y=.070\linewidth,line cap=round,line join=round,
  outline/.style={draw=black,line width=.65pt},
  seam/.style={draw=black!57,line width=.43pt},
  vertex label/.style={font=\small,inner sep=1pt},
  edge label/.style={font=\fontsize{7}{8}\selectfont\bfseries,
                     inner sep=0pt,outer sep=0pt}
]
\pgfmathsetmacro{\m}{sqrt(3)}
\pgfmathsetmacro{\dcenter}{2+2*\m}
% The figure origin is the intersection of the lines P5 P0 and P2 P3.
% In the draft coordinates that intersection is (-dcenter,0).
\def\initialvertices{%
  \coordinate (p0) at (0,0);
  \coordinate (p1) at (-.5,{\m/2});
  \coordinate (p2) at (1,\m);
  \coordinate (p3) at (-\m,1);
  \coordinate (p4) at ({-(1+\m)/2},{(3-\m)/2});
  \coordinate (p5) at (-2,0);
}
\def\hexpath{(p0)--(p1)--(p2)--(p3)--(p4)--(p5)--cycle}
% The same letter occurs on exactly two boundary sides. Lowercase indicates
% a translation and capitals a half-turn. The gray segments are uncut seams.
\colorlet{dchaintranslation}{blue!48!black}
\colorlet{dchainhalfturn}{red!48!black}
\def\edgemark#1#2#3#4#5{%
  \path (p#1)--(p#2) coordinate[midway] (edgemid);
  \ifnum`#5<`a\relax
    \def\edgeink{dchainhalfturn}%
  \else
    \def\edgeink{dchaintranslation}%
  \fi
  \path (edgemid) ++(#3:#4pt) node[edge label,text=\edgeink] {#5};}
% In local coordinates these are the outward normals to the four free sides.
\def\foursides#1#2#3#4{%
  \edgemark{0}{1}{30}{4.6}{#1}\edgemark{1}{2}{-60}{4.8}{#2}%
  \edgemark{3}{4}{-135}{4.4}{#3}\edgemark{4}{5}{135}{4.6}{#4}}
% At the seed the two alternating seams lie on lines meeting at 15 degrees.
% Tile 2k is the initial tile rotated through 30k degrees. Tile 2k+1
% is its reflection in the x-axis followed by rotation through 30(k+1).
\foreach \k in {0,...,5}{
  \begin{scope}[rotate={30*\k}]
    \begin{scope}[shift={(\dcenter,0)}]
      \initialvertices
      \ifnum\k=0 \fill[black!14] \hexpath;\fi
      \draw[outline] (p0)--(p1)--(p2) (p3)--(p4)--(p5);
      \draw[seam] (p2)--(p3);
      \ifnum\k=0 \draw[outline] (p5)--(p0);\edgemark{5}{0}{-90}{5.3}{M}\fi
      \ifcase\k
        \foursides{A}{b}{Y}{x}\or \foursides{E}{f}{W}{v}\or
        \foursides{G}{h}{S}{r}\or \foursides{I}{j}{O}{n}\or
        \foursides{K}{l}{t}{U}\or \foursides{d}{C}{p}{Q}\fi
    \end{scope}
  \end{scope}
  \begin{scope}[rotate={30*(\k+1)},yscale=-1]
    \begin{scope}[shift={(\dcenter,0)}]
      \initialvertices
      \draw[outline] (p0)--(p1)--(p2) (p3)--(p4)--(p5);
      \ifcase\k
        \foursides{d}{C}{t}{U}\or \foursides{A}{b}{p}{Q}\or
        \foursides{E}{f}{Y}{x}\or \foursides{G}{h}{W}{v}\or
        \foursides{I}{j}{S}{r}\or \foursides{K}{l}{O}{n}\fi
      \ifnum\k=5 \draw[outline] (p5)--(p0);\edgemark{5}{0}{-90}{5.3}{M}
      \else \draw[seam] (p5)--(p0);\fi
    \end{scope}
  \end{scope}
}
% Vertex names use the indexing and orientation of the draft.
\begin{scope}[shift={(\dcenter,0)}]
  \initialvertices
  \foreach \j in {0,...,5} \fill (p\j) circle[radius=.85pt];
  \node[vertex label,below right] at (p0) {$P_0$};
  \node[vertex label,left,xshift=-1.8pt,yshift=-.4pt] at (p1) {$P_1$};
  \node[vertex label,above right] at (p2) {$P_2$};
  \node[vertex label,right,xshift=4.7pt,yshift=-1.9pt] at (p3) {$P_3$};
  \node[vertex label,right,xshift=1.5pt,yshift=-1.6pt] at (p4) {$P_4$};
  \node[vertex label,below left] at (p5) {$P_5$};
\end{scope}
% The key sits within the arch so it adds no height to the figure.
\begin{comment}
\node[align=center,font=\footnotesize,inner sep=0pt] at (0,1.10) {%
  Identify equal letters\\[2pt]
  \textcolor{dchaintranslation}{lowercase}\enspace $z\mapsto z+c$\\
  \textcolor{dchainhalfturn}{capitals}\enspace $z\mapsto -z+c$};
\end{comment}  
\node[anchor=north,inner sep=0pt,font=\small]
  at ([yshift=-9pt]current bounding box.south) {%
  $\begin{alignedat}{3}
   P_0&=(0,0)
     &\qquad P_1&=\bigl(-\tfrac12,\tfrac{\sqrt3}{2}\bigr)
     &\qquad P_2&=(1,\sqrt3)\\[3pt]
   P_3&=(-\sqrt3,1)
     &\qquad P_4&=\bigl(-\tfrac{1+\sqrt3}{2},\tfrac{3-\sqrt3}{2}\bigr)
     &\qquad P_5&=(-2,0)
  \end{alignedat}$};
\end{tikzpicture}
  \caption{A corona polygon: it is made up of twelve congruent copies of the Yanwei hexagon, obtained
    by reflecting alternately across the sides corresponding to
    \(P_2P_3\) and \(P_5P_0\). The displayed coordinates are
    the vertices  of the shaded hexagon. Lower case letters indicate identifications of the form $z\mapsto z+c$, while
  upper case indicates identifications $z\mapsto -z+c$}
  \label{fig:desboves-hexagon-chain}
\end{figure}
\begin{figure}[htbp]
  \centering
  % Manuscript input: requires amsmath, amssymb (for \mathbb), and tikz.
\begin{tikzpicture}[
  x=.070\linewidth,y=.070\linewidth,line join=round,line cap=round,
  chain outline/.style={draw=black,line width=.65pt},
  chain seam/.style={draw=black!57,line width=.43pt},
  point label/.style={font=\small,inner sep=1pt},
  tile label/.style={font=\footnotesize,inner sep=0pt,text=black!77}
]
\definecolor{desbovesI}{HTML}{B7DDCF}
\definecolor{desbovesII}{HTML}{F1C998}
\definecolor{desbovesIII}{HTML}{BFCFE9}
\pgfmathsetmacro{\chainS}{(sqrt(17)-1)/2}
% The axes of the two symmetries used for drawing meet at (0,0) in
% picture coordinates. The initial P_0 is at (2+2s,0) in these axes.
% The coordinate list below is in the draft's frame, with P_0=(0,0).
\tikzset{pics/three Desboves tiles/.style={code={
  \coordinate (-I0) at ({2+2*\chainS},0);
  \coordinate (-I1) at ({1.5+2*\chainS},{\chainS/2});
  \coordinate (-I2) at ({3+2*\chainS},\chainS);
  \coordinate (-I3) at ({2+\chainS},1);
  \coordinate (-I4) at ({1.5+1.5*\chainS},{(3-\chainS)/2});
  \coordinate (-I5) at ({2*\chainS},0);
  \coordinate (-III0) at ({3+\chainS},{1+\chainS});
  \coordinate (-III1) at ({3+\chainS},\chainS);
  \coordinate (-III2) at (-I2);
  \coordinate (-III3) at (-I3);
  \coordinate (-III4) at ({3+\chainS/2},1.5);
  \coordinate (-III5) at (3,\chainS);
  \coordinate (-II0) at (-III0);
  \coordinate (-II1) at ({3+\chainS/2},{1.5+\chainS});
  \coordinate (-II2) at ({3+\chainS},{3+\chainS});
  \coordinate (-II3) at ({1+\chainS},{1+\chainS});
  \coordinate (-II4) at ({1.5+\chainS},{1.5*\chainS});
  \coordinate (-II5) at (-III5);
  \foreach \tile in {I,III,II}{
    \path[fill=desboves\tile,chain seam]
      (-\tile0)--(-\tile1)--(-\tile2)--(-\tile3)--(-\tile4)--(-\tile5)--cycle;
    \draw[chain outline] (-\tile0)--(-\tile1)--(-\tile2)
                         (-\tile3)--(-\tile4)--(-\tile5);
  }
  \node[tile label] at ({3+.8*\chainS},{.3*\chainS}) {I};
  \node[tile label] at ({2.5+\chainS},{\chainS+.18}) {III};
  \node[tile label] at ({2+\chainS},{1+\chainS}) {II};
}}}
% The four placements are the identity, (y,x), (-y,x), and (-x,y).
\pic (seed) {three Desboves tiles};
\pic[cm={0,1,1,0,(0,0)}] (upperright) {three Desboves tiles};
\pic[cm={0,1,-1,0,(0,0)}] (upperleft) {three Desboves tiles};
\pic[xscale=-1] (leftend) {three Desboves tiles};
\draw[chain outline] (seed-I5)--(seed-I0) (leftend-I5)--(leftend-I0);
\foreach \j in {0,...,5} \fill (seed-I\j) circle[radius=.85pt];
\node[point label,below right] at (seed-I0) {$P_0$};
\node[point label,right,xshift=4.5pt,yshift=-1.5pt] at (seed-I1) {$P_1$};
\node[point label,above right] at (seed-I2) {$P_2$};
\node[point label,left,xshift=-1pt,yshift=2.7pt] at (seed-I3) {$P_3$};
\node[point label,left,xshift=-3.5pt] at (seed-I4) {$P_4$};
\node[point label,below left] at (seed-I5) {$P_5$};
% The length of this outer horizontal side is exactly s.
\path (leftend-III2)--(leftend-III1) node[midway,above,point label] {$s$};
\node[anchor=north,inner sep=0pt,font=\small] (parameter)
  at ([yshift=-8pt]current bounding box.south)
  {$s=\dfrac{\sqrt{17}-1}{2},\qquad
    \text{trace field }\mathbb{Q}(\sqrt{17})$};
\node[anchor=north,inner sep=0pt,font=\small] at ([yshift=-6pt]parameter.south) {%
  $\begin{alignedat}{3}
    P_0&=(0,0)
      &\qquad P_1&=\bigl(-\tfrac12,\tfrac{s}{2}\bigr)
      &\qquad P_2&=(1,s)\\[3pt]
    P_3&=(-s,1)
      &\qquad P_4&=\bigl(-\tfrac{1+s}{2},\tfrac{3-s}{2}\bigr)
      &\qquad P_5&=(-2,0)
  \end{alignedat}$};
\end{tikzpicture}
  \caption{The deformed corona polygon, at 
    $s=(\sqrt{17}-1)/2$, consisting of four copies of three different deformations, labeled $I, II, III$, of the original hexagon. Two congruent hexagons (up to rotation and reflection) are drawn in the same color.}
  \label{fig:desboves-deformed-hexagon-chain}
\end{figure}
\begin{remark}
    As alluded to in the introduction, we refer to the polygons in \autoref{fig:desboves-hexagon-chain}, \autoref{fig:desboves-deformed-hexagon-chain} as \emph{corona polygons}, as their shapes are crown like, and the spikes also resemble the solar corona, the outermost layer of the Sun's atmosphere. 
\end{remark}
\begin{comment}
Take the hexagon in \autoref{figure: hexagon-intro} with the bottom right angle placed at $z=0$; we will refer to this vertex as $P_0$, and label the other vertices $P_1, \cdots, P_5$ going counterclockwise. Now rotate this hexagon by $120^{\circ}$ and $240^{\circ}$, keeping $P_0$ at $z=0$. Note that all vertices have coordinates of the form $a+b\sqrt{3}$, where $a, b\in \mb Q(i)$. Deform the vertices in all three hexagons by sending 
\[
a+b\sqrt{3}\mapsto a+b s
\]
for some $s$ close to $\sqrt{3}$. Now glu
\end{comment}
\end{recipe}
\begin{theorem}
    Consider the translation surface $(X_s, \omega_s)$ in Recipe \autoref{recipe: hexagon-chain} obtained by identifying parallel edges, and depending on the parameter $s$.  For $s$ sufficiently close to $\sqrt 3$ and satisfying the equation
    \begin{equation}\label{eqn: real-mult-condition-s}
    s^2-(\Lambda +2)s+(\Lambda-1)=0,
    \end{equation}
    for  some $\Lambda\in \mb Q$,
    $(X, \omega)$ generates a Teichm\"uller curve. 
Assuming the coordinates in \autoref{rmk: conj-hexagon-coordinates} are valid, this holds for all  $1<s<3$  satisfying \eqref{eqn: real-mult-condition-s}.
\end{theorem}

\begin{proof}
We first prove the theorem for $s$ sufficiently close to $\sqrt 13$, and then analyze precisely what range of $s$ is allowed. So we first assume  $s$ is close to $\sqrt 13$. In this case, applying \autoref{recipe: hexagon-chain}, the chain of hexagons deform without the vertices colliding or edges  crossing, and hence we obtain a well defined flat surface $(X_s, \omega_s)$. For any relative homology class $\gamma$ of $(X_s, Z(\omega_s))$, define the four $\mb Q$-valued cocycles $a, b, c, d$ such that 
\[
\langle \omega_s, \gamma \rangle =a(\gamma)+sb(\gamma) +i(c(\gamma)+sd(\gamma)).
\]
Note that by definition, $\omega_s=dz$, and therefore $a(\gamma)+sb(\gamma)$ measures the horizontal displacement of $\gamma$, while $c(\gamma)+sd(\gamma)$ measures the vertical one. By the construction in Recipe \autoref{recipe: hexagon-chain}, the cohomology classes $a, b, c, d$ are constant. Moreover, by\autoref{f4:invariance}, $\widetilde{\mc N}_{F4}$ is defined in period coordinates by linear forms $L$ and at $s=\sqrt 3$ we have, by \autoref{thm: hexagon-teich-curve},
\[
L(a+\sqrt{3}b)=L(c+\sqrt{3}d)=0.
\]
Since $\sqrt 3$ is irrational, $L(a)=L(b)=L(c)=L(d)=0$,  and hence $\omega_s$ lies in the kernel of all such $L$'s defining $\widetilde{\mc N}_{F4}$: that is, $(X_s, \omega_s)\in \widetilde{\mc N}_{F4}$.

%and span $H^1(B_{X_s}, \mb Q)$ ($B_{X_s}$ is as defined in \autoref{}), and hence $(X_s, \omega_s)\in \widetilde{\mc N}_{F4}$. 

We now prove the claim about Teichm\"uller curves. We first make a digression and  compute the cup product $a\cup c$ as follows. It suffices to find the value $a\cup c[X]$, and to do so we can triangulate all the hexagons in $X$ and sum up the contributions.  For example, we can triangulate the initial hexagon as 
\[
P_0P_1P_5, \quad P_1P_4P_5, \quad P_1P_2P_3, \quad P_1P_3P_4.
\]
Then, by the definition of the cup product,
\begin{align*}
    (a\cup c)[P_0P_1P_5]&= a(P_1-P_0)c(P_5-P_1)=-\frac{1}{2}\cdot 0=0\\
    (a\cup c)[P_1P_4P_5]&= a(P_4-P_1)c(P_5-P_4)=0\cdot -\frac{3}{2}=0\\
    (a\cup c)[P_1P_2P_3]&= a(P_2-P_1)c(P_3-P_2)=\frac{3}{2}\cdot 1=\frac{3}{2}\\
    (a\cup c)[P_1P_3P_4]&= a(P_3-P_1)c(P_4-P_3)=\frac{1}{2}\cdot \frac{1}{2}=\frac{1}{4}.\\
\end{align*}
One can sum up the contributions from all twenty-four hexagons (recall that \autoref{fig:desboves-hexagon-chain} needs to be doubled to obtain $(X_s, \omega_s)$), and do the same computation for $a\cup d, \ b\cup c, \ b\cup d$, to obtain 
\begin{equation}\label{eqn: cup-product-coh-classes}
    (a\cup c)[X] = 54,\quad
    (a\cup d)[X] = -18,\quad
    (b\cup c)[X] = -18,\quad
    (b\cup d)[X] = 18.
\end{equation}
Moreover, $a\cup b=c\cup d=0$. 

Suppose now that $s$ is real quadratic, and suppose $B_{X_s}$ admits real multiplication for which $\omega_s$ is an eigenform. Let $s'$ be the Galois conjugate of $s$. Then the $s$-eigenspace of the real multiplication is spanned by $\omega, \overline{\omega}$, which is $P_s:=\langle a+sb, c+sd\rangle$, and similarly the $s'$-eigenspace is $P_{s'}:=\langle a+s'b, c+s'd\rangle$. A straightforward calculation using \eqref{eqn: cup-product-coh-classes} gives the condition 
\begin{equation}\label{eqn: condition-s-RM}
ss'-s-s'+3=0,    
\end{equation}
which is precisely \eqref{eqn: real-mult-condition-s} for $\Lambda = ss'+1$. Conversely, by reversing the above argument and using \cite[Lemma 6.2]{EFW}, it is straightforward to see that for $s$ satisfying \eqref{eqn: condition-s-RM}, then indeed $(X_s, \omega_s)$ lies on a Teichm\"uller curve, for $s$ sufficiently close to $\sqrt 3$.

It remains to analyze the precise range over which $s$ is allowed to vary, assuming the coordinates in \autoref{rmk: conj-hexagon-coordinates}. Note that, under this assumption,  
\[
P_4-P_3=\frac{s-1}{2}(1, -1), \quad P_5-P_4=\frac{s-3}{2}(1,1),
\]
and hence at $s=1$ and $s=3$ the hexagons degenerate and we do not automatically get a flat surface using \autoref{recipe: hexagon-chain}. On the other hand, it is straightforward but slightly laborious (for example, one can triangulate the chain of hexagons and compute the signed areas of each triangle as a function of $s$, and see that they have constant sign in this range) to check that for $1<s<3$, we have no such collision of vertices or edges, and hence the argument above goes through.
\end{proof}
\begin{remark}[More explicit Teichm\"uller curves from the annular billiard]
    We can similarly deform the annulus in \autoref{fig: annulus-billiard} to get more explicit Teichm\"uller curves. More precisely, the vertices of this annulus lie in $\mb Q(\sqrt 2)$, and as in the corona case we deform these vertices coordinate-wise by sending $a+b\sqrt 2\mapsto a+bs$, for $s$ close enough to $\sqrt 2$. These deformed translation surfaces all lie in $\widetilde{\mc N}_{F4}$, and generate a Teichm\"uller curve if $s$ is rational, or real quadratic and such that $(s+1)(s'+1)=-1$, where $s'$ is the Galois conjugate of $s$.  
\end{remark}
\section{The $H_3$ invariant subvariety}
In a very interesting recent work, Delecroix--R\"uth found experimentally an invariant subvariety in $Q_4(11,1)$, whose square root covers give an invariant subvariety  in $\Omega_8(12,2)$. They did so by studying the $\GL$-action  on a $(3,4,13)$-triangle, and proved that this orbit closure contains quadrilaterals $\{\frac{2\pi}{10}, \frac{2\pi}{10}, \frac{3\pi}{10}, \frac{13\pi}{10}\}$, and moreover that the field of definition is either $\mb Q$ or $\mb Q(\sqrt 5)$. 

In this section, we will construct invariant subvarieties in precisely these strata, with field of definition $\mb Q(\sqrt 5)$. We have however not managed to show that it contains the unfolding of  the triangle or the quadrilateral specified above, and therefore have not proven that our example is the one found experimentally by Delecroix--R\"uth. The reason that this is somewhat tricky is that we construct our $\mc N_{H3}\subset Q_4(11,1)$ by constructing first an open set, and then taking closure: on this open set, we have, among other data, genus four curves which come with a map to $\mb P^1$ with $W(H_3)/\pm I$ monodromy. It seems that the triangle and quadrilaterals of Delecroix--R\"uth lie on the boundary of $\mc N_{H3}$, and correspond to where the monodromy drops from $W(H_3)/\pm I$ to a subgroup. Presumably, our construction does agree with their example, and this can be proven by a more elaborate analysis of the boundary of $\mc N_{H3}$.

\subsection{Dodecahedral geometry} Recall that $W(H_3)$ is the subgroup of $\mathrm{GL}_3(\mb C)$ generated by reflection symmetries of the dodecahedron $\mscr D\subset \mb R^3$. This group is isomorphic to $A_5\times \{\pm I\}$. Note that we can either think of the subgroup $A_5$ as the orientation preserving symmetries of $\mscr D$, or the quotient $A_5$ as the action of $W(H_3)$ on the six pairs of opposite faces of $\mscr D$. In the following we usually use the latter interpretation. 

%Fix a dodecahedron $\mscr D$ in $\mb{R}^3$. 
Consider the six face axes of $\mscr D$ and  let $L_i$ be the linear forms corresponding to the hyperplanes orthogonal to these six axes. We use the normalization 
\begin{equation}\label{eqn: linear-forms-dodec}
    (L_1,\ldots,L_6)=
(b+\phi c,b-\phi c,a+\phi b,a-\phi b, c+\phi a, c-\phi a),
\end{equation}
where $\phi=\frac{1+\sqrt5}{2}$. That is, these are linear forms in the variables $a,b,c$.

\subsection{Dodecahedral ansatz and summary of construction}
Motivated by the $F4$ construction and \cite{DR}, we seek a diagram of curves of the following form:

\begin{definition}\label{defn: h3-hurwitz}
Let $\mscr{S}$ be the moduli space of tuples $(X, A, q)$, where $X, A$ are smooth projective curves, $q$ is a quadratic differential on $A$, along with maps $\varphi, \pi, f$ fitting into the following diagram
\[
\begin{tikzcd}[row sep=large, column sep=large]
X \arrow[d, "\varphi"'] \arrow[dr, "f"] & \\
A \arrow[r, "\pi"'] & \mathbb{P}^1,
\end{tikzcd}
\]
up to change of coordinates on the $\mb{P}^1$, such that:
\begin{itemize}
    \item $f$ has Galois closure $Z\to \mb{P}^1$ with Galois group $W(H_3)$,
    \item $X=Z/H_{\face}$ where $H_{f}$ denotes the stabilizer of a face $F$ of the dodecahedron, $A=Z/H^{\pm}_{f}$ where $H^{\pm}_{f}$ is the stabilizer of the pair $(F, -F)$. 
    \item $\pi$ is branched at eight points, at seven of which the local monodromy is a reflection, and at the eighth, which we may assume without loss of generality to be $\infty\in \mb{P}^1$, it is a Coxeter element. 
    \item It follows from the previous point that $\pi^{-1}(\infty)=5P+Q$ for some points $P, Q$. We further insist that $\varphi$ is branched at both $P$ and $Q$, and that the  quadratic differential $q$ satisfies
    \[
    \divisor(q)=11P+Q.
    \]
    \item $X\to A$ is the square root cover of $q$.
\end{itemize}
\end{definition}
The last condition comes from our desire to match the experimental example of \cite{DR}. 
\begin{proposition}
    We have 
    \[
    g(A)=4, \qquad g(X)=8, \qquad g(Z)=145, \qquad \divisor(\omega)=12P_X+2Q_X,
    \]
    where $P_X, Q_X\in X$ are the points lying over $P, Q$, respectively.
\end{proposition}
\subsection*{Summary of the construction}
 Our goal now is to show that the locus defined by \autoref{defn: h3-hurwitz} is non-empty, and we do so by constructing a two dimensional locus in there. Here we  give a summary of the construction. Our first construction of a point in this loucs proceeded by writing down parametrized curves $\mb A^1\to V/W(H_3)$, which gives rise to Galois covers of $\mb{A}^1$ via pullback.  We then impose the conditions in \autoref{defn: h3-hurwitz}, and prove, rather laboriously, that the space of such maps is non-empty by finding a point over a finite field and lifting. The geometric construction here was arrived at after several weeks of tinkering. I am quite sure that there is a simpler geometric construction, akin to the $F_4$ one, but I have unfortunately not been able to find it.

We first consider two plane curves: the Chebyshev quintic $G=G_{4,5}$ and cubic  $H=H_{2,3}$--see \autoref{defn: chebyshev-curves}. We abuse notation by denoting the curves and their defining equations by the same symbols $G, H$. Then $G$ has six nodes, all of which lie also on $H$, and $G$ and $H$ have sixfold contact along a line $L_{\infty}$ at  infinity. We then consider a two parameter of lines $\{\ell=0\}\subset \mb P^2$, and form the net of sextic curves 
\[
A_0=H^2+\ell G.
\]
 This family of sextic curves again have six nodes, and their normalizations are the genus four curves $A$ we seek.  The choice of $\ell$ is forced by the condition of having $W(H_3)/\pm I$-monodromy. The map to $\pi$ from \autoref{defn: h3-hurwitz} is then chosen to be the projection to $L_{\infty}$, and it turns out that a quadratic differential $q$ satisfying the conditions in \autoref{defn: h3-hurwitz} exists.

\subsection{Geometric consequences}\label{section: geometric-consequences}
Suppose $(X, A, \varphi, \pi, f)$ is an object of $\mscr{S}$. Let $L=\mscr{O}_A(5P+Q)$. 

\begin{lemma}\label{lemma: plane-sextic}
The line bundle $L$ is basepoint free, with $h^0(L)=3$. Its complete linear system maps $A$ birationally onto a plane sextic. Moreover, $h^0(K_A-3P)=1$.
\end{lemma}
\begin{proof}
That $L$ is basepoint free follows from the fact that  $5P+Q$ is a fiber of $\pi: A\to \mb{P}^1$. If $L\simeq K_A$, the relation $2K_A\sim 11P+Q$ would imply $P\sim Q$, which is impossible for a positive genus curve.  We therefore deduce from Riemann--Roch that $h^0(L)=3$. 
Therefore the complete  linear system $|5P+Q|$ gives a map $A\to \mb{P}^2$. If this were not birational, then the map $\pi$ would factor non-trivially, meaning that the monodromy action on the sheets of $A\to \mb{P}^1$ is imprimitive--that is, there is a partition of the sheets into blocks which is preserved by the monodromy action. But by assumption this is the $A_5$-action on the face axes of a dodecahedron, which is primitive, so we have a contradiction; that is, the map induced by $|5P+Q|$ is birational onto its image. 

Now put $N=K_A-3P$, which has degree three. We have 
\[
N^2=L, \qquad h^0(N)=h^0(3P)\geq 1.
\]
Suppose $h^0(N)\geq 2$, so then by Clifford's inequality we have  $h^0(N)=2$. Since the three products of  basis elements of $h^0(N)$ are  linearly independent, we deduce $\Sym^2 H^0(N)=H^0(L)$. The basepoint freeness of $L$ implies the same for $N$. Then $\pi$ would again factor through the degree three map given by $N$, again contradicting primitivity of the $A_5$-action. Therefore $h^0(N)=1$, as claimed.  
\end{proof}
\begin{definition}\label{defn: plane-sextic-squared-axis-coords}
    We write $A_0$ for the plane sextic given by \autoref{lemma: plane-sextic}, i.e. the image of $A$ under the complete linear system $|5P+Q|$. Writing $N=\mc K_A(-3P)$ as in the proof of \autoref{lemma: plane-sextic}, we can then fix a non-zero $\eta\in H^0(N)$, which is a one-form such that $\divisor(\eta)=3P+D_{\eta}$ for some degree three effective divisor $D_{\eta}$. Write $x:= \frac{\eta^2}{q}$, which is a rational function satisfying 
\[
\divisor(x)=2D_{\eta}-5P-Q.
\]
\end{definition}

Thus $x$ may be viewed as a section of $L$, and its vanishing locus is a tritangent $M$ of $A_0$, i.e. a line tangent to $A_0$ at each of the three points of $D_{\eta}$.

Write also $r=\varphi^*\eta/\omega$; this is a rational function on $X$, odd with respect to the covering involution of $\varphi: X\to A$. 

\begin{lemma}\label{lemma: galois-conj-function}
    Write $r_Z$ for the pullback of $r$ to $Z$. Then the representation of $G$  
    \[
    U:= \mathrm{span}\{g\cdot r_Z| g\in W\}
    \]
    is isomorphic to $V$ or $V^{\sigma}$, these being the dodecahedral representation of $W$ and its dual. Consequently, for each $t\in \mb{P}^1$, there is a vector $\mathbf{v}(t)$ such that the values of $r$ on the fiber $f^{-1}(t)$ are precisely 
    \[
    \pm L_1(\mathbf{v}(t)), \cdots, \pm L_6(\mathbf{v}(t)).
    \]
    Moreover, $\mathbf{v}(\infty)$ is the vector through the center of the distinguished face $F$ in $V$ or $V^{\sigma}$.
\end{lemma}

\begin{proof}
    Let $p_X, q_X$ denote the preimages in $X$ of $P, Q$ respectively. From the construction of $r$, we see that the pole divisor $(r)_{\infty}$ is bounded by $5p_X+q_X$. 

    Let $R_{\infty}$ be the reduced divisor in $Z$ above $\infty\in \mb{P}^1$, so $R_{\infty}$ lies above $p_X, q_X$. 

    \begin{claim}\label{claim: mult-one}
        The space
        \[
        E:= H^0(Z, \mscr{O}_Z(5R_{\infty}))^{H, -}
        \]
        is one-dimensional and spanned by $r_Z$.
        Here the superscript denotes the odd part of the $H$-invariants.
    \end{claim}
    \begin{proof}
It is straightforward to check that $r_Z\in E$, and we now show that any other element in $E$ is a scalar multiple.       Any element $e$ in $E$ descends to a rational function on $X$, with poles bounded by $5p_X+q_X$. Multiplying by $\omega$ gives a holomorphic differential which descends further to $A$. This holomorphic differential vanishes to order at least three at $P$, and hence lies in $H^0(A, K_A-3P)=\mb{C}\cdot \eta$. We therefore see that $e$ is a scalar multiple of $r_Z$, as required.
    \end{proof}

    Since $r_Z$ is invariant under $H$ and lies in the odd part of $H^{\pm}/H$, $U$ is a quotient of $\mb{C}[W/H]^-$. A simple computation shows that the latter is precisely $V\oplus V^{\sigma}$. Moreover, the claim above shows that $U$ cannot be the entirety $v\oplus V^{\sigma}$, since each $V, V^{\sigma}$ has an $H$ invariant vector which is odd for the action of $H^{\pm}/H$. Therefore $U$ is isomorphic to $V$ or $V^{\sigma}$, as required.

    Then we simply take $\mathbf{v}(t)$ to be any vector in the orbit $W\cdot r_Z$, and the claim about the values of $r$ on $f^{-1}(t)$ follows immediately since $X$ is the quotient $Z/H$.

For the claim about $P, Q$, note that $f^{-1}(\infty)=10P+2Q$, and therefore there is a vector $\mathbf{v}(\infty)$ such that 
\[
    \pm L_1(\mathbf{v}(\infty)), \cdots, \pm L_6(\mathbf{v}(\infty))
    \]
consists of two values, one with multiplicity ten and the other with multiplicity two. The only such vector is one through a face of the dodecahedron.
    
\end{proof}

\begin{corollary}\label{cor: ratio-5}
    For each $t\in \mb{P}^1$, there is a vector $\mathbf{v}(t)\in U$ such that the values of $x$ on the fiber $f^{-1}(t)$ are given by 
    \[
    L_1^2(\mathbf{v}(t)), \cdots, L_6^2(\mathbf{v}(t)).
    \]
    Moreover, $x(Q)=5x(P)$.
\end{corollary}
\begin{proof}
    The first part follows immediately from \autoref{lemma: galois-conj-function}. For the second claim,  from the last part of the statement of \autoref{lemma: galois-conj-function}, we know that, up to simultaneous scaling, $x(P), x(Q)$ are the values of the $L_i^2$ on the vector through the center of the face $F$. In other words, $x(Q)$ is the square of the projection length of the center of $F$ onto its own axis, and $x(P)$ is the squared projection length of the other centers onto this same axis. It is elementary to see that their ratio is $5$. 
\end{proof}

\begin{theorem}\label{thm: cross-ratio-Eckardt}
    For an object of $\mscr{S}$, write $A_0, M$ for the plane sextic  and $M$  the tritangent as above. Put $L_{\infty}=PQ$, $R=M\cap L_{\infty}$. 
    \begin{enumerate}
        \item The cross ratio $[P, O; Q, R]$ is $-4$.
        \item Suppose $A_0$ has six ordinary nodes (which is the generic number for a plane sextic), with no three collinear and no conic through all six. Then there exists a cubic surface $S$, along with an Eckhardt point $O$, a quadric $Q_1$ such that $A=S\cap Q_1\subset \mb{P}^3$ is the canonical embedding of $A$. We can label the nodes by $N_1^{\pm}, N_2^{\pm}, N_3^{\pm}$ so that the lines $N_i^+N_i^-$ are concurrent. In fact, the concurrency is at the image of $O$ under a blow-down map $\beta: S\to \mb{P}^2$.
    \end{enumerate}
\end{theorem}

\begin{proof}
    We first prove (1). We use the rational function $x$, viewed as a section of $\mscr{O}_{A}(5P+Q)$, i.e. a coordinate of the plane in which $A$ is embedded as a sextic curve. Then $M$ is precisely the line $x=0$. Moreover $x(O)=\infty$. Therefore
    \[
    [P, O; Q, R]= \frac{(x(P)-x(Q))(x(O)-x(R))}{(x(P)-x(R))(x(O)-x(R))}=\frac{x(P)-x(Q)}{x(Q)}=-4,
    \]
    where the last equality follows from \autoref{cor: ratio-5}.

    We come onto (2). Since $A_0$ is assumed to have six nodes, we can blow up the $\mb P^2$ at these points to obtain a smooth cubic surface $S$, anti-canonically embedded into $\mb{P}^3$. The strict transform then resolves the nodes of $A_0$, and hence is a curve on $S$ isomorphic to $A$. The class of $A$ is 
    \[
    A\sim 6h - 2\sum_{i=1}^6 E_i=-2K_S,
    \]
    where $h$ is the hyperplane class on the blow-up $\mb{P}^2$, and $E_i$ are the exceptional divisors.
    Therefore, by adjunction, 
    \[
    K_A = -K_S|_A. 
    \]
    The latter is precisely $\mscr{O}(1)|_A$ since $S$ is anti-canonically embedded, and hence $A$ is canonically embedded. It is straightforward to check that $A$ is the intersection of $S$ with a uniquely determined quadric $Q_1$. 

    Now the given projection map $f: A\to \mb{P}^1$ is given by projecting $A_0\subset \mb{P}^2$ from a point in $\mb{P}^2$; let's call this point $O$. 

    By \autoref{lemma: galois-conj-function}, the coordinates of each fiber $f^{-1}(t)$ are given by 
    \[
    L_1^2(\mathbf{v}(t)), \cdots, L_6^2(\mathbf{v}(t))
    \]
    for some vector $\mathbf{v}(t)$. 
    Each node corresponds to where $L_i^2=L_j^2$ for some $i\neq j$. By \autoref{lemma: collision-node}, there is another pair of indices $i', j'$ such that $L_{i'}^2=L_{j'}^2$. In other words, for each node $N$, the line $ON$ passes through another node.  We can therefore label the nodes as $N_1^{\pm}, N_2^{\pm}, N_3^{\pm}$ such that the lines $N_i^+N_i^-$ concur at $O$. Then these three lines have strict transforms which are again lines on $S$, and therefore the preimage of $O$ is an Eckhardt point.
\end{proof}
We record the following simple lemma about the configuration of lines $L_i$'s; when translated to the $W(H_3)/\pm I$ cover $A_0\to \mb P^1$, it says that nodes of $A_0$ come in pairs.
\begin{lemma}\label{lemma: collision-node}
    If $\mathbf{v}$ is a vector $(a,b,c)$ such that $L_i^2(\mathbf{v})=L_j^2(\mathbf{v})$, then there is another pair $i', j'$ such that $L_{i'}^2(\mathbf{v})=L_{j'}^2(\mathbf{v})$.
\end{lemma}
\begin{proof}
    This follows either from staring at a dodecahedron, or algebraically from the formulas \eqref{eqn: linear-forms-dodec}: for example, 
    \begin{align*}
        L_1=L_3 &\iff  b+\phi c=a+\phi b\\
        &\iff \phi b+\phi^2c = \phi a+\phi^2 b\\
        &\iff \phi b +(1+\phi) c=\phi a+(1+\phi)b\\
        &\iff c-\phi a = b-\phi c \\
        &\iff L_6 = L_2,
    \end{align*}
    and similarly $L_1=-L_3 \iff L_4=L_5$, and so on.
\end{proof}
\subsection*{The quintic curve}
We continue the setup from \autoref{defn: h3-hurwitz} and \autoref{thm: cross-ratio-Eckardt}. We now analyze the given quadratic differential $q$. So suppose we have an genus four curve $A$, canonically embedded as the intersection of a cubic surface $S$ and quadric $Q_1$ in $\mb{P}^3$ (with the specific $S, Q_1$ provided by \autoref{thm: cross-ratio-Eckardt}). Let $L_{\infty}$ be the line in $\mb P^2$ with intersection $5P+Q$ with $A_0$, and let $C\subset S$ be its strict transform. It is straightforward to check that $C$ is a twisted cubic in $\mb{P}^3$. 

Then, as $A$ is canonically embedded,  every quadratic differential $q$ is the restriction of a quadric, which is unique modulo $Q_1$: see \cite{VakilClass46}. For our given quadratic differential $q$, take any quadric $Q_2'$ defining it. Since $Q_2'\cap C$ contains $5P+Q$ which already has the expected degree six, we can modify $Q_2'$ by adding a multiple of $Q_1$ to obtain $Q_2$ which vanishes identically on $C$. Then 
\[
Q_2\cap S=C\cup C'
\]
for another twisted cubic $C'$. Since $A\cap Q_2 =11P+Q$ and $A\cap C=5P+Q$, we have 
\[
A\cap C'=6P.
\]
\begin{proposition}\label{prop: quintic-from-blow-down}
    The projection of $C'$ under the blow-down map $S\to \mb P^2$ is a rational quintic curve with six double points at $N^{\pm}_1, N^{\pm}_2, N^{\pm}_3$. It has contact $6P$ with $A_0$ and $5P$ with $L_{\infty}$.
\end{proposition}

\begin{proof}
    Write $\Pi$ for the hyperplane class on  $S$, and $h=\beta^*\mscr{O}_{\mb P^1}(1)$.  Note that $C+C'\sim 2\Pi$, and also $C\sim h$ and therefore 
    \[
 C'\sim 2\Pi-h=-2K_S-h=2(3h-\sum_iE_i)-h= 5h-2(\sum_iE_i).
\]
    Therefore $\beta(C')$ has degree five and multiplicity two at each $\beta(E_i)$, which are precisely the points $N_1^{\pm}, N_2^{\pm}, N_3^{\pm}$.
    The sixfold and five-fold contacts of $\beta(C')$ with $A_0$ and $L_{\infty}$ follow respectively from the sixfold and fivefold contacts of $C'$ with $A$ and $C$.
\end{proof}

\subsection{The construction}
We start with a very special rational quintic plane curve with six nodes, which is an example of a  Chebyshev curve. We first fix conventions for Chebyshev polynomials. 
\begin{definition}
    The Chebyshev polynomials of the first kind $C_n$ are the polynomials such that 
    \[
    C_n(z+z^{-1})=z^n+z^{-n}.
    \]
    The Chebyshev polynomials of the second kind $S_n$ are the polynomials such that
    \[
    S_n(z+z^{-1}) = z^n+z^{n-2}+\cdots + z^{-n}.
    \]
    It is straightforward to check that 
    \[
    C_n(2\cos \theta ) = 2\cos(n \theta), \qquad S_n(2\cos \theta) = S_n(2\cos\theta)=\frac{\sin((n+1)\theta)}{\sin\theta}.
    \]
\end{definition} 
By definition, the Chebyshev polynomials of the first kind satisfy 
\begin{equation}\label{eqn: chebyshev-compose}
    C_n(C_m)=C_m(C_n)=C_{nm}.
\end{equation}
\begin{definition}\label{defn: chebyshev-curves}
    For $n,m\geq 1$, we define the   plane curve $G_{m,n}$ in $\mb{A}^{2}_{t,y}$ given by 
    \[
    C_n(t)=C_m(y).
    \]
      We call these the Chebyshev curves of the first kind. Similarly, we define the Chebyshev curves $H_{m,n}$ of the second kind by 
      \[
      S_n(t)=S_m(y).
      \]
    Note that $G_{m,n}$ contains the parametrized curve 
    \[
    z\mapsto (C_m(z), C_n(z)). 
    \]
    %= (z^4-4z^2+2, z^5-5z^3+5z).
    %\]
    When $(m,n)=1$, it is straightforward to check that $G_{m,n}$
   \begin{figure}
\centering
\newcommand{\chebpanel}[2]{%
  \begin{tikzpicture}[x=.067\linewidth,y=.067\linewidth,
                      baseline=(caption.base)]
    \draw[gray!60,thin] (-2.1,0) -- (2.1,0);
    \draw[gray!60,thin] (0,-2.1) -- (0,2.1);
    \foreach \v in {-2,-1,1,2}{
      \draw[gray!60,thin] (\v,-.035) -- (\v,.035);
      \draw[gray!60,thin] (-.035,\v) -- (.035,\v);
    }
    \begin{scope}
      \clip (-2.075,-2.075) rectangle (2.075,2.075);
      % (t,y) = (C_m(z),C_n(z)), with z = 2 cos(a).
      \draw[line width=.52pt] plot[domain=0:180,samples=301,variable=\a]
        ({2*cos(#1*\a)},{2*cos(#2*\a)});
      % The two real ends, with z = +/-2 cosh(u).
      \foreach \s in {-1,1}{
        \draw[line width=.52pt] plot[domain=0:.15,samples=20,variable=\u]
          ({2*(\s)^(#1)*cosh(#1*\u)},{2*(\s)^(#2)*cosh(#2*\u)});
      }
    \end{scope}
    \node[below,font=\footnotesize,inner sep=0pt] (caption) at (0,-2.28)
      {$G_{#1,#2}\colon\ C_{#2}(t)=C_{#1}(y)$};
  \end{tikzpicture}%
}
\begin{tikzcd}[column sep=1.2em,cells={nodes={inner sep=0pt}}]
  \chebpanel{3}{4} & \chebpanel{5}{4} & \chebpanel{5}{6}
\end{tikzcd}
\caption{Real Chebyshev curves with three, six, and ten nodes, respectively.}
\end{figure}

    %From \eqref{eqn: chebyshev-compose}, we can write it as the plane curve 
    %\[
    %C_5(y)-C_4(t)=0.
    %\]
\end{definition}
\begin{proposition}\label{prop: chebyshev-curve-properties}
    \begin{enumerate}
        \item 
    The curve $G_{n,m}$ has $(n-1)(m-1)/2$ nodes at 
    \[
\boxed{\quad
(t,y)=\left(2\cos\frac{i\pi}{n},\,2\cos\frac{j\pi}{m}\right),
\qquad
1\le i<n,\quad 1\le j<m,\quad i\equiv j\pmod 2.
\quad}
\]
For $m$ odd, we can group these nodes in $(n-1)$ groups of $(m-1)/2$, where each group lies on the line with fixed $t=2\cos\frac{i\pi}{n}$ for some $i$. These $(n-1)$ lines are concurrent at the point $O=[0:1:0]$. 
\item $H_{m-2, n-2}$ passes through all the nodes of $G_{m,n}$.
\item Both $G_{m,n}$ and $H_{m,n}$ are tangent to the line at infinity at $P=[1:0:0]$ to order $\mathrm{max}\{m,n\}$
    \end{enumerate}
    %We can label the nodes as $N^{\pm}_1, N^{\pm}_2, N^{\pm}_3$ so that the lines $N^{+}_iN^{-}_i$ are concurrent at the point $O=[0:1:0]$.
     %Finally, $G$ has fivefold tangency with the line at infinity, at the point $P:=[1: 0:0]$.
\end{proposition}
\begin{proof}
    For the first claim, see \cite[Proposition 1]{koseleff2011chebyshev}. The other assertions follow immediately from the definitions.
\end{proof}
\begin{corollary}\label{cor: quintic-cubic}
    Write $G=G_{4,5}$, $H=H_{2,3}$, and $P=[1:0:0]$. Then 
    \begin{itemize}
        \item $G$ is a quintic plane curve with six nodes, tangent to the line at infinity to order five at $P$,
        \item $H$ passes through all six nodes, and is tangent to the line at infinity to order three at $P$. 
        \item Moreover, we can label the six nodes by $N_1^{\pm}, N_2^{\pm}, N_3^{\pm}$ so that the lines $N_i^+N_i^-$ are concurrent at $O=[0:1:0]$.
    \end{itemize}  
    
\end{corollary}

\begin{figure}
  \centering
  \scalebox{0.7}{%
  \begin{tikzpicture}
  \definecolor{chebblue}{HTML}{183E58}
  \definecolor{chebred}{HTML}{C52529}
  \definecolor{chebrust}{HTML}{AB542F}
  \pgfmathsetmacro{\chebroot}{sqrt(2)}
  \pgfmathsetmacro{\chebphi}{(1+sqrt(5))/2}
  \pgfmathsetmacro{\chebinvphi}{\chebphi-1}

  \tikzset{
    cheb curve/.style={no marks, line width=1.05pt, line join=round},
    cheb guide/.style={chebrust, line width=.7pt, line cap=round,
                       dash pattern=on 0pt off 2.6pt},
    cheb dot/.style={draw=white, fill=chebrust, line width=.4pt}
  }
  % Arguments: t, y, pair index, sign, label placement.
  \newcommand*{\chebnode}[5]{%
    \filldraw[cheb dot] (axis cs:#1,#2) circle[radius=1.95pt];
    \node[font=\footnotesize, inner sep=0pt, #5]
      at (axis cs:#1,#2) {$N_{#3}^{#4}$};
  }

  \begin{axis}[
    scale only axis, width=.86\linewidth, height=.709\linewidth,
    xmin=-3.10, xmax=3.10, ymin=-2.30, ymax=2.81,
    axis lines=left, axis line style={gray!70,thin,-},
    tick align=outside, tick style={gray!70}, tick label style={font=\footnotesize},
    xtick={-1.41421356,0,1.41421356}, xticklabels={$-\sqrt2$,$0$,$\sqrt2$},
    ytick={-2,-1,0,1,2}, xlabel={$t$}, ylabel={$y$},
    xlabel style={at={(axis description cs:1,0)},anchor=north,yshift=-2pt},
    ylabel style={at={(axis description cs:0,1)},anchor=south,rotate=-90,yshift=2pt},
    legend columns=4, legend cell align=left,
    legend style={at={(axis description cs:.5,1.06)},anchor=south,
                  draw=none,font=\footnotesize,column sep=2pt},
  ]
    \pgfplotsinvokeforeach{-\chebroot,0,\chebroot}{
      \draw[cheb guide] (axis cs:#1,-2.30) -- (axis cs:#1,2.81);
    }

    % G_{4,5}: (t,y) = (C_5(z),C_4(z)).
    \addplot[cheb curve,chebblue,domain=-2.08:2.08,samples=501]
      ({x^5-5*x^3+5*x},{x^4-4*x^2+2});
    \addlegendentry{Quintic $G_{4,5}$}

    % H_{2,3}: t^2 = y^3-2y+1. First draw its oval (x in degrees).
    \addplot[cheb curve,chebred,domain=0:360,samples=241]
      ({sqrt(5)/2*sin(x)*sqrt((3-sqrt(5)*cos(x))/2)},
       {(sqrt(5)*cos(x)-1)/2});
    \addlegendentry{Cubic $H_{2,3}$}

    % Its unbounded component is parametrized by y = 1+x^2.
    \addplot[cheb curve,chebred,forget plot,domain=-1.4:1.4,samples=201]
      ({x*sqrt(1+3*x^2+x^4)},{1+x^2});

    % Pair i lies on t = 2 cos(i*pi/4); the upper node has sign +.
    \chebnode{-\chebroot}{\chebphi}{3}{+}{anchor=east,xshift=-9pt}
    \chebnode{-\chebroot}{-\chebinvphi}{3}{-}{anchor=east,xshift=-9pt}
    \chebnode{0}{\chebinvphi}{2}{+}{anchor=west,xshift=9pt,yshift=3pt}
    \chebnode{0}{-\chebphi}{2}{-}{anchor=west,xshift=4pt,yshift=-11pt}
    \chebnode{\chebroot}{\chebphi}{1}{+}{anchor=west,xshift=9pt}
    \chebnode{\chebroot}{-\chebinvphi}{1}{-}{anchor=west,xshift=9pt}

    \addlegendimage{cheb guide,no marks}
    \addlegendentry{Lines through pairs}
    \addlegendimage{only marks,mark=*,mark size=1.95pt,mark options={cheb dot}}
    \addlegendentry{Nodes}
  \end{axis}
\end{tikzpicture}%
}
  \caption{The cubic $H_{2,3}$ passes through the six nodes of the
    quintic $G_{4,5}$. Each dotted line joins a pair $N_i^+,N_i^-$.}
  \label{fig:chebyshev-quintic-cubic}
\end{figure}
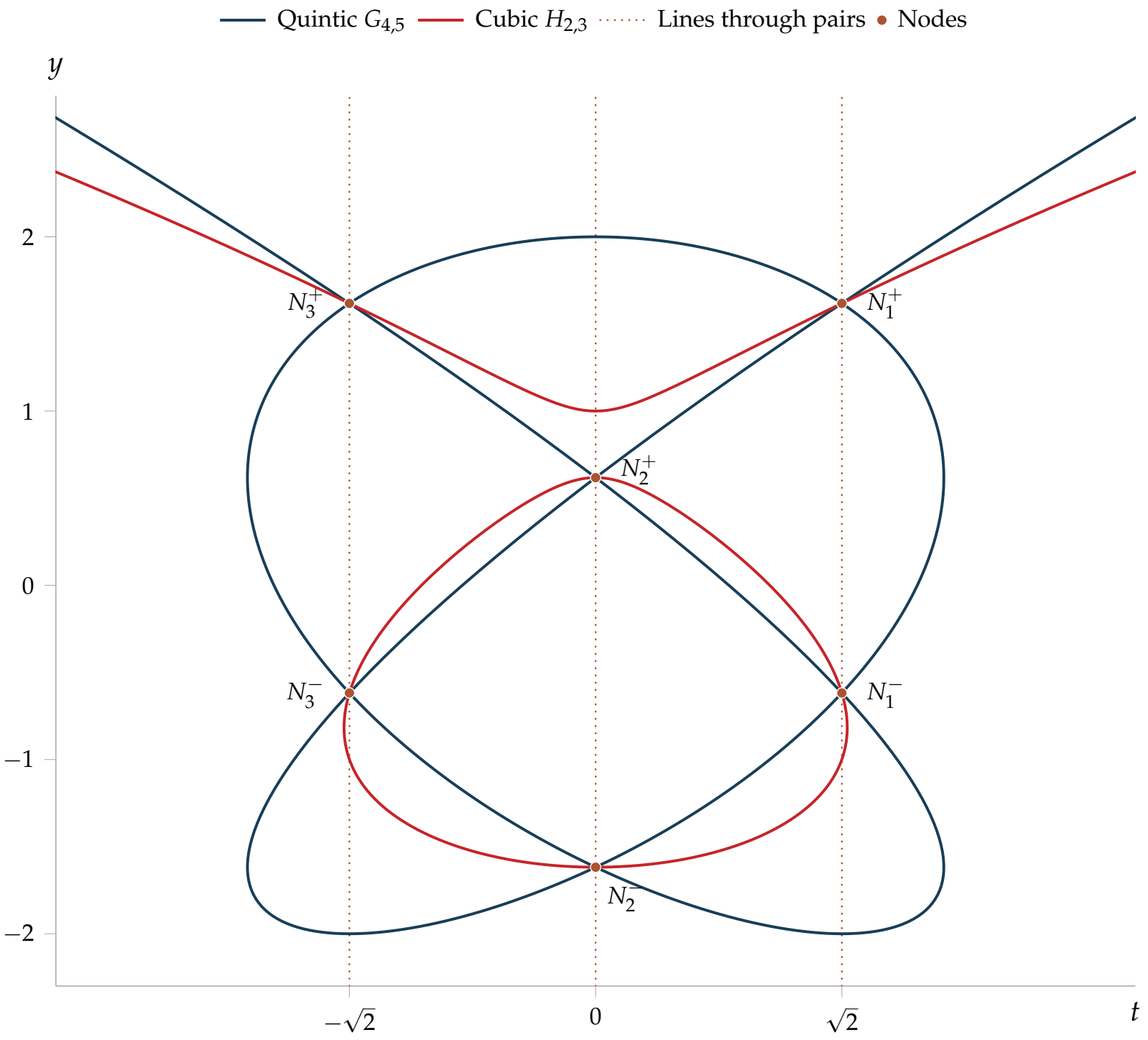
\subsection{The strategy}
We now work backwards to construct the desired sextic curves. Recall that from \autoref{prop: quintic-from-blow-down}, a sextic curve with the desired properties gives rise to a plane quintic with six nodes which may be grouped into concurrent pairs (and with further properties, as given by the proposition). Our ansatz is to take this quintic to be the Chebyshev quintic $G_{4,5}$. Having made this choice, we now aim to construct a sextic plane curve $A_0$ having six nodes at the six nodes $N_i^{\pm}$  of $G$, and  also has sixfold contact with $G$ at $P$, and such that projection from $O$ exhibits it as an $A_5$-cover. 

We first seek a cubic $H$ such that the sextic $H^2$ satisfies the desired properties. This means that $H$  must pass through the six nodes and have three-fold tangency with the line at $\infty$ at $P$. There is a unique such cubic: indeed, working on the cubic surface $S=\mathrm{Bl}_{\{N^{\pm}_i\}}\mb{P}^2$, we seek a hyperplane section with threefold tangency at $P$: there is a unique such plane, namely the osculating plane to $S$ at $P$.  In fact, we already found this cubic in \autoref{cor: quintic-cubic}: it is the Chebyshev curve of the second kind $H_{2,3}$, given by
\[
H=y^3-2y-t^2+1.
\]
%and it is straightforward to check that this has the desired properties.

Now suppose $F$ is such a sextic. Then  $H^2|_G$ and $F|_G$ have the same zero divisors (recall that we want $A\cap C'=6P$) and hence 
\[
H^2\equiv F (\bmod G).
\]
Therefore we can write $F=H^2+\ell G$ for a linear form $\ell$. Note that this  sextic has $\ell=0$ as a tritangent, which must then agree with the tritangent defined by $x$ in \autoref{defn: plane-sextic-squared-axis-coords}. However, not every $\ell$ works, because there is a constraint on the cross ratio as in \autoref{thm: cross-ratio-Eckardt}, which was a coordinate-invariant way to record the fact that $x(Q)=5x(P)$.

\begin{lemma}\label{lemma: coeff-c}
    Suppose that $A_0$ defined by $F=H^2+\ell G$ satisfies the properties in \autoref{defn: h3-hurwitz}, and in particular the cross-ratio property of \autoref{thm: cross-ratio-Eckardt}. Suppose also that $A_0$ has at most one tritangent. Write, in affine coordinates 
    \[
    \ell=cy+ \lambda t+\mu.
    \]
    Then we must have $c=-4/5$.
\end{lemma}
\begin{figure}
    \centering
    \includegraphics[width=0.7\linewidth]{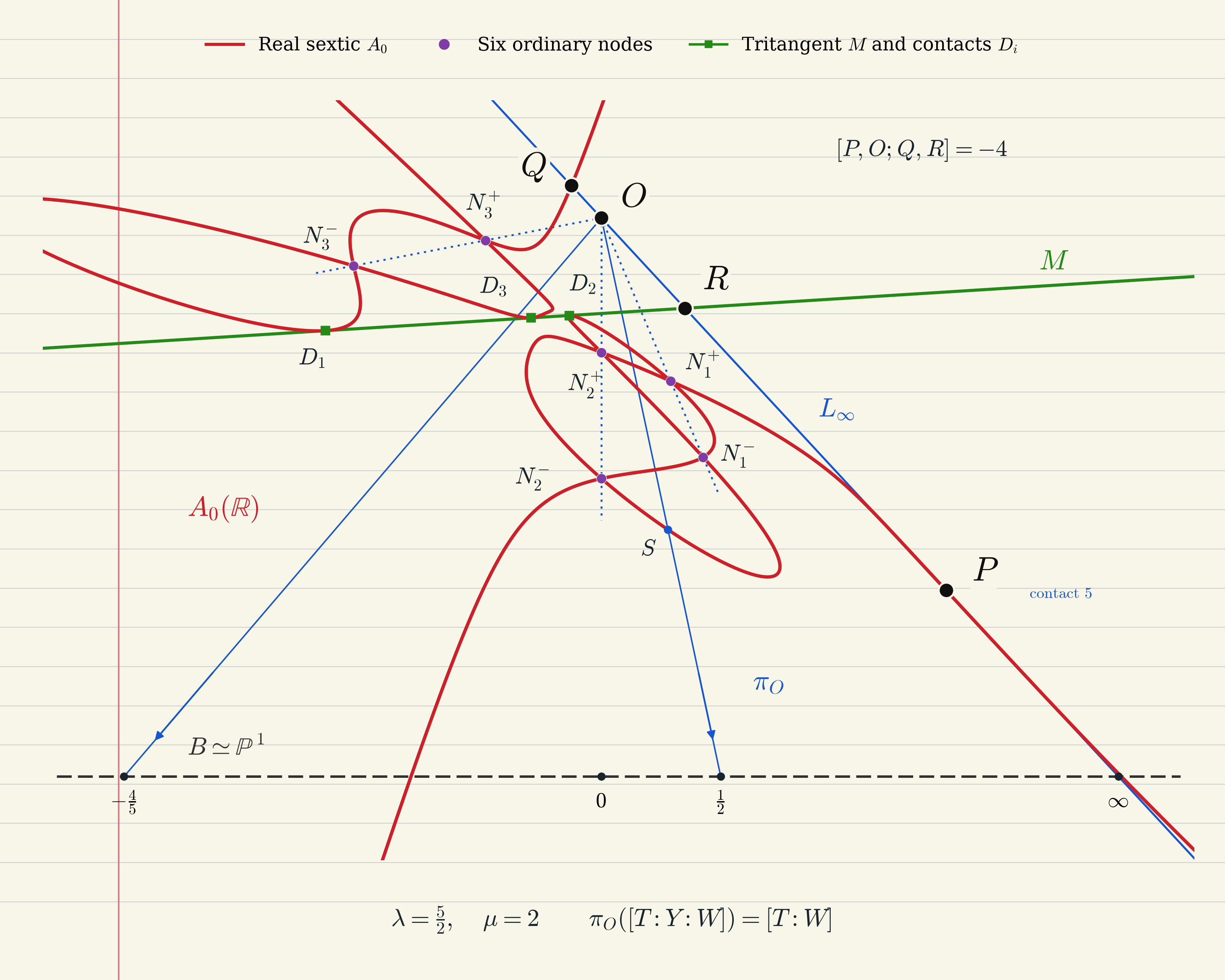}
    \caption{Geometry of the  sextic plane curve $A_0$, its six nodes, and tritangent line}
    \label{fig:placeholder}
\end{figure}
The proof of this lemma is postponed. Given this lemma, we have nailed down all possible choices: indeed the expected number of moduli of our plane sextics is three, and fixing the quintic this should cut the number of moduli to two, which is given precisely by varying $\lambda, \mu$ in the coefficients of $\ell$. 

It therefore remains to check that for such sextics, the projection to $t$ really does give $A_5$-monodromy. This will be done in the next sections.
\begin{proof}[Proof of \autoref{lemma: coeff-c}]
    Recall that $x$, as defined in \autoref{defn: plane-sextic-squared-axis-coords}, defines a tritangent to $A_0$.  Since we are assuming $A_0$ has a single tritangent, we can assume that $x=\ell$. 

    But $x$ was also the squared axis coordinate, and satisfies $x(Q)=5x(P)$. 

    We compute the coordinates of $Q$, namely the intersection of $F=0$ with the line at infinity. Write $G^h, H^h, F^h, \ell^h$ for the homogeneous forms of $G, H, F, \ell$, respectively. In particular, we have
    \begin{align*}
        G^h&= Y^5-5Y^3W^2+5YW^4 -T^4W+4T^2W^3-2W^5, \\
        H^h&= Y^3-2YW^2-T^2W+W^3,\\
        \ell^h &= cY+\lambda T+\mu W. 
    \end{align*}
    Now intersecting with the line at infinity $W=0$:
    \[
    F^h(T, Y, 0)= Y^6+(\lambda T+cY)Y^5,
    \]
    and so $P=[1: 0: 0]$, $Q=[-(1+c): \lambda:0]$. 

    Using $\tau:=\ell/y=(cy+\lambda t+\mu)/y$ as an affine coordinate, we get (recalling that $R$ lies on the line $\ell=0$) 
    \[
    (\tau(P), \tau(O), \tau(Q), \tau(R)) =(\infty, -1, c, 0).  
    \]
    Therefore, to have the cross ratio $[P, O; Q, R]=-4$, we must have $c=-4/5$. 
\end{proof}

\subsection{The orbit polynomial}
Use the convention for $(L_1, \cdots, L_6)$ as before. The invariants of the $W$-action on $V=\mb{C}^3$ via the dodecahedral action are given by 
\[
I_2=\sum L_i^2, \qquad I_6=(4\varphi-2)\prod L_i, \qquad I_{10} = \sum_i\prod_{j\neq i} L_j^2.
\]
In fact, $V/W=\spec\mb{C}[I_2, I_6, I_{10}]$. 

The functions $L_i^2$ then satisfy a sextic polynomial with coefficients in $I_2, I_6, I_{10}$:
\begin{align}\label{eqn: orbit-polynomial}
\mc{P}(X)&=\prod (X-L_i^2) \\
&= X^6-I_2X^5+\frac7{20}I_2^2X^4
-\left(\frac1{20}I_2^3+I_6\right)X^3
+\left(\frac1{400}I_2^4+\frac3{10}I_2I_6\right)X^2
-I_{10}X+\frac1{20}I_6^2.
\end{align}
\subsection{Explicit check}\label{section: explicit-check-A}
Write $b=\lambda t+\mu$. We wish to prove that the sextics $F$ match the orbit polynomial. To that end, we will expand  
\[
\Phi=\frac{4^6}{5^5}F=\frac{4^6}{5^5}(H^2+\ell G)
\]
as a polynomial in $\ell$ with coefficients which are polynomials in $t$. Here the $\frac{4^6}{5^5}$ factor is the make the polynomial monic in $\ell$.
For convenience, write $b=\lambda t+\mu$; then we have 
\[
\begin{aligned}
\Phi(t,\ell)={}&\ell^6-10b\ell^5+35b^2\ell^4\\
&-\left(
60b^3-\frac{64}{5}b-\frac{128}{25}(t^2-1)
\right)\ell^3\\
&+\left(
55b^4-\frac{192}{5}b^2-\frac{384}{25}b(t^2-1)
\right)\ell^2\\
&-\left(
26b^5-\frac{192}{5}b^3-\frac{384}{25}b^2(t^2-1)
+\frac{1024}{125}b
+\frac{4096}{3125}(t^4+t^2-3)
\right)\ell\\
&+5b^6-\frac{64}{5}b^4-\frac{128}{25}b^3(t^2-1)
+\frac{1024}{125}b^2\\
&+\frac{4096}{625}b(t^2-1)
+\frac{4096}{3125}(t^2-1)^2.
\end{aligned}
\]
To match this with \eqref{eqn: orbit-polynomial}, we write 
\begin{align}
    I_2(t) = &10b \label{eqn: I_2(t)} \\
    I_6(t) = &10b^3-\frac{64}{5}b-\frac{128}{25}(t^2-1) \label{eqn: I_6(t)}\\
I_{10}(t)= & 26b^5-\frac{192}{5}b^3-\frac{384} {25}b^2(t^2-1)
+\frac{1024}{125}b
+\frac{4096}{3125}(t^4+t^2-3)\label{eqn: I_10(t)}.
\end{align}
It is a slightly laborious task to check that the polynomials match exactly. 

\begin{lemma}\label{lemma: a5monodromy}
    For any $(\lambda, \mu)$ with $\lambda\neq 0$, consider the projection map to the $t$ coordinate $\pi: A_0\to \mb{P}^1$. The locally defined function
    \[
    t\mapsto \ell(t),
    \]
    given by first lifting to $A_0$ and then applying $\ell$, has six branches which are the roots of \eqref{eqn: orbit-polynomial} with $I_2(t), I_6(t), I_{10}(t)$ given as in \eqref{eqn: I_2(t)}, \eqref{eqn: I_6(t)}, \eqref{eqn: I_10(t)}. .
    
    The monodromy of $\pi$ is therefore contained in $A_5$. For the generic choice of $\lambda, \mu$, the monodromy is precisely $A_5$.
\end{lemma}
\begin{proof}
    The first statement follows immediately from our matching of the polynomials via \eqref{eqn: I_2(t)}, \eqref{eqn: I_6(t)}, \eqref{eqn: I_10(t)}. 

    It remains to check that for generic $\lambda, \mu$, the monodromy is precisely $A_5$. As before, we compute that 
    \[
    F^h(T, Y, 0)= Y^5(\frac{Y}{5}+\lambda T).
    \]
    For $\lambda\neq 0$, the fiber above $t=\infty$ is therefore $5P+Q$ with $P\neq Q$, and hence the local monodromy is induced by a five cycle.
    It suffices now to show that the sextic is irreducible: indeed, assuming this, the monodromy group is a subgroup in $A_5$ which is transitive through its action on a six element set, and contains a five cycle, and so must have order divisible by both 5 and 6. Since $A_5$ is simple, it contains no subgroup of order 30, and hence the mnodromy group must be $A_5$ itself.

    We now check irreducibility of the sextic. On the locus $G\neq0$ (which does not lose us any components, since $F, G$ are coprime), the equation is
\[
\lambda t+\mu=\frac45y-\frac{H^2}{G}.
\]
Thus the sextic is  the inverse image of a general line under the dominant map
\[
(t,y)\longmapsto\left(t,\frac45y-\frac{H^2}{G}\right).
\]
Irreducibility then follows from Bertini's theorem, as required.
\end{proof}
\begin{proposition}
    For generic choice of parameters $\lambda, \mu$, the map $\pi: A\to \mb{P}^1$ has eight branch points, including $\infty$. At the finite branch points, the local monodromy is induced by a reflection in $W$, and at $\infty$ it is induced by a rotation of order five.

\end{proposition}
\begin{proof}
    We write $Z'\to A$ for the Galois closue of $\pi: A\to \mb{P}^1$. A ramification point above $t\in \mb{P}^1$ then corresponds to a $\mathbf{v}(t)\in V$ with non-trivial stabilizing element  $g\in W$. 

Such a $g$ is either a reflection or a rotation. If $g$ were a rotation, then $\mathbf{v}(t)$ would lie on one of the rotation axes of the dodecahedron $\mscr D$, which of course passes through the origin.  Consider the map 
\[
(t,b)\mapsto (I_2(t,b), I_6(t,b), I_{10}(t,b)),
\]
given as in \eqref{eqn: I_2(t)}, \eqref{eqn: I_6(t)}, \eqref{eqn: I_10(t)}. This cuts out a surface $S\subset V$, and it is straightforward to check that, for generic $b$, $S$ does not pass through the origin. Therefore $S$ intersects the rotation axes at finitely many points, and we can take a general $b$ such that the curve 
\[
t\mapsto S(t,b)
\]
 avoids all these points. In other words, for such $b$'s the only $g\in W$ appearing as finite stabilizers of $\mathbf{v}(t)$ are reflections. Such a refleciton  has cycle type $2^21^2$ when acting on the six face axes: that is, its action on the sheets at this branch point has cycle type $2^21^2$. 

 The divisor at $\infty \in \mb{P}^1$ was already determiined to be $5P+Q$, and hence has cycle type $51$ when acting on the sheets. Since $A$ has genus four, if the number of finite branch points is $r$, then Riemann-Hurwitz implies $r=7$, as claimed.

\end{proof}
\begin{corollary}\label{cor: summary-a_0}
    We have constructed a two parameter family $(A_0, q, \ell)$, parameterized by $\lambda, \mu$ where 
    \begin{itemize}
        \item $A_0$  is a plane sextic $A_0\subset \mb{A}^2_{t,y}$ with six nodes, all of which lie on the Chebyshev curves  $G=G_{4,5}$ and $H=H_{2,3}$.
        \item The six nodes can be labeled $N_{1,2,3}^{\pm}$ so that the lines $N_i^+N_i^-$ are concurrent at $O=[0:1:0]$.
        \item the projection map to the $t$ coordinate $A_0\to \mb{P}^1$ has monodromy $A_5$. We write $\pi: A\to \mb{P}^1$ for the composition of the plane embedding with the projection map from $O$. 
    \item $q$ is a holomorphic quadratic differential on the normalization $A$ of $A_0$ with 
    \[
    \divisor(q)=11P+Q,
    \]
    where $P=[1:0:0], Q=[-1/5: \lambda: 0]$. Explicitly, we can write
    \[
q=G\left(\frac{dt}{F_y}\right)^2
  =-\frac1{\ell}\left(H\frac{dt}{F_y}\right)^2.
\]
    \item $\ell$ is the linear form $-\frac{4}{5}y+\lambda t +\mu$ and it has the property that, as an algebraic function of $t$, the six branches are given by 
    \[
    L^2_1(\mathbf{v}(t)), \cdots, L^2_6(\mathbf{v}(t))
    \]
    for an algebraic family $t\mapsto \mathbf{v}(t)$ of vectors in $\mb{C}^3$. Here the $L_i$'s are the linear forms defining hyperplanes perpendicular to the face axes of a dodecahedron, normalized as in \eqref{eqn: linear-forms-dodec}.
    \end{itemize}
\end{corollary}
\begin{remark}\label{rmk: deformed-chebyshev-quintics}
    We could have repeated the entire recipe with the one parameter family of quintic curves $G_b$ deforming the Chebyshev quintic $G_{4,5}$, given by 
    \[
    z\mapsto (C_4(z)+bz, C_5(z)).
    \]
    It is also straightforward to see that the extra term $bz$ is the only possible deformation, given our desired dodecahedral symmetry. Since, for our final argument, we only need existence of one sextic $A_0$ with the desiderate, and  adding the extra $bz$ term makes the computations more cumbersome, we have chosen not to include it. Once we incorporate the deformation parameter $b$, we obtain a three parameter family of sextics $A_0$, which will be the image of the eventual invariant subvariety $\mc N_{H3}$ in $\mscr M_{4}$.
\end{remark}
\begin{proof}
    \begin{comment}This corollary is essentially a summary of everything in this section, and the proofs are gotten by running the arguments in \autoref{section: geometric-consequences} in reverse. 
    As an example, we explain the construction of $q$. We blow up $\mb P^2$ at the six nodes $N^{\pm}_i$ to get the cubic surface $S$, with blowdown map $\beta: S\to \mb P^2$. Via the anti-canonical embedding of $S$ into $\mb{P}^3$, $A$ is canonically embedded, and cut out by a quadric $Q_1$. The strict transform of the line at $\infty$ of $\mb{P}^2$ (namely $\{W=0\}$ in the homogeneous plane coordinates $(T, Y, W)$) is a twisted cubic $C\subset S$. The strict transform of the Chebyshev quintic curve $G$ is  another twisted cubic $C'\subset S$. 
    
    Write $h$ for the divisor class on $S$ given by pulling back a line in $\mb P^2$, $E_i, i=1, \cdots, 6$ for the exceptional divisors of the blowdown map, and $\Pi$ for the hyperplane class of $S\subset \mb P^3$; note that $\Pi\sim 3\beta^*K_{\mb P^2}+\sum E_i=3h+\sum E_i$. Then 
    \[
    C\sim h, \quad C'\sim 5h+2\sum E_i,
    \]
    and hence $C+C'\sim 2\Pi$.  Therefore  $C\cup C'$ is the intersection of $S$ with a uniquely defined quadric $Q_2$. By adjunction, $\mscr O(\Pi)|_A=K_A$, and so the quadric  $Q_2$ defines a quadratic differential $q$ on $A$, which has divisor $11P+Q$ by construction.
\end{comment}
The only thing which remains is to explain how to recover the quadratic differential $q$ from the
plane sextic $A_0$, and this is done by running the arguments in \autoref{section: geometric-consequences} in reverse as follows. Blow up $\mb P^2$ at the six nodes of $A_0$,
and write $S$ for the resulting cubic surface. As in \autoref{section: geometric-consequences}, the strict transform $A$
of $A_0$ is canonically embedded in $\mb P^3$. Thus a quadric in $\mb P^3$ restricts to a quadratic differential on $A$.

Let $C$ and $C'$ be the strict transforms of the line at infinity and the Chebyshev quintic $G$, respectively. On $A$ they cut out the divisors $5P+Q$ and $6P$, respectively. We therefore want a quadric cutting out $C+C'$ on $S$.

To see that there is such a quadric, write $h$ for the pullback under $\beta$ of
the class of a line in $\mb P^2$, and $E_1,\ldots,E_6$ for the
exceptional curves. The hyperplane class of $S$ is $\Pi=-K_S=3h-\sum_i E_i$. The line at infinity misses the six nodes, while $G$ has multiplicity two at each of them. Hence
\[
  C+C' \sim h+\bigl(5h-2\sum_i E_i\bigr)=2\Pi.
\]
Since $S$ is a cubic hypersurface, restriction gives an isomorphism
\[
  H^0(\mb P^3,\mathcal O(2))
  \xrightarrow{\ \sim\ } H^0(S,\mathcal O_S(2\Pi)).
\]
Thus there is a unique quadric $Q_2$ cutting out $C+C'$ on $S$. Its equation restricts to a quadratic differential $q$ on $A$,
well defined up to scaling, with divisor $(5P+Q)+6P=11P+Q$. Moreover, we can find $q$ explicitly as follows. On the plane, the quadric $Q_2$ is given by the section $WG^h$ (where as before $G^h$ denotes the homogenized $G$) of $\mscr O(6)=K_{\mb P^2}(A)^{\otimes 2}$. On the chart $W=1$, this is $G$, and by adjunction we get $q=G\left(\frac{dt}{F_y}\right)^2$ up to a scalar, as claimed: indeed, on the chart $W=1$, $(dt\wedge dy)/F$ is a generator of $K_{\mb P^2}(A)$, and $\frac{dt}{F_y}$ is its image under the adjunction map $K_{\mb P^2}(A_0)\to K_{A_0}$.
    %It is straightforward to check that $G\left(\frac{dt}{F_y}\right)^2$ has the same divisor, and moreover that there is at most one, up to scaling,  quadratic differential with this divisor. Therefore this gives a formula for $q$, as required.
\end{proof}
\subsection{The double cover}\label{section: X}
We retain the setup and notation from the previous section. From \autoref{cor: summary-a_0}, we obtain a two parameter family of smooth genus four curves, and we denote a general member by $A$. It comes with a quadratic differential $q$ and distinct points $P, Q$ such that 
\[
\divisor(q)=11P+Q.
\]
%Furthermore, the complete linear system $\mscr{O}_A(5P+Q)$ gives a plane sextic $A_0\subset \mb P^2$ with six nodes.
Let $(X, \omega)$ be the square root cover of $(A, q)$. 
\begin{lemma}\label{lemma: x-monodromy}
    For generic choices of parameters $\lambda, \mu$, the monodromy of $X\to \mb{P}^1$ is $W(H_3)$.
\end{lemma}
\begin{proof}
    By \autoref{cor: summary-a_0}, $X$ is obtained from $A$ by adjoining $\sqrt{\ell}$. It is ramified only at $P, Q$. 
    The twelve branches of \(\sqrt{\ell}\) are therefore the signed orbit \(\{\pm L_i(v(t))\}_{i=1}^6\). Their monodromy group \(M\) lies in \(W(H_3)\), and its action on the six opposite pairs is all of \(A_5\) by \autoref{lemma: a5monodromy}.

Finally, $X\to A$ ramifies at both $P$ and $Q$, since the orders 11 and 1 of $q$ are odd. Thus a local monodromy $g_\infty$ has cycle type $(10,2)$ on $X$ and $(5,1)$ on $A$. Consequently $g_\infty^5$ is the non-identity element of
\[
\ker(W(H_3)\longrightarrow A_5)=\{I,-I\}.
\]
So $M$ contains the kernel and surjects onto the quotient, and therefore must be $W(H_3)$ itself. 
\end{proof}

\subsection{Multiplicity spaces}
Write $X, A$ as in \autoref{lemma: x-monodromy}, so we have a sequence of maps $X\xrightarrow[]{\varphi} A \xrightarrow[]{\pi} \mb P^1$. Write $f$ for their composition, which by by \autoref{lemma: x-monodromy} has $W(H_3)$ monodromy. Let $Z$ be the Galois closure of $f: X\to \mb P^1$, and  it therefore has a natural $W(H_3)$-action. Recall that $X=Z/H$ where $H$ is the stabilizer of a chosen face of the dodecahedron $\mscr D$.
\begin{lemma}\label{h3:multiplicitylemma}
    Let $V, V^{\sigma}$ be the two Galois conjugate $\mb{Q}(\sqrt 5)$-representations of dimension three of $W(H_3)$. Then $V$ has multiplicity four in $H^1(Z, \mb{Q}(\sqrt 5))$, and its complexification has multiplicity two in $H^0(\Omega^1_Z)$. The same is true of $V^{\sigma}$.
\end{lemma}
\begin{proof}
    For a Galois cover $Z$ of $\mb P^1$ and an irreducible $K$-representation $U$ of its Galois group, the multiplicity of $U$ in the cohomology of $Z$ is given by (see \autoref{f4:multiplicitylemma})
    \[
    m_U:=\Hom_G(U, H^1(Z, K)) -2\dim U+\sum_b \codim{U^{I_b}},
    \]
    where the sum is over branch points $b$, and $I_b$ denotes the inertia group above $b$. %see for example  \cite[Lemma 2.1]{Apisa}. 
    
    In our case, we take $G=W(H_3)$ and $U:=V$. The seven finite branch points have $I_b$ generated by a reflection, and at $\infty$ by the negative of an order five rotation; these have $U^{I_b}$ of dimensions $2$ and $0$ respectively. Therefore 
    \[
    m_U=-6+7\cdot 1+3=4,
    \]
    as claimed. The exact same argument applies for $V^{\sigma}$. Finally, since $V$ is isomorphic to its complex conjugate, the multiplicity of its complexifcation in $H^0(\Omega^1_Z)$ must be two, and the same holds for $V^{\sigma}$.
\end{proof}
\begin{proposition}\label{prop: w-span-differential-repn}
    The $W$-span of the pullback of $\omega$ to $Z$ is either $V$ or $V^{\sigma}$.
\end{proposition}
\begin{proof}
    The proof is very similar to that of Claim \autoref{claim: mult-one}, though we reproduce it here for the reader's convenience. 
    Write $\alpha$ for the  map $Z\to X$ for the, and  $T$ for the span of $\{g\cdot \alpha^*\omega|g\in W\}$. Let $\iota$ denote the element $-I\in W$. For any representation of $W$ and a $H$-invariant vector $v$, $\iota$ necessarily acts by $1$ or $-1$; we say that $v$ is even in the former case and odd in the latter.
    Note that by construction $\alpha^*\omega$ is an odd $H$-invariant vector. 
    Now  $T$ is naturally a quotient of $\mathrm{Ind}_H^W\mb{1}$, which in turn decomposes as (as $W$-representations):
    \[
    \mb{C}[W/H] \cong \mb 1\oplus V\oplus V^{\sigma} \oplus V_5,
    \]
    where $\mb 1$ denotes the trivial representation, $V, V^{\sigma}$ are the pair of Galois conjugate, three dimensional representations as above, and $V_5$ the unique five-dimensional irreducible representation. Note that the $H$-invariant vectors in $\mb 1$ and $V_5$ are even, whereas the  $H$-invariant vectors in $V, V^{\sigma}$ are odd.

    Now let $R_{\infty}$ be the reduced divisor of $Z$ above $\infty\in \mb{P}^1$. Then $\alpha^*\omega$ has divisor $12 R_{\infty}$, and the odd part of 
    \[
    H^0(Z, \Omega^1_Z(-12R_{\infty}))^H
    \]
    is one dimensional and spanned by $\alpha^*\omega$: indeed, any differential in this space descends to $X$ with vanishing order at least twelve at $P_X$ and at least two at $Q_X$ (recall that $P_X, Q_X$ are the preimages of $P,Q$ in $X$, respectively).  

    But the evenness of the invariants of $\mb 1$ and $V_5$ implies that $T$ is isomorphic to $V, V^{\sigma}$, or $V\oplus V^{\sigma}$. The latter is impossible by the multiplicity one property just discussed, so we conclude that $T$ is isomorphic to $V$ or $V^{\sigma}$.
\end{proof}

\subsection{Dimensions}
Now consider the Hurwitz space of Galois $W$-covers of $Z\to \mb{P}^1$ branched over eight points, such that the inertia at seven branch points are reflections, and the inertia at the eighth is the negative of an order five rotation of the dodecahedron $\mscr D$. The dimension of this Hurwitz space is evidently $8-3=5$. 

\autoref{lemma: x-monodromy} furnishes us with a two parameter family $\mf F$ of this Hurwitz space; let $\mf B$ be the component of the Hurwitz space containing this locus, and 
\[
\rho: \mf{Z}\to\mf B  
\]
for the universal curve. That is, each fiber $\mf{C}_b$ is a $W$-cover of $\mb P^1$.

For each point in $\mf F$, denote as usual by $X, A$ the quotients $Z/H, Z/H^{\pm}$: in other words, these curves $X, A$ are precisely the ones  constructed in \autoref{section: explicit-check-A} and \autoref{section: X}.
We retain the notation of these sections, so that the fiber above $\infty\in \mb{P}^1$ in $X$ is $10P_X+2Q_X$, and the inertia action is cyclic of order ten at $P_X$. Take a local coordinate $z$ of $Z$ at a point $P_Z$ above $P_X$, and write $\gamma$ for the local monodromy there. Then $\gamma^*z=\zeta z$ for a primitive tenth root of unity. Locally, the pullback $\alpha^*\omega$ has order of vanishing twelve  at $P_Z$, and therefore 
\[
\gamma^* (\alpha^*\omega)=\zeta^{13}(\alpha^*\omega)= \zeta^{3}(\alpha^*\omega).
\]
By \autoref{prop: w-span-differential-repn}, the $W$-span of $\alpha^*\omega$ is isomorphic to either $V$ or $V^{\sigma}$. Let us denote this by $V_*$: it is specified by the condition that the action of $\gamma$ on $V_*$ has an eigenvalue $\zeta^3$. Note that the eigenvalues of $\gamma$ acting on $V_*$ are then forced to be
\[
\zeta^3, \zeta^5, \zeta^7. 
\]
Indeed, the spectrum of the $\gamma$-action of $-I$ times an order five rotation on $V$ (and same for its Galois conjugate) is one of the sets
\[
\{\zeta, \zeta^5, \zeta^9\}, \{\zeta^3, \zeta^5, \zeta^7\}.
\]

\begin{definition}\label{defn: hom-bundle}
    Write $\mscr E:=\hom_W(V_*, \rho_*\Omega^1_{\mf{Z}/\mf{B}})$. By \autoref{h3:multiplicitylemma}, $\mscr E$ is a rank-two vector
bundle on $\mf B$.
\end{definition}
\begin{proposition}\label{prop: dim-at-least-4}
    The irreducible component of $\mscr{S}\cap \mf B$ containing $\mf F$ has  dimension  at least four. 
    %The projection map from this component to $\Omega_8(12,2)$ has zero dimensional fibers.
\end{proposition}
\begin{proof}
    Take the unique $H$-invariant vector $v$ in $V_*$. By  evaluating on $v$ we get a map
    \[
    \mathrm{Ev}: \mscr{E}^{\mathrm{tot}}\to (\rho_*\Omega^1_{\mf{Z}/\mf{B}})^{\mathrm{tot}},
    \]
    where the superscript $\mathrm{tot}$ means the total space of a vector bundle. We are looking for the locus of $\eta\in \mscr{E}$ such that $\mathrm{Ev}$ lies in $H^0(Z_b, \Omega_{Z_b}^1(-12R_{\infty}))$; here $b\in B$ is the image of $\eta$ in $\mf{B}$, and $Z_b$ denotes the fiber of $\mf{Z}$ at $b$. 

    Analytically locally at a point in $R_{\infty}$, with local parameter $z$,  we want the coefficients of $\mathrm{Ev}(\eta)$ at 
    \[
    dz, zdz, z^2dz, \cdots, z^{11}dz
    \]
    to vanish; note that we can also rephrase this algebraically in terms of jet bundles, but we have chosen to keep the discussion elementary. 

    But, by the discussion just before \autoref{defn: hom-bundle}, the $\gamma$-action on $V_*$ has eigenvalues of $\zeta^3, \zeta^5, \zeta^7$. Therefore  we write $\eta=\eta_3+\eta_5+\eta_7$ as its decomposition into $\gamma$-eigenvectors, the only non-zero coefficient of  $\mathrm{Ev}(\eta_i)$ is that of $z^{i-1}dz$, since this is the only $\zeta^i$-eigenvector among $dz, zdz, \cdots, z^{11}dz$. Imposing that these coefficients are zero gives three equations; note that imposing these conditions at one point of $R_{\infty}$ implies the same at all other points of  $R_{\infty}$. Therefore the dimension of $\mscr{S}$ is at least $\dim \mscr{E}-3=7-3=4$, as claimed.

    %The claim about the projection to $\Omega_8(12, 2)$ follows from the fact that $(X, \omega)$ determines all the other data that goes into the definition of $\mscr S$.
\end{proof}

\begin{corollary}\label{cor: finite-fibers}
    Consider the projection map from the component $\mscr C$, as in \autoref{prop: dim-at-least-4},  of $\mscr{S}\cap \mf B$ to $\Omega_8(12,2)$. There exists a dense open $\mscr{C}^{\circ}\subset \mscr C$ such that the restriction of this projection map has zero dimensional fibers.
\end{corollary}
\begin{proof}
 Fix $(X,\omega)$ in the image of a point in this component $\mscr C$ under the  projection map to $\Omega_8(12,2)$; write $\divisor(\omega)=12P_X+2Q_X$. Pick a lift of $(X, \omega)$ to $\mscr S$; this choice furnishes $X$  with a map  $f: X\to \mb{P}^1$, whose Galois closure we denote by $Z$, as well as a map $\varphi: X\to A$ which is a double cover ramified precisely at $P_X, Q_X$.

For any other lift of this point to $\mscr{S}$, we get a double covering map 
\[
\varphi': X\to A'
\]
also branched precisely at $P_X, Q_X$. Having fixed $X, P_X, Q_X$, there are only finitely many such $\varphi'$. Let $P', Q'\in A'$ be the images of $P_X, Q_X$ respectively. Then we can run the construction in \autoref{section: geometric-consequences}: we take the complete linear system $5P'+Q'$, giving us a plane embedding 
\[
A'\to A_0'\to \mb{P}^2. 
\]
Take $\mscr C^{\circ}\subset \mscr C$ to be the open consisting of points $(X_1, A_1, \pi_1, P_1, Q_1)$ for which $A_1'$  (the image of $A_1$ under the complete linear system $|5P_1+Q_1|$) has six nodes in generic position in the sense of \autoref{thm: cross-ratio-Eckardt}(2); this is non-empty by our construction using Chebyshev curves. Then by \autoref{thm: cross-ratio-Eckardt} the six nodes of $A_0'$ can be arranged in pairs whose lines are concurrent at $O'\in \mb P^2$. The  map $A_0'\to \mb P^1$ is then given by projection from $O'$; in other words, we have reconstructed the point of $\mscr{C}^{\circ}$, and therefore the fiber of the projection map $\mscr C^{\circ}\to \Omega_8(12, 2)$ has finite fibers, as required.
%This argument is essentially the same as \cite[Proof of Lemma 10.3]{Apisa}.
  %  Fix $(X,\omega)$ in the image of a point in this component under the  projection map to $\Omega_8(12,2)$. Then $X$ comes with a map  $f: X\to \mb{P}^1$, whose Galois closure we denote by $Z$. Note that the double cover $X\to A$ is uniquely determined by $\omega$; write the covering involution as $\iota: X\to X$. Suppose that $f': X\to \mb{P}^1$. The divisor $f^{-1}(\infty)$ is $10P_X+2Q_X$, and \[
   % \divisor(\omega)=12P_X+2Q_X.
   % \]
   % Therefore $f\omega$ is still holomorphic, and it follows that 
   % \[
   % \langle \omega, f\omega\rangle\subset H^0(X, \Omega^1_X)^{-}. 
   % \]
   % As before, the superscript $-$ denotes the odd part under the involution $\iota$; since the righthandside is two dimensional, 
\end{proof}

    \subsection{Proof of \autoref{thm:h3}}
      
    \begin{proof}
    For convience, write $K_5$ for $\mb{Q}(\sqrt 5)$.
    Write $M$ for the image of $\mscr{C}^{\circ}$ in $\Omega_8(12, 2)$; by \autoref{prop: dim-at-least-4},  \autoref{cor: finite-fibers}, $M$ has dimension at least four.
    
    For each $(X, \omega)\in M$, take any lift $(X, A, \pi)$ to $\mscr C^{\circ}$, where the latter is as given by \autoref{cor: finite-fibers}; there are only finitely many such choices by the same corollary.  Let $Z$ be the Galois closure of $X\to A\xrightarrow[]{\pi} \mb{P}^1$. 
    Write $\mb{S}_{V_*, Z}$ for the $V_*$-isotypic component in $H^1(Z, K_5)$. By \autoref{h3:multiplicitylemma}, this is a twelve dimensional $K_5$-vector space. Define  
    \[
    \mb{S}_{V_*}:= \mb{S}_{V_*, Z}^H,
    \]
    which is a four dimensional $K_5$-vector subspace of $H^1(X, K_5)$.  This vector space is a sub-$K_5$-Hodge structure and by \autoref{h3:multiplicitylemma} has Hodge numbers $(2,2)$. By \autoref{prop: w-span-differential-repn} it contains $\omega$.

    Write $\Sigma=\{P_X, Q_X\}$, the points of $X$ above $P, Q$, and $\iota$ for the covering involution of $X\to A$. Since $\iota$ fixes $P_X, Q_X$, $\mb{S}_{V_*}$ lifts canonically to the relative cohomology group $H^1(X, \Sigma, K_5)$.

    We can now apply \autoref{f4:MMW} to conclude that the closure of $\mscr C^{\circ}$ is invariant under $\GL$, thus proving the theorem.
    \end{proof}
\subsection{The geometric package: a double six}
We collect the geometry of all the pieces of this construction, since we find it quite beautiful, and also in the hopes that someone will find a clean construction!

Recall that a  double six on a cubic surface consists of lines $\ell_1, \cdots, \ell_6, \ell_1', \cdots, \ell_6'$ such that 
\[
\ell_i\cap \ell_j = \ell_i'\cap \ell_j' =\varnothing, \quad \ell_i\cap \ell_j \neq  \varnothing \quad \text{if} \ i\neq j.
\]
A double six gives two blow down maps $\beta, \beta': S\to \mb P^2$ given by contracting each tuple of six lines; let $p_1, \cdots, p_6$ be  the points $\beta(\ell_1), \cdots, \beta(\ell_6)$. Then the birational map 
\[
\beta' \circ \beta^{-1}: \mb P^2 \to \mb P^2
\]
is given by the linear system of quintic curves with double points at the $p_i$'s: See \cite[\S 0]{DolgachevKapranov} for more details on double sixes and these quintic curves. In our situation these quintics are precisely the Chebyshev quintic and its deformations. 
\subsection*{The $H_3$-package}
\begin{enumerate}
    \item  a smooth cubic surface $S\subset \mb P^3$, with an Eckardt point $o$,
    \item a quadric $Q_1\subset \mb P^3$, so that 
    \[
    A := S\cap Q_1\hookrightarrow \mb P^3
    \]
    is a canonically embedded genus four curve,
    \item points $P, Q\in A$, another quadric $Q_2$, and  twisted cubics $C, C'$ such that $S\cap Q_2=C\cup C'$, and 
    \[
    A\cap C=5P+Q, \quad A\cap C'=6P,
    \]
    \item  a double six $\ell_1, \cdots \ell_6$, $\ell_1', \cdots, \ell_6'$, along with the corresponding blow-down maps $\beta, \beta': S\to \mb P^2$, such that $L_{\infty}:= \beta(C)$, $L_{\infty}':=\beta'(C')$ are lines in the two $\mb P^2$'s. Write $A_0$ for $\beta(A)\subset \mb P^2$. Then by construction, 
    \[
    A_0\cap L_{\infty}=5P+Q, \quad A_0\cap L_{\infty}'=6P.
    \]
    Note that (by the previous paragraph) $\beta(C')$ is a quintic plane curves: it is a member of   the one-parameter family  $G_b$ of the deformed Chebyshev quintic $G_{4,5}$: see \autoref{rmk: deformed-chebyshev-quintics} for details.
    \item The projection map $A_0\to \mb P^1$ from $o$ is an $A_5$-cover.
\end{enumerate}

\section{Non-abelian Hodge theory}
\subsection{Recollections in the $\SL$-case}\label{section: recollection-sl2-higgs-bundles}
Let $(\Sigma, D)$ be a pair consisting of a compact Riemann surface $\Sigma$ and an effective reduced divisor $D=P_1+ \cdots+ P_n \subset \Sigma$. Fix peripheral loops $\gamma_i$ on $\Sigma$ around each $P_i$.

\begin{definition}\label{defn: moduli-spaces}
    Fix conjugacy classes $\mc C_i\subset \SL(\mb C)$. For each eigenvalue $\lambda$ of $C_i$, write
\[
\lambda=\exp(-2\pi i\alpha+4\pi b),
\qquad 0\leq\alpha<1,\quad b\in\mathbb R.
\]
\begin{enumerate}
        \item The relative character variety is 
        \[
  \mscr M_B(\Sigma,D)
  :=
  \bigl\{
    \rho:\pi_1(\Sigma\setminus D)\to\SL(\mathbb C)
    \,\big|\,
    \rho(\gamma_i)\in\overline{\mc C_i}
    \text{ for all }i
  \bigr\}\mathbin{/\mkern-6mu/}\SL(\mathbb C),
\]
where $\overline{\mc C_i}$ denotes the Zariski closure of $\mc C_i$, and $\mathbin{/\mkern-6mu/}$ denotes GIT-quotient.
       
        \item The Dolbeault moduli space $\mscr{M}_{\Dol}(\Sigma, D)$ is the moduli space of    polystable rank-two parabolic Higgs bundles $(E_*,\theta)$  on $(\Sigma,D)$ with trivial parabolic determinant and trace-free logarithmic Higgs field 
\[
\theta\colon E\longrightarrow E\otimes K_{\Sigma}(D)
\]
such that 
\begin{itemize}
    \item the Higgs field $\theta$ preserves the parabolic filtrations. %At $P_i$, each size $m$ Jordan block of $C_i$ with eigenvalue $\lambda$ prescribes a size $m$ Jordan block of $\mathrm{Res}_{P_i}\theta$ with eigenvalue $ib$ on the graded piece of parabolic weight $\alpha$.
    \item At each $P_i$, the
Jordan block sizes on the residue acting on the
associated graded of the parabolic filtration may be those of any element of
$\overline{\mc C_i}$, eigenvalue by eigenvalue. 
\end{itemize}

         \item Let $U=\Sigma\setminus D$. The \emph{de Rham moduli space}
$\mscr M_{\dR}(\Sigma,D)$ is the coarse moduli space of rank-two
holomorphic vector bundles $V$ on $\Sigma$ equipped with a logarithmic
connection
\[
  \nabla:V\longrightarrow V\otimes K_{\Sigma}(D)
\]
and a horizontal trivialization of $\det(V|_U)$ such that $(V, \nabla)|_U$ is semisimple, and  at each $P_i$,
writing $R_i=\operatorname{Res}_{P_i}(\nabla)$, we have 
\[
  0\leq\operatorname{Re}(\mu)<1
  \quad\text{for every eigenvalue $\mu$ of $R_i$},
  \qquad
  \exp(-2\pi i R_i)\in\overline{\mc C_i}.
\]
%The first condition selects the Deligne canonical extension. For
%this extension, $\exp(-2\pi i R_i)$ is conjugate to the local
%monodromy around a positively oriented loop about $P_i$
%\cite[Chap.~II, \S5]{Deligne-riemann-hilbert}.

In the notation above, a monodromy eigenvalue
$\lambda=\exp(-2\pi i\alpha+4\pi b)$ corresponds to the residue
eigenvalue $\alpha+2ib$. In particular, when $\mc C_i$ is the
nonidentity unipotent class, the local condition is simply
$R_i^2=0$, with $R_i=0$ allowed.
    \end{enumerate}
\end{definition}

\begin{theorem}[Tame non-abelian Hodge and Riemann--Hilbert correspondences]\label{thm: nah}
Fix  local data at the punctures $P_i$ as in \autoref{defn: moduli-spaces}. There are natural bijections
\[
  \mscr M_{\mathrm{Dol}}(\Sigma,D)
  \xrightarrow{\ \mathrm{CS}_{\Sigma, D}\ }
  \mscr M_{\mathrm B}(\Sigma,D)
  \xleftarrow{\ \mathrm{RH}\ }
  \mscr M_{\mathrm{dR}}(\Sigma,D).
\]
The first map sends a polystable parabolic Higgs bundle to the
monodromy of the flat connection determined by its tame harmonic
metric. The second sends a regular-singular flat connection to its
monodromy representation. On the smooth irreducible loci, the first
map is a real-analytic diffeomorphism and the second is a
biholomorphism. The natural $\mb C^{\times}$-action on $\mscr M_{\Dol}(\Sigma, D)$, given by scaling the Higgs field, has precisely the $\mb C$-PVHS locus on $(\Sigma, D)$ as its fixed points.
\end{theorem}
\begin{remark}\label{rmk: 1/2-unip}
    When the context is clear, we sometimes write simply $\on{CS}$ for $\on{CS}_{\Sigma, D}$
\end{remark}
\begin{proof}
    The first arrow is the \emph{Corlette--Simpson} correspondence, sometimes also referred to as the \emph{non-abelian Hodge correspondence}: see \cite[Main Theorem, \S 6]{simpson-tame}, and see also the table on p. 720 of loc.cit. for the matching of local parameters at the punctures $P_i$. The second arrow is the Riemann-Hilbert correspondence: see \cite[Proposition 5.4 and Théorème 5.9]{Deligne-riemann-hilbert}.
\end{proof}

\begin{remark}\label{rmk: 1/2-unipotent}[$1/2$-unipotent conjugacy classes]
    The matching of parameters given in \autoref{defn: moduli-spaces} may look rather confusing on first sight. In the following we will only work with the special case where the $\mc C_i$'s are all non-central  conjugacy classes with traces $-2$, i.e. a quasi-unipotent conjugacy class. We sometimes refer to these as $1/2$-unipotent conjugacy classes. In this case 
\begin{itemize}
    \item Write $\mathcal O_i\subset\mathfrak{sl}_2(\mathbb C)$ for  the nonzero nilpotent orbit. 
    Then  $\mscr{M}_{\Dol}(\Sigma, D)$ is the moduli of polystable rank two parabolic Higgs bundles, with all parabolic weights $1/2$, trace zero Higgs field and trivialized determinant such that 
    \[
    \operatorname{Res}_{P_i}(\theta)\in\mathcal O_i \qquad \text{for each} i.
    \]
    \item 
    $\mscr M_{\mathrm{dR}}(\Sigma, D)$ is the moduli space of rank-two
bundles w $V$ on $\Sigma$ with logarithmic connection 
\[
  \nabla:V\longrightarrow V\otimes K_\Sigma(D),
  %\qquad \operatorname{Res}_{P_i}(\nabla)\in\mathcal O_i
  %\quad\text{for each }i,
\]
with trivialized determinant and which is moreover semisimple, and such that for the Deligne canonical extension (i.e. the one with residue
      eigenvalues in $[0,1)$) one has
      \[       
      \on{Res}_{P_i}\nabla=\tfrac12 I+N_i,
          \qquad N_i^2=0.
      \]

\end{itemize}
\end{remark}
%With these unipotent conjugacy classes specified, we will drip

\subsection*
Fix $(\Sigma, D)$ as in the previous section, and write $x\in \mscr M_{g,n}$ for the corresponding point.   For convenience we write simply $\mscr{M}_B, \mscr M_{\Dol}, \mscr M_{\dR}$ for the Betti,  Dolbeault, and de Rham moduli spaces.
Write $Q_x$ for $H^0(\Sigma, (\Omega^1)^{\otimes 2}(P))$, the space of quadratic differentials with at worst simple poles at the $P_i$'s. 

Let $p:\operatorname{Tot}(K_\Sigma(D))\to\Sigma$ be the projection,
and let $\eta$ be the tautological section of $p^*K_\Sigma(D)$.
For each $q\in Q_x$, the \emph{spectral curve} of $q$ is the double
cover
\[
  \phi_q:X_q\longrightarrow\Sigma,\qquad
  X_q=\bigl\{\eta^2=p^*q\bigr\}
       \subset\operatorname{Tot}(K_\Sigma(D)),
\]
where we use the natural inclusion
$K_\Sigma^{\otimes 2}(D)\hookrightarrow K_\Sigma(D)^{\otimes 2}$.

The \emph{regular locus} $Q_x^{\mathrm{reg}}\subset Q_x$ is the open
subset for which $X_q$ is smooth. Equivalently, as a meromorphic
quadratic differential, $q$ has only simple zeros and has a simple
pole at every $P_i$. For such $q$, the cover $\phi_q$ is branched
precisely at the zeros and poles of $q$. In particular, $X_q$ is
the square root cover of $(\Sigma,q)$ that we have been considering in the context of abelian differentials and quadratic differentials in the previous parts of this paper.

\begin{theorem}\label{thm: hitchin-summary}
    There is a holomorphic symplectic form $\Omega$  on $\mscr{M}_{\Dol}$,  and a map, known as the Hitchin fibration, 
    \[
    \mathrm{Hitch}: \mscr M_{\Dol} \longrightarrow Q_x
    \]
    such that 
    \begin{itemize}
        \item $Q_x$ has dimension $\frac 12 \dim \mscr M_{\Dol}$, 
        \item $\mathrm{Hitch}$ is surjective and for each $q\in Q_x^{\mathrm{reg}}$,
        \[
  \Hitch^{-1}(q)
  \simeq
  \bigl\{L\in\operatorname{Pic}(X_q):
    \operatorname{Nm}_{\phi_q}(L)\simeq K_\Sigma(D)\bigr\}.
\]
Thus $\mathrm{Hitch}^{-1}(q)$ is a torsor, under tensor product,
for the Prym variety
\[
  \mathrm{Prym}(X_q/\Sigma)
  =\ker\!\left(\operatorname{Nm}_{\phi_q}:
      \operatorname{Jac}(X_q)\longrightarrow
      \operatorname{Jac}(\Sigma)\right).
\]

        %the  generic fiber of $\mathrm{Hitch}$ is a   torsor for an abelian scheme. 
        \item  over $Q_x^{\mathrm{reg}}$, the fibers of $\Hitch$ are lagrangian for $\Omega$.
    \end{itemize}
   Moreover, on the locus $Q_x^{\reg}$, $\Omega$ can be defined in the following concrete way. On $\mscr M_{\Dol}$ there is a natural 1-form $\omega$ known as the Liouville form; see \cite[\S 2.2]{BiswasMukherjee}\footnote{where this 1-form is denoted by $\Omega$--we apologize for any confusion!}.   Suppose $q\in Q_x^{\reg}$. Then the map $T_qQ_x\to H^1(\mathrm{Prym}(X_q/\Sigma))$ given by  
   \[
   v \mapsto \nabla_{\mathrm{GM}}(\omega)
   \]
   has image in $H^{1, 0}(\mathrm{Prym}(X_q/\Sigma))$, and hence induces a pairing between $T_qQ_x$ and tangent spaces of $\Hitch^{-1}(q)$. Since the latter is lagrangian, this in fact defines a pairing on the tangent spaces of $\mscr M_{\Dol}$, over $Q_x^{\reg}$.
\end{theorem}
\begin{remark}\label{rmk: seiberg-witten-differential}
    This structure is referred to as an \emph{integrable system}, and the fibers of $\Hitch$ are called \emph{Hitchin fibers}. The 1-form $\omega$ is referred to as the Seiberg--Witten differential in the physics literature: there is a more general notion of an \emph{abstract} Seiberg--Witten differential capturing the behavior with respect to $\nabla_{\mathrm{GM}}$ as above. 
\end{remark}
\begin{proof}
    This is standard and so we only give brief accounts. For the construction of the holomorphic symplectic form in this parabolic setting, see  \cite[\S 2.2]{BiswasMukherjee}. For the description of $\Omega$ using the Liouville 1-form $\omega$, see \cite[Propositions 2.0.2 and 3.6.1]{Beck2020}.
\end{proof}
We can pick a natural section of the Hitchin fibration, making $\Hitch$ generically an abelian scheme over $Q_x$ as follows. We describe this only in our case of interest, i.e. in the setting of \autoref{rmk: 1/2-unipotent}. Fix a \emph{theta characteristic}, i.e. a square root $\mscr L$ of the canonical bundle. We then take the map $\sigma_{\mscr L}: Q_x\to \mscr M_{\Dol}$ given by 
        \[
        q_x\mapsto (\mscr L\oplus \mscr L^{-1}, \theta)
        \]
        where the bundle $\mscr L\oplus \mscr L^{-1}$ has parabolic  weights $1/2, 1/2$ at each $P_i$, and  
        \[
        \theta =\begin{pmatrix}
            0 & q_x \\
            \id & 0
        \end{pmatrix}.
        \]
        Here the lower-left entry is the unit section of
$\mathscr L^{-2}(-D)\otimes K_\Sigma(D)\simeq\mathcal O_\Sigma$.
In particular, the Higgs field has nonzero nilpotent residue at every
puncture, including when $q=0$. The map $\sigma_{\mscr L}$ is called the \emph{Hitchin section}; note that its image is evidently invariant under the $\mb C^{\times}$-action on the Hitchin moduli space.
\begin{definition}
    Assume the conjugacy classes $\mc C_i$ are non-trivial unipotent. We write $\mathrm{Fr}\subset \mscr M(\Sigma, D)$ for the subspace corresponding to discrete faithful $\SL(\mb R)$ representations. We refer to it as the Fricke space. 
\end{definition}
%In fact, $\Fr$ has a natural complex structure compatible with that of $\mscr M_B(\Sigma, D)$.

    Assume the conjugacy classes $C_i$ are non-trivial $1/2$-unipotent. Let $\mscr M_{g,n}^{\spin}$ be the cover of $\mscr M_{g,n}$ where we fix a choice of theta characteristic, and $\mscr T_{g,n}^{\spin}$ the fiber product with $\mscr{T}_{g,n}$. The marking gives a natural identification
\[
    T_{g,n}^{\mathrm{spin}}
    \simeq T_{g,n}\times\operatorname{Spin}(\Sigma_g),
\]
where $\operatorname{Spin}(\Sigma_g)$ denotes the size $2^{2g}$ set of topological spin structures on the smooth manifold underlying $\Sigma$. 
For each $(y,s)\in T_{g,n}\times\operatorname{Spin}(\Sigma_g)$, the spin structure $s$ determines a lift
$\rho_{y,s}$ of the uniformizing representation, which is $\PSL(\mb R)$-valued, of $y$ to
$\mathrm{SL}_2(\mathbb R)$, with peripheral trace $-2$ at every
puncture. We thus obtain a real-analytic map
\[
    \mathrm{unif}^{\mathrm{spin}}\colon
    T_{g,n}^{\mathrm{spin}}\longrightarrow\mathcal M_{\mathrm B},
    \qquad (y,s)\longmapsto[\rho_{y,s}].
\] 
We refer to the image of this map the Fricke space and denote it by $\Fr$: it has $2^{2g}$ components and consists of discrete faithful representations valued in $\SL$. %There is a complex analytic  isomorphism 
    %\[
   %\univ:  \mscr T_{g,n}^{\spin}\longrightarrow \mathrm{Fr}
   % \]
    %sending a marked surface to its uniformizing representation. 
    %Under the Corlette--Simpson  correspondence $\mathrm{CS}$, $\Fr$ corresponds to the union of the Hitchin sections $\sigma(Q_x)$ as we range over the choices of square roots $\mscr L$ of the canonical bundle.
    \begin{theorem}\label{thm: hitchin-section-unif}[Hitchin sections and uniformization]
Fix $x=(\Sigma,D)\in T_{g,n}$. For $y\in T_{g,n}$, 
let $f_{x,y}\colon x\to y$ be the unique finite-energy harmonic
diffeomorphism in the marking class, with both surfaces equipped
with their complete hyperbolic metrics, which we denote by $g_x, g_y$ respectively.
then the map
\[
h_x: T_{g,n}^{\spin}\xrightarrow{\unif^{\spin}} \Fr \xrightarrow[]{\on{CS}_x^{-1}}
       Q_x=H^0\!\left(\Sigma,K_\Sigma^{\otimes 2}(D)\right)
\]
is a real-analytic diffeomorphism on each component of the source. Up to a fixed nonzero scalar depending on  normalization, $h_x(y)$ is the $(2,0)$-part of $f_{x,y}^*g_y$; the latter is called the Hopf differential of the harmonic map $f_{x,y}$. 

 Moreover, $h_x(x)=0$, and for $(y,s)\in \mscr T_{g,n}^{\spin}$, 
\[
    \mathrm{CS}_x^{-1}\bigl(\unif^{\spin}(y,s)\bigr)
       =\sigma_{x, \mscr{L}}\bigl(h_x(y)\bigr),
\]
for some $\mscr L$. %and
%\[
%\mathrm{CS}^{-1}_x(\univ^{\spin}(\mscr T_{g,n}^{\spin})) = \bigcup_{\mscr L} \sigma_{\mscr L}(Q_x)\subset \mscr M_{\Dol}.
%\]
In particular, the image of $\unif^{\spin}(\mscr T_{g,n}^{\spin})$ under the Corlette-Simpson correspondence is  the union  of the Hitchin sections over all theta characteristics.
\end{theorem}
\begin{figure}[htbp]
  \centering
  \includegraphics[width=\linewidth]{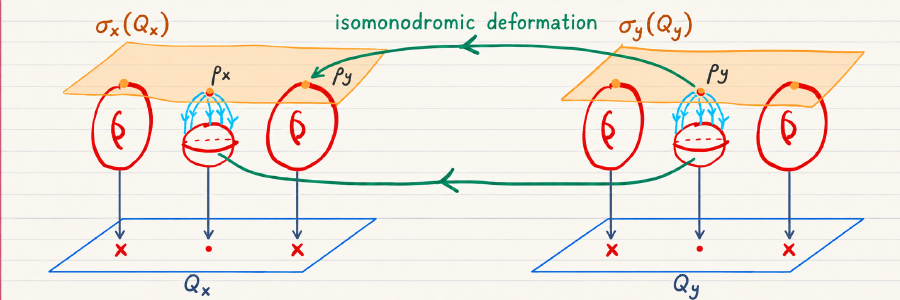}
  \caption{The $\SL$-Hitchin fibrations  for $x, y\in \mscr M_{g,n}$, with their
    Hitchin sections shaded in orange. $\rho_x, \rho_y$ denote the (Higgs bundle corresponding to the) uniformizing representations at $x, y$, respectively.}
  \label{fig:iso-def-hitchin}
\end{figure}
\subsection{Variations}\label{section: variations}
We briefly discuss the structure of the three moduli spaces as we vary the curve $(\Sigma, D)$. 
We first discuss the Betti setting, which is the most elementary. Suppose $(\Sigma, P)$ corresponds to the point $x\in \mscr{M}_{g,n}$. Then since we have a canonical isomorphism $\pi_1(\mscr M_{g,n}, x)$ with the group of outer automorphisms of $\pi_1(\Sigma\setminus P)$, we get an action 
\[
\pi_1(\mscr M_{g,n}) \acts \mscr{M}_{B}(\Sigma, P; \mc C_i),
\]
where each element $\gamma \in \pi_1(\mscr M_{g,n})$ acts by an algebraic automorphism.
 In turn,  we also get an action of $\pi_1(S, x)$ for any subspace $S$ of  $\mscr{M}_{g,n}$ passing through $x$. 
 \begin{remark}
     The $\pi_1(\mscr M_{g,n})$-action permutes the components of $\Fr$, and the finite index subgroup $\pi_1(\mscr M_{g,n}^{\spin})$ acts on each component of $\Fr$.
 \end{remark}

Now we come to the Dolbeault and de Rham settings. Write $\Sigma^{\mathrm{univ}}\to \mscr M_{g,n}$ for the universal curve. As in \autoref{defn: moduli-spaces}, we can define the relative moduli spaces of Higgs bundles and vector bundles with connections. We denote these by $\mscr{M}_{\Dol}(\Sigma^{\mathrm{univ}}/ \mscr M_{g,n})$, $\mscr{M}_{\dR}(\Sigma^{\mathrm{univ}}/ \mscr M_{g,n})$, and keep the choice of local conjugacy classes implicit. 
\begin{theorem}\label{thm: iso-foliation-lifting}
    Write $\pi_{\dR}: \mscr{M}_{\dR}(\Sigma^{\mathrm{univ}}/ \mscr M_{g,n}) \to \mscr M_{g,n}$. 
    \begin{enumerate}
        \item There is a sub-bundle $\mscr F_{iso}\subset T_{\mscr M_{\dR}(\Sigma^{\mathrm{univ}})}$ which is closed under the Lie bracket and such that the induced map 
        \[
        \mscr F_{iso} \to \pi_{\dR}^*T_{\mscr M_{g,n}}
        \]
        is an isomorphism. 
        \item The foliation gives a map
        \[
        \pi^*T_{\mscr M_{g,n}}\to T_{\mscr M_{\dR}(\Sigma^{\univ})}.
        \]
        This map has a natural extension to the moduli of $\lambda$-connections. At $\lambda=0$, we obtain a map
        \[
        \Theta_{\mathrm{KS}}: \pi^*T_{\mscr M_{g,n}} \to T_{\mscr M_{\Dol}(\Sigma^{univ})/\mscr M_{g,n}}.
        \]
        For $x=(\Sigma, D) \in \mscr M_{g,n}$, $(\mscr E, \theta) \in \mscr M_{\Dol, x}$, $v\in T_{x}\mscr M_{g,n}\simeq H^1(T_{\Sigma}(-D))$, 
        \[
        \Theta_{\mathrm{KS}}(v) = \mathrm{Ham}(f_v),
        \]
        where we view $v\in Q_x^*$ via Serre duality, and  $f_v: \mscr M_{\Dol, x}\xrightarrow[]{\Hitch} Q_x\to \mb C$ is the induced algebraic function, and $\mathrm{Ham}(f_v)$  denotes the Hamiltonian vector field of $f_v$ with respect to $\Omega$. 
    \end{enumerate}
\end{theorem}
\begin{remark}
    For a smooth complex algebraic variety, a sub-bundle of the tangent bundle which is closed  under the Lie bracket is also called a \emph{foliation}, and $\mscr F_{iso}$ is sometimes called the \emph{isomonodromic foliation}. This name comes from the propert that the leaves of this foliation consists of local systems on different curves $(\Sigma, D)\in \mscr M_{g,n}$ having \emph{the same monodromy representation.} 
\end{remark}

\begin{center}
\renewcommand{\arraystretch}{1.3}
\begin{tabular}{|c|c|c|}
  \hline
  $\mathcal{M}_{\mathrm{B}}$ &
  $\mscr{M}_{\dR}(\Sigma^{\mathrm{univ}}/ \mscr M_{g,n})$ &
  $\mscr{M}_{\Dol}(\Sigma^{\mathrm{univ}}/ \mscr M_{g,n})$ \\
  \hline
  \shortstack{mapping class group\\action} &
  \shortstack{isomonodromic\\foliation} &
  \shortstack{non-abelian Kodaira--Spencer map /\\
              lifting of tangent vectors} \\
  \hline
\end{tabular}
\end{center}

\subsection{The sub-integrable systems over the flex and Desboves loci}
We now specialize to $(\Sigma, D)$ being either a curve $(A, P)$ in the flex locus $F=F_{\mathrm{MMW}}\subset \mscr M_{1,3}$ or the Desboves locus $\Des\subset\mscr M_{3,4}$. For each such $(A, P)$, we have the space of quadratic differentials $W_{A,P}$, namely the fibers of the invariant subvarieties at $(A, P)$ (union zero), as well as the square root cover
\[
\phi_q: X_q\to A
\]
for each non-zero $q\in W_{A, P}$.

Fix a pointed curve $(A,P)$ on the flex locus $F\subset\mscr M_{1,3}$
or the Desboves locus $\Des\subset\mscr M_{3,4}$. If several branches
pass through $(A,P)$, fix one of them. Write
\[
  W=W_{A,P}\subset Q_x=H^0(A,K_A^{\otimes 2}(P))
\]
for the associated two-dimensional space of quadratic differentials.
Let $W^{\mathrm{reg}}$ be the open subset of differentials with simple
zeros as well as  a simple pole at each point of $D$.

We use the convention $\mathrm{Hitch}(E,\theta)=-\det(\theta)$.
For $q\in W^{\mathrm{reg}}$, the spectral curve is the square root
cover $\phi_q:X_q\to A$. Indeed, its equation in the total space
of $K_A(P)$ is $\eta^2=q$, where we view $q$ as a section of
$K_A^{\otimes 2}(2P)$. The cover is branched at the zeros and poles
of $q$. Write $\omega_q$ for the holomorphic one-form on $X_q$
satisfying $\omega_q^2=\phi_q^*q$.

By \autoref{thm: hitchin-summary}, the Hitchin fiber $\Hitch^{-1}(q)$ is precisely $\operatorname{Nm}_{\phi_q}^{-1}(K_A(P))$, and  it is a torsor for the Prym 
\[
  \operatorname{Prym}(X_q/A)
  =\ker\!\left(\operatorname{Nm}_{\phi_q}:
       \Jac(X_q)\longrightarrow\Jac(A)\right),
\]
On the flex locus, this Prym variety has dimension three, while on the Desboves locus it has dimension ten.
%Under the spectral correspondence (see for example \cite[Proposition~3.6 and Remark~3.8]{BNR}), a line bundle $L$ on $X_q$
%gives the Higgs bundle $E=(\phi_q)_*L$, with Higgs field induced
%by multiplication by $\eta$. Since
%$(\phi_q)_*\mathcal O_{X_q}=\mathcal O_A\oplus K_A(P)^{-1}$,
%the determinant formula gives
%\[
%  \det E=\operatorname{Nm}_{\phi_q}(L)\otimes K_A(P)^{-1}.
%\]
%Thus the $\SL$ Hitchin fiber is the norm fiber
%$\operatorname{Nm}_{\phi_q}^{-1}(K_A(P))$. Tensor product makes
%it a torsor for the Prym variety
%\[
%  \operatorname{Prym}(X_q/A)
%  =\ker\!\left(\operatorname{Nm}_{\phi_q}:
%       \Jac(X_q)\longrightarrow\Jac(A)\right),
%\]
%where the kernel is connected because $\phi_q$ is ramified.
%The Prym has dimension $3$ on the flex locus and $10$ on the
%Desboves locus.

\subsection*{The abelian surface in the Prym.}
On the Desboves locus, take $B_{X_q}$ to be the abelian surface
of \autoref{f4:projector}. Explicitly, in the notation of
\eqref{f4:BX},
\[
  B_{X_q}
  =\operatorname{im}\bigl((1-\iota)(2+d):\Jac(X_q)\to\Jac(X_q)\bigr)
  \subset\operatorname{Prym}(X_q/A).
\]
On the flex locus, the gothic construction gives a second map
$r_q:X_q\to E_q$ of degree three to an elliptic curve
\cite[Theorem~4.1]{MMW}. Here we set
\[
  B_{X_q}
  =\bigl(\ker\operatorname{Nm}_{\phi_q}
          \cap\ker\operatorname{Nm}_{r_q}\bigr)^0.
\]
This is the abelian surface dual to the quotient
$C(X_q\mid A,E_q)$ of \cite[eq.~(1.2)]{MMW}. In both cases the
surfaces $B_{X_q}$ form an abelian subscheme of the relative Prym
over $W^{\mathrm{reg}}$.

Now choose a theta characteristic $\mscr L$ on $A$ and define a section $\sigma$ of $\Hitch$ as in the discussion after \autoref{thm: hitchin-summary}. %To specify an origin
%in the Hitchin fiber, let $R_{P,q}$ be the reduced divisor of
%ramification points above $P$ and put
%\[
%  L_q^0=\phi_q^*\mscr L\otimes\mathcal O_{X_q}(R_{P,q}).
%\]
%Its norm is $K_A(P)$. Write $\sigma(q)$ for the corresponding point
%of the Hitchin fiber. 
We then define
\begin{definition}
    \[
  \mathcal H_{\Dol, A,P}^{\mathrm{reg}}
   =\bigcup_{q\in W^{\mathrm{reg}}}
      \bigl(\sigma(q)+B_{X_q}\bigr)
   \subset \mscr M_{\Dol}(A,P),
  \qquad
  \mathcal H_{\Dol, A,P}
   =\overline{\mathcal H_{A,P}^{\mathrm{reg}}}^{\,\mathrm{red}}.
\]
We have written the definition  pointwise over $W^{\mathrm{reg}}$, but it is clear that this works in families and therefore $\mc H_{\Dol, A,P}^{\mathrm{reg}}$ and $\mc H_{\Dol, A,P}^{\mathrm{}}$ are algebraic subvarieties of $\mscr M_{\Dol}$.

When we write $x\in S$ for the point curve $(A,P)$, we will abbreviate $\mc H_{\Dol, A, P}$ by $\mc H_{\Dol, x}$, or, when the point $x$ is clear from context, we will just write simply  $\mc H_{\Dol}$.
\end{definition}

%In spectr\mathrm{reg}al coordinates the fiber over $q$ consists precisely of
%the line bundles $L$ such that $L\otimes(L_q^0)^{-1}\in B_{X_q}$.
\begin{remark}
    Note that, by construction, $\mc H_{\Dol, A,P}$ lives over $W$ and contains  the Hitchin section $\sigma(W)$.
\end{remark}
\begin{proposition}\label{prop: sub-integrable-system}
The restriction of the Hitchin map
\[
  \mathrm{Hitch}:\mathcal H_{\Dol, A,P}^{\mathrm{reg}}
       \longrightarrow W^{\mathrm{reg}}
\]
is a  sub-integrable system of dimension four: precisely, the restriction of the holomorphic symplectic form $\Omega$ to $\mc H_{\Dol}^{\mathrm{reg}}$ is non-degenerate, and the fibers of the Hitchin map restricted to $\mc H_{\Dol}^{\reg}$ are Lagrangian abelian surfaces. Moreover, $\mc H_{\Dol, A, P}$ is stable under the $\mb C^{\times}$-action on $\mscr M_{\Dol}(A, P)$.
%Its fibers are Lagrangian abelian surfaces for the restriction of the Hitchin symplectic form.
\end{proposition}

\begin{proof}
Let $S_q\subset H^1(X_q,\Q)^-$ be the polarized summand corresponding
to $B_{X_q}$. On the Desboves locus this is the image of the flat
projector $e$ of \autoref{f4:projector}, and
\autoref{f4:omegasupport} gives $e\omega_q=\omega_q$. On the flex
locus, the summand is likewise flat and contains $[\omega_q]$ by
\cite[Theorem~5.2]{MMW}.

For $v \in T_qW^{\mathrm{reg}}=W$, we have the Gauss--Manin derivative $\nabla_{v}([\omega_q])$
of $[\omega_q]$ with respect to the tangent vector $v$. This de Rham cohomology class is in fact represented by a holomorphic $1$-form:
\begin{equation}\label{eqn: gauss-manin-derivative}
  \nabla_{\dot q}(\omega_q)=\bigg [\frac{\phi_q^*\dot q}{2\omega_q}\bigg ];
\end{equation}
see \cite[Lemma 3.1]{Miyachi2017}. Note that Miyachi is differentiating with respect to a tangent vector $v\in TQ_{g,m}$ (in his notation), i.e. varying both the quadratic differential and the underlying Riemann surface, whereas we are keeping the Riemann surface fixed. Therefore the terms involving $\widetilde{X}_i$ (which records the deformation of underlying curve) all disappear in his formula (3.8), and hence we obtain \eqref{eqn: gauss-manin-derivative}.
Finally, note that the  differential in \eqref{eqn: gauss-manin-derivative} is holomorphic also at the ramification points.

Now as $q\in W^{\reg}$ varies, the subspaces $S_q\subset H^1(X_q, \mb Q)$ form a sub-$\mb Q$-VHS, and hence   $\nabla_{v}(\omega_q)\in S_q^{1,0}$. This gives a map $W\to S_q^{1,0}$ sending 
\[
  v \mapsto \nabla_{v}(\omega_q),
\]
and examining \eqref{eqn: gauss-manin-derivative} (or simply by the description of $\Omega$ in \autoref{thm: hitchin-summary}) we see that it is injective. Since both $W$ and $S_q^{1,0}$ are of dimension two, this map is in fact an isomorphism.

Now by \autoref{thm: hitchin-summary}, the Hitchin symplectic form $\Omega$ pairs a
lift of $v$ with a vertical tangent vector by evaluation
against $\nabla_{v}(\omega_q)$. Since
$\operatorname{Lie}(B_{X_q})=(S_q^{1,0})^\vee$, the pairing  $\Omega$ restricts to a
perfect pairing  on $\mc H_{\Dol, A, P}^{\reg}$. Moreover, since Hitchin fibers are Lagrangian (see \autoref{thm: hitchin-summary}) the vertical tangent space of $\Hitch|_{\mc H^{\reg}_{\Dol, A, P}}$ are isotropic,  so the restricted form is
nondegenerate and the abelian surface fibers are Lagrangian.

Finally, we check the $\mb C^{\times}$-invariance claim. It suffices to check this over the regular locus $W^{reg}$. For each $q\in W^{\reg}$, we view $X_q$ as sitting inside the logarithmic cotangent bundle $\mathrm{Tot}(K_A(\log P))$. For $c\in \mb C^{\times}$, the scaling action $(\mscr E, \theta)\mapsto (\mscr E, c\theta)$ on $\mscr M_{\Dol, A, P}$ sends $q\mapsto c^2 q$, and sends $X_q$ to $X_{c^2q}\subset \mathrm{Tot}(K_A(\log P))$. Since the summands $S_{c^q}\subset H^1(X_{c^2q}, \mb Q)$ are locally constant as $c\in \mb C^{\times}$ varies,  in the  resulting identifications of Pryms of $X_q$ and $X_{c^2q}$, $B_{X_q}$ is sent to $B_{X_{c^2q}}$. Since the Hitchin section is stable under the $\mb C^{\times}$-action, we deduce
\[
c\dot (\sigma(q)+B_{X_q}) = (\sigma(c^2q)+B_{X_{c^2q}}
\]
and therefore $\mc H_{\Dol, A, P}|_{W^{\reg}}$ is stable under $c$, as required.
\end{proof}

\subsection*{Non-abelian Kodaira--Spencer map}
Let $\mscr M$ be either $\mscr M_{1,3}$ or $\mscr M_{3,4}$, and $S\subset \mscr M$ be either the flex locus $F_{\mathrm{MMW}}$ or the Desboves locus $\Des$, and $x\in S$ be a smooth point, corresponding to the pointed curve $(A,P)$. Fix a quadratic differential $q$ such that $(A, q)\in QF \quad\text{or} \quad Q\Des$, with square root cover $X_q\to A$. Recall that, in either case, there is a four dimensional $\mb Q$ vector space 
\begin{equation}\label{eqn: recall-sq}
    S_q\subset H^1(X_q, \mb Q)^-
\end{equation}

such that $\omega_q\in S_q\otimes \mb C$ and $S_q$ is a polarized $\mb Q$ sub -Hodge structure; it is the Hodge structure of the abelian surface $B_X$. In fact, $S_q$ is a sub variation of Hodge structure of $H^1(X_q)$ as we vary $(A, q)$.  The superscipt $-$  in \eqref{eqn: recall-sq} means as usual the odd part for the natural involution. 
Let $N^*_{S,x}\subset T^*\mscr M$ be the conormal space to $S$. 

\begin{proposition}\label{prop: conormal-flex-desboves}
Write 
\[
m_q\colon H^{1,0}(X_q)^-\xrightarrow{}Q_x
\]
for the map given by taking $\beta\in H^{1,0}(X_q)^-$, multiplying by $\omega_q$ to get a quadratic differential on $X_q$ that is invariant with respect to the covering involution of $X_q\to A$, and then descending to $A$. Then $m_q$ is an isomorphism. 

Let $S_q^{\perp, -}$ be the annihilator of $S_q\subset H^1(X_q)^-$ under the polarization pairing. %For $\beta \in (S_q^{\perp, -})^{1,0}$, $\omega \beta$ is a quadratic differential on $X_q$ which is invariant under the involution, and hence descends to $A$: we denote this quadratic differential on $A$ by $\mathrm{desc}(\omega_q\beta)$. 
Then
    \[
    N^*_{S,x} = m_q((S_q^{\perp, -})^{1,0}).
    \]
    In particular, the right hand side is a subspace of $Q_x$ that is independent of the choice of $q$, and 
    \[
    Q_x=W_x\oplus N^*_{S,x}.
    \]
\end{proposition}

\begin{proof}
Let $\pi$ denote the projection from the quadratic stratum to
$\mathcal M$. In period coordinates, the tangent space  to  $QS$ at $(A, q)$ is $S_q\otimes\mathbb C$,
and its image under $D\pi$ is $T_xS$.

That $m_q$ is an isomorphims follows from the fact that  $q$ has simple zeros and simple poles at the marked points. 
%multiplication by $\omega_q$ and descent give an isomorphism
%\[
%    m_q\colon H^{1,0}(X_q)^-\xrightarrow{\sim}Q_x,
%    \qquad
%    \beta\longmapsto\operatorname{desc}(\omega_q\beta),
%    \qquad
%    m_q^{-1}(a)=\frac{\phi_q^*a}{\omega_q}.
%\]
By the derivative formula of \cite[Corollary 1.2]{KW}, the pairing
of $m_q(\beta)$ with $D\pi(\eta)$ is a fixed nonzero multiple
of the cup-product pairing of $\beta$ with $\eta$. Consequently,
$m_q(\beta)$ annihilates $T_xS$ precisely when $\beta$ is
orthogonal to $S_q$. This proves
\[
    N^*_{S,x}=m_q\bigl((S_q^{\perp,-})^{1,0}\bigr).
\]

The formula \eqref{eqn: gauss-manin-derivative} in the proof of \autoref{prop: sub-integrable-system} gives
$m_q(S_q^{1,0})=W_x$. Applying $m_q$ to the polarized Hodge
decomposition
\[
    H^{1,0}(X_q)^-
      =S_q^{1,0}\oplus(S_q^{\perp,-})^{1,0}
\]
therefore yields $Q_x=W_x\oplus N^*_{S,x}$, as required.
\end{proof}

\begin{lemma}[Stability under the non-abelian Kodaira--Spencer map]
    For any $v\in T_xS$, $\Theta_{\KS}(v)$, when restricted to $\mc H_{\Dol, x}^{\reg}$, is tangent to $\mc H^{\reg}_{\Dol, x}$.
\end{lemma}
\begin{proof}
    This follows immediately from \autoref{prop: conormal-flex-desboves} and the description of $\Theta_{\KS}(v)$ in \autoref{thm: iso-foliation-lifting}.
\end{proof}

\subsection{Conjectures on motivic subvarieties}\label{section: non-abelian-hodge-conj}

\begin{conjecture}\label{conj: motivc-subvarieties-precise}
    Let $S$ denote either the flex locus or the Desboves locus in $\mscr M_{1,3}$ and $\mscr M_{3,4}$ respectively. Fix $x=(A,P)\in S$.% and a non-zero $q\in W=W_{A,P}$.

    The subvariety $\mc H_{A,P}\subset \mscr M_{\Dol}$ is algebraic in the algebraic structures of $\mscr M_{B}$ and $\mscr M_{\dR}$, after  transporting it  through the maps $\mathrm{CS}$ and $\mathrm{RH}$ of \autoref{thm: nah}. This gives algebraic subvarieties
    \[
    \mc H_{B,x} \subset \mscr M_{B, x}, \quad \mc H_{\dR, x} \subset \mscr M_{\dR, x}.
    \]
    Moreover
    \begin{itemize}
        \item $\mc H_{B,x}$ is invariant under the action of $\pi_1(S)$; 
        \item write $\Sigma_S$ for the basechange of $\Sigma^{\mathrm{univ}}$ along $S\to \mscr M_{g,n}$ (where $(g,n)=(1,3)$ or $(3,4)$ depending on whether we are in the flex or Desboves case) there is a subvariety 
        \[
        \mc H_{\dR, S}\subset \mscr M_{\dR}(\Sigma_S/S)
        \]
        such that for $x\in S$, the fiber of $\mc H_{\dR, S}$ is precisely $\mc H_{\dR, x}$, and $\mc H_{\dR, S}$ is stable under the isomonodromic foliation. In particular, the loci $\mc H_{A,P}\subset \mscr M_{\Dol}(A, P)$ are invariant under isomonodromic deformation, where isomonodromic deformations of Higgs bundles is to be interpreted after applying the Corlette--Simpson correspondence.  We refer the reader to \autoref{section: variations} for the relevant notations and definitions.
    \end{itemize} 
\end{conjecture}

\subsection*{Bi-algebraic subvarieties}
Let $S\subset \mscr M_{g,n}$ be an algebraic subvariety. Let $\widetilde S\subset \mscr T_{g,n}$ be a component of the preimage of $S$ under $\mscr T_{g,n}\to \mscr M_{g,n}$. 

After picking a pants decomposition of the topological surface $C_{g,n}$, we obtain the Fenchel--Nielsen coordinates $\ell_i, \tau_i$ on $\mscr T_{g,n}$: see \cite[\S12.4]{Kabaya} for the precise definition and normalization. Using the coordinates $(e^{\ell_i}, e^{\tau_i})$ (which we refer to as exponentiated Fenchel--Nielsen coordinates),
we get an embedding 
\[
\mscr T_{g,n}\subset (\mb{R}_{>1}\times \mb{R}_{>0})^{3g-3+n}.
\]

\begin{definition}
    We say that $S$ is Fenchel--Nielsen bi-algebraic (or sometimes just bi-algebraic when the context is clear) if 
    \[
    \unif(\widetilde{S})\subset \Fr\subset \mscr M_{B}
    \]
    is the intersection of $\Fr$ with an algebraic subvariety of $\mscr M_B$.
    Equivalently, $\widetilde S\subset \mscr T_{g,n}\subset (\mb{R_{>1}\times \mb{R}})^{3g-3+n}$
    is cut out by algebraic equations.
\end{definition}
\begin{remark}
    It is straightforward to see that this definition is independent of the choice of the component $\widetilde S$, because different components differ by actions of elements of the mapping class group, which are algebraic automorphisms of $\mscr M_B$.
\end{remark}

\begin{conjecture}[Corollary of \autoref{conj: motivc-subvarieties-precise}]\label{conj: bi-alg-precise}
    Let $S$ be  the flex and Desboves locus in either $\mscr M_{1,3}$ or $\mscr M_{3,4}$. Then $S$ is  bi-algebraic. Consequently, $S$ is  totally geodesic for the Weil--Petersson metric.
\end{conjecture}
\begin{remark}[\autoref{conj: motivc-subvarieties-precise} implies \autoref{conj: bi-alg-precise}]\label{rmk: conj-motivic-implies-bi-alg}
    The Weil--Petersson geodesicity claim will be proved in an upcoming work with Greg Baldi, in which we show that bi-algebraicity implies both Teichm\"uller and Weil--Petersson total geodesicity. We now give the proof of bi-algebraicity, assuming \autoref{conj: motivc-subvarieties-precise}. 
    
    For brevity, let us write, for $x\in \mscr M_{g,n}$, $\mscr M_{B,x}$ for $\mscr M_B(\Sigma\setminus D)$ as in \autoref{defn: moduli-spaces}, and similarly $\mscr M_{\Dol, x}$ for the Dolbeault moduli space $\mscr M_{\Dol}(\Sigma, D)$. For any $x=(A,P)\in S$, \autoref{conj: motivc-subvarieties-precise} gives a subvariety $\mc H_{B, x}\mscr M_{B, x}$, which corresponds, under the Corlette--Simpson correspondence, to $\mc H_{A,P}\subset \mscr M_{\Dol, x}$. 

    Let us ignore the issue of spin structure and assume that each point of $S$ already comes with a choice of theta characteristic, since this has no bearing on the proof and might obscure the ideas. For a fully rigorous proof, simply take the basechange of $S$ to $\mscr M_{g,n}^{\spin}$. 

    Fix   a component $\widetilde S$ of the  basechange of $S$ to $\mscr T_{g,n}$, a point $\tilde{x} \in \widetilde S$, and write $x\in S$ for its image. By definition of bi-algebraicity, we must show that $\mscr H_{B, x}$ contains 
    \[
    \unif(\widetilde S)\subset \mscr M_{B, x}
    \]
    Take any $\tilde y\in \widetilde S$, and write $y\in S$ for its image. Then by \autoref{thm: hitchin-section-unif}, $\mc H_{\Dol, y}$ contains the point $\mathrm{CS}^{-1}\rho_{y,s}$: it is simply a uniformizing Higgs bundle for the curve $y$.

   By the isomonodromy assertion of \autoref{conj: motivc-subvarieties-precise}, transporting $\rho_{y,s}$ to $x$ gives a point of $\mc H_{B,x}$. This point is precisely the image of $\tilde y$ under the map
    \[
    \mscr T_{g,n}\to \Fr \to \mscr M_{B, x}.
    \]
    Therefore $\mc H_{B,x}$ contains $\unif(\widetilde S)$, and hence $S$ is bi-algebraic as claimed.
    
    %Since $\mc H_{A,P}$ contains $\sigma(W_{A,P})$ (for some choice of theta characteristic on $A$) by construction, 
\end{remark}

\section{Numerical evidence}\label{section: numerical-evidence}
In this section, we record some numerical experiments, along with their results, designed to test our conjectures in \autoref{section: non-abelian-hodge-conj}.

We work exclusively in the flex locus case $F_{\mathrm{MMW}}\subset \mscr M_{1,3}$ and test three aspects of \autoref{conj: motivc-subvarieties-precise}, \autoref{conj: bi-alg-precise}. Recall that for each $(A, P)\in F_{\mathrm{MMW}}$, we have a map $\pi: A\to \mb P^1$, and for  $t\in \mb P^1$ away from the branch values we have   quadratic differential $q$ with $\divisor(q)=\pi^{-1}(t)-P$. Taking $(X_q, \omega_q)$ to be the square root cover, we have a diagram 
\begin{equation}\label{eqn: flex-diagram}
    \begin{tikzcd}
    X_q \arrow[r, "r_q"] \arrow[d, "\phi_q"']
        & E_q \arrow[d] \\
    A \arrow[r, "\pi"']
        & \mathbb{P}^1.
\end{tikzcd}
\end{equation}
See \cite[Diagram (4.4)]{MMW} for this diagram. 
\subsection*{Numerical conventions}
We first record some conventions to do with how we set up the numerical approximations in the  experiments. On each torus $A_{\tau}=\mb C/(\mb Z+\tau \mb Z)$, write $z=u+v\tau$, where $u, v\in \mb R$, which is  a flat coordinate on $A_{\tau}$. Away from the marked points $P_{1,2,3}$, we use a grid spacing of $1/N$ in each of $u, v$. %Near each marked point $P_j$, we replace this grid by graded rings. 
Let $D_R(P_j)$ denote the  disc of radius $R$ centered at $P_j$ in the flat metric $|dz|^2$. We remove a polygonal approximation
to each such disc. Thus increasing $N$ refines the grid away from the
punctures, while decreasing $R$ lets us compute closer to them. In the following, we will specify the values of $N$ and $R$ chosen for each experiment.
\begin{comment}Throughout the numerical experiments below, $N$ denotes the bulk mesh-resolution parameter: the background grid has spacing
$1/N$ in each of the two period coordinates of the torus. Near the punctures, this grid is replaced by graded rings with additional angular and radial resolution. Thus $N$
does not denote the total number of vertices or triangles.

\subsection*{Numerical conventions}
The parameter $R$ denotes the cusp cutoff, measured in the
flat torus coordinate: the mesh construction removes
polygonal approximations to disks of radius $R$ around
the punctures. Increasing $N$ refines the bulk mesh,
whereas decreasing $R$ extends the computational domain
closer to the punctures. The parameter values and refinement
stages are specified separately for each experiment. For each marked point $P_j$, let $D_R(P_j)$ denote the open disc
of radius $R$ centered at $P_j$ in the flat torus metric $|dz|^2$.
The mesh then removes polygonal approximations to these discs.
\end{comment}

\subsection{Hitchin image of the Fuchsian flex locus}\label{section: exp-1}
For brevity, write  $F=F_{\mathrm{MMW}}\subset \mscr M_{1,3}$ for the flex locus. Fix $x=(A, P)\in F$ and let $\tilde x\in \mscr T_{1,3}$ be a lift,  $\widetilde F\subset \mscr T_{1,3}$ be the component  of the preimage of $F$ containing $\tilde x$. 

\autoref{conj: motivc-subvarieties-precise} implies that for $y\in \widetilde F$, 
\begin{equation}\label{eqn: fuchsian-in-hdol}
    \unif(y) \in  \mc H_{\Dol, x},
\end{equation}

where we have abused notation: what we  really mean is that we take the uniformizing local system at $y$, isomonodromically transfer it to $x$, and then look at its image under the Corlette--Simpson correspondence, namely $\mathrm{CS}^{-1}(\unif(y))\in \mscr M_{\Dol, x}$. We then want that it lies in $\mc H_{\Dol, x}$; see \autoref{thm: hitchin-section-unif} for the uniformization map and \autoref{thm: nah} for details on the Corlette--Simpson correspondence. 
The experiment in this section  tests whether the Hitchin image of $\unif(y)$ lies in $W_x$, which would certainly be necessary for \eqref{eqn: fuchsian-in-hdol}: that is, we test whether 
\[
\Hitch(\unif(y)) \inq W_x.
\]
In the following, we refer to $x$ as the \emph{source} and $y$ as the \emph{target}, since we will be computing $\Hitch(\unif(y))$ as the Hopf differential of a harmonic map from $x$ to $y$.
\subsubsection{Methodology}\label{section: exp-1-method}
We use local parameters $(\tau,s)$ on the flex locus as follows. We take the elliptic curve $A_{\tau}=\mb C/(\mb Z+\tau \mb Z)$ with period lattice $\mathbb Z+\tau\mathbb Z$, whose equation can be written as 
\[
 A_\tau:\quad Y^2=4X^3-g_2X-g_3,
 \]
 where $g_2(\tau), g_3(\tau)$ are the Eisenstein series of weights $2$ and $3$, respectively, for $\SL(\mb Z)$, which are also known as the \emph{modular invariants} of the elliptic curve $A_{\tau}$. 
 Now write
 \[
 t^2=g_2s+3g_3+\frac{g_2^2}{12s},
 \qquad k^2=12s.
\]
The marked points are the images under $[-2]$, with $\infty$ chosen as the origin,   of the three
intersection points of $A_\tau$ with
$Y=-kX-t+g_2/k$.
We translate the first marked point to zero, and write $z$ for the flat coordinate on the torus $A$.
%We choose the square-root branches and labels continuously,

We use two generic basepoints, which we refer to as the \textbf{sources}, denoted by $x_A$ and $x_B$,
with  respective parameters
\begin{equation}\label{eqn: sources-for-experiments}
 (\tau_A,s_A)=(0.23+1.08i,\,5+2i),
 \qquad
 (\tau_B,s_B)=(0.07+0.94i,\,-4+3i).
\end{equation}
At each basepoint we choose two complex linearly independent
parameter directions:
\[
\begin{array}{ccll}
\text{Source}&\text{Direction}&\Delta\tau&\Delta s\\
\hline
A&a& 0.002+0.001i& 0.04-0.03i\\
A&b&-0.001+0.002i& 0.02+0.025i\\
B&a&-0.0015+0.0025i&0.03+0.04i\\
B&b& 0.002+0.001i&-0.025+0.02i
\end{array}
\]
The  target points have parameters
$(\tau,s)+\alpha(\Delta\tau,\Delta s)$, with
$\alpha=1,2,4$ in direction $a$ and $\alpha=1,2$ in
direction $b$. We use $w$ for the flat coordinate on the target tori.
\subsection*{Controls}
As a sanity check for our tests, we pair each target with a  \emph{control point}: this point is obtained by keeping the
elliptic curve $A_{\tau}$  and first two marked points $P_1, P_2$ fixed, and moving the third
marked point by $\alpha(0.004-0.003i)$ for source $A$, and by
$\alpha(-0.004+0.003i)$ for source $B$. These give points in $\mscr M_{1,3}$ which are not in $F$, and will be used to control against the target points in the flex locus in the experiment.
%Flex membership and departure from the local flex branch
%are checked independently of the harmonic-map calculation.

Throughout each experiment the source $x$ is fixed.
For each target $y$, we approximate its complete hyperbolic
metric $g_y=e^{2U_y}|dw|^2$ and the harmonic map
$h_{x,y}:x\to y$ in the prescribed marking class.
By \autoref{thm: hitchin-section-unif}, the corresponding Hopf differential
\[
 q_x(y)=(h_{x,y}^*g_y)^{2,0}
 \in Q_x=H^0(A,K_A^{\otimes2}(P))
\]
is precisely $\Hitch(\mathrm{CS}^{-1}(\unif(y)))$ that we want to test.
We use quadratic finite elements on punctured tori with
small cusp discs removed. %At the cusp boundaries the map
%has conformal affine boundary germs with optimized slopes.

Writing $w_h=w_h(z, \bar{z})$ for the numerical harmonic map, written in the flat coordinate $w$ in the target torus,  its  Hopf differential is
\[
 q_h=e^{2U_y(w_h)}(w_h)_z
                  \overline{(w_h)_{\bar z}}\,(dz)^2.
\]
Now $q_h$ is an numerical approximation to the exact Hopf differential, and though the latter is meromorphic, $q_h$ itself need not be.  We therefore first project $q_h$ onto the full
three-dimensional space of meromorphic differentials $Q_x$, with respect to th Weil--Petersson inner product:
\[
 \widehat q_h=\Pi_{Q_x}^{(R)}q_h,
 \qquad
 \|f(dz)^2\|_{\mathrm{WP},R}^2
 =\int_{A\setminus\bigcup_jD_R(P_j)}
       |f|^2e^{-2U_x}\,dA.
\]
We then compute and report the defect measuring whether $\hat{q}_h$ lies in $W_x$, as well as the error between $q_h$ and $\hat{q}_h$:
\[
\boxed{
 \varepsilon_h
 =\frac{\|\widehat q_h-\Pi_{W_x}\widehat q_h\|_{\mathrm{WP}}}
        {\|\widehat q_h\|_{\mathrm{WP}}},
 \qquad
 \eta_h
 =\frac{\|q_h-\widehat q_h\|_{\mathrm{WP},R}}
        {\|q_h\|_{\mathrm{WP},R}}.
        }
\]
\begin{comment} 
These are the values we report in the results section: we want both $\varepsilon_h$, $\eta_h$ to be small: indeed, the latter being small indicates that $q_h$ is a good approximation to the exact Hopf differential, while the former being small means that the Hopf differential lies in the desired subspace $W_{A,P}$.
\end{comment}

 The quantity $\eta_h$ measures the relative distance from the numerical
Hopf differential $q_h$ to the space $Q_x$ of meromorphic quadratic
differentials. Its projection onto this space is $\widehat q_h$.
The quantity $\varepsilon_h$ then measures the relative distance from
$\widehat q_h$ to the pencil $W_x$. Thus a small $\varepsilon_h$
provides numerical evidence for the predicted inclusion $q_x(y)\in W_x$. We call the quantities $\epsilon_h, \eta_h$ the \textbf{base defect} and \textbf{meromorphic defect} respectively.

%while $\eta_h$ being small would mean that the numerically computed $q_h$ is closed to the desired holomorphic quadratic differential.
%For $\varepsilon_h$, the numerical WP inner product includes
%the leading contribution from the omitted cusps.
%All projections use the full Hermitian Gram matrix.
%In particular, projection onto $Q_x$ does not impose
%membership in its two-dimensional subspace %$W_x$.

We perform several stages of the experiment, in which We vary the fineness of the mesh (i.e. $N$) and cusp cutoff (i.e. $R$) separately, resulting in six stages M1, M2, M3, C1, C2, M4.
%Stages M1--M3 refine the  mesh at fixed cutoff $R=10^{-3}$; 
%C1--C2 decrease $R$ while keeping the spatial-resolution parameters fixed; M4 refines the mesh again at the smallest cusp cutoff.

\subsection*{Results}
\autoref{tab:nearby-flex-targets} gives the finest-mesh
measurements for all ten flex targets and their paired controls.
The flex targets have projected base defects between
$5.97\times10^{-7}$ and $7.30\times10^{-6}$, whereas the
controls have defects between $0.474$ and $0.701$. This difference in behavior is seen in all of the experiments carried out.
%This separation persists across both basepoints, both parameter directions, and the tested amplitudes.

\begin{table}[htbp]
\centering
\small
\caption{Finest mesh measurements (M4).
The columns $\varepsilon_h$ and $\eta_h$ concern the flex
target; the last column concerns its paired transverse control.}
\label{tab:nearby-flex-targets}
\begin{tabular}{@{}lccrrr@{}}
\toprule
Source & Direction & $\alpha$
& $\varepsilon_h$ & $\eta_h$
& Control $\varepsilon_h$\\
\midrule
A & $a$ & 1 & $3.45\times10^{-6}$ & $4.81\times10^{-3}$ & $0.65500$\\
A & $a$ & 2 & $3.13\times10^{-6}$ & $4.81\times10^{-3}$ & $0.65543$\\
A & $a$ & 4 & $7.30\times10^{-6}$ & $4.78\times10^{-3}$ & $0.65634$\\
A & $b$ & 1 & $4.99\times10^{-6}$ & $5.29\times10^{-3}$ & $0.47567$\\
A & $b$ & 2 & $4.03\times10^{-6}$ & $5.29\times10^{-3}$ & $0.47694$\\
\midrule
B & $a$ & 1 & $7.00\times10^{-7}$ & $2.71\times10^{-3}$ & $0.70068$\\
B & $a$ & 2 & $6.40\times10^{-7}$ & $2.71\times10^{-3}$ & $0.69484$\\
B & $a$ & 4 & $5.97\times10^{-7}$ & $2.73\times10^{-3}$ & $0.68235$\\
B & $b$ & 1 & $8.37\times10^{-7}$ & $2.37\times10^{-3}$ & $0.47371$\\
B & $b$ & 2 & $9.12\times10^{-7}$ & $2.37\times10^{-3}$ & $0.47428$\\
\bottomrule
\end{tabular}
\end{table}

Table~\ref{tab:nearby-flex-refinement} illustrates the
 behavior as we use more refined meshes and smaller disks at the punctures, in the case of  direction $a$ and distance $\alpha=1$.
 As can be seen, refining the meshes reduces the meromorphic defect $\eta_{A, B}$, while the base defect $\epsilon_{A, B}$ remains approximately constant. Decreasing the disk sizes and then further refining the  mesh substantially reduces the base defect. % although the decrease is not monotone at every stage.

\begin{table}[htbp]
\centering
\small
\caption{Results for different stages, with direction $a$,
distance $\alpha=1$. The subscripts $A,B$ indicate the fixed source.}
\label{tab:nearby-flex-refinement}
\begin{tabular}{@{}lrrrrr@{}}
\toprule
Stage & $R$ & $\varepsilon_A$ & $\varepsilon_B$
& $\eta_A$ & $\eta_B$\\
\midrule
M1 & $1.00\times10^{-3}$
& $2.34\times10^{-4}$ & $1.75\times10^{-4}$
& $3.21\times10^{-2}$ & $1.88\times10^{-2}$\\
M2 & $1.00\times10^{-3}$
& $2.02\times10^{-4}$ & $1.76\times10^{-4}$
& $1.63\times10^{-2}$ & $9.00\times10^{-3}$\\
M3 & $1.00\times10^{-3}$
& $2.36\times10^{-4}$ & $1.81\times10^{-4}$
& $9.40\times10^{-3}$ & $5.03\times10^{-3}$\\
C1 & $2.50\times10^{-4}$
& $1.24\times10^{-5}$ & $1.33\times10^{-5}$
& $1.01\times10^{-2}$ & $5.28\times10^{-3}$\\
C2 & $6.25\times10^{-5}$
& $1.57\times10^{-5}$ & $9.60\times10^{-7}$
& $8.69\times10^{-3}$ & $5.52\times10^{-3}$\\
M4 & $6.25\times10^{-5}$
& $3.45\times10^{-6}$ & $7.00\times10^{-7}$
& $4.81\times10^{-3}$ & $2.71\times10^{-3}$\\
\bottomrule
\end{tabular}
\end{table}

As an additional check, increasing the Gaussian quadrature
order from four to six and re-solving on the M4 mesh gives
$\varepsilon_h=6.92\times10^{-6}$ at source $A$ and
$7.76\times10^{-7}$ at source $B$ for direction $a$,
amplitude four.
\subsection*{Conclusion and limitations}
These computations support the predicted inclusion
$q_x(y)\in W_x$ for points in the flex locus near our chosen basepoints. The observed convergence in \autoref{tab:nearby-flex-refinement} as the mesh is refined suggests that $\varepsilon_h$ converges to zero, as desired. However, one limitation is that $\varepsilon_h$ is only measuring the distance between the projected differential $\hat{q}_h$ to our desired pencil $W_x$, since $q_h$ itself is not meromorphic.
\begin{comment}Since the targets are finite displacements
from the source, this probes the nonlinear fixed-source
Hopf map beyond its first-order behaviour.
However, $\varepsilon_h$ measures the defect of the
holomorphic projection of the numerical field.
The larger residual $\eta_h$ is not a certified error
bound for the exact Hopf differential, and the data do
not exclude smaller higher-order departures from $W_x$.
They provide numerical evidence for the tested Hitchin-image
condition, rather than a proof of the full conjecture.
\end{comment}

\subsection{Weil--Petersson geodesicity}\label{section: wp-numerics}
We now test the Weil--Petersson geodesicity of $F\subset \mscr M_{1,3}$, as predicted by \autoref{conj: bi-alg-precise}. We will test this at the same points $x_A, x_B\in F$ as above, as well as a third point  $x_C$
with parameters
\[
(\tau_C,s_C)=(0.31+0.83i,-2+7i).
\]
\subsubsection{Methodology}
We use the same local parametrization of the flex locus and write $\Phi$ for the resulting local immersion of the
parameter space with coordinates $u=(\tau,s)$ into
$\mathcal T_{1,3}$. We test total geodesicity by computing
the full normal second fundamental form of this immersion
for the Weil--Petersson metric.

For each nearby marked curve $x=(A,P)$ to a source point, we approximate
its complete hyperbolic metric
$e^{2U_x}|dz|^2$ using quadratic finite elements with
cusp truncation. If $q_j=f_j(dz)^2$ is a basis of the
full three-dimensional cotangent space $Q_x$, we define the
Hermitian matrix 
\[
 G_{ij}(x):=\langle q_i, q_j\rangle_{WP}=
 \int_{A\setminus P}f_i\overline{f_j}e^{-2U_x}\,dA;
\]
this will be approximated by  computing the integral on the region of $A$ obtained by cutting out small discs around the cusps. The Weil--Petersson metric is then obtained by taking the dual metric to $G_{ij}$, since $T_x\simeq Q_x^{*}$.  We evaluate this metric while varying all three
ambient complex coordinates, including directions
transverse to $F$. 
The second fundamental form for $\widetilde{F}\subset \mscr T_{1,3}$ is 
\[
\mathrm{II}(X,Y)
=\bigl(\nabla^{\mathrm{WP}}_X Y\bigr)^\perp,
\]
where $X, Y$ are tangent vectors in $\widetilde F$ and the superscript $\perp$ denotes the projection onto the  direction normal to $\widetilde F$.  We are trying to test whether 
\[
\mathrm{II}(X,Y) \eqq 0
\]
for all $X, Y\in T_x\widetilde F$. 
\begin{comment}
Centered differences of the ambient metric give its
connection coefficients $\Gamma$. Together with the first
and second derivatives of $\Phi$, these determine
\[
 \mathrm{II}_{ab}
 =
 \Pi^\perp_{\mathrm{WP}}
 \left(
   \partial_a\partial_b\Phi
   +\Gamma(\partial_a\Phi,\partial_b\Phi)
 \right),
 \qquad a,b\in\{1,2\},
\]
where $\Pi^\perp_{\mathrm{WP}}$ denotes projection onto the
WP normal space. 
\end{comment}
Choosing a Weil--Petersson orthonormal complex tangent
basis $e_1,e_2$ and a unit complex normal $\nu$, we can write
\[
 \mathrm{II}(e_a,e_b)=B_{ab}\nu
\]
for scalars $B_{ab}$. In the results section we will report the defect, which is called the \emph{Frobenius norm} of the matrix $B$:
\[
\boxed{
 \varepsilon_{\mathrm{II}}
 =
 \left(
 |B_{11}|^2+2|B_{12}|^2+|B_{22}|^2
 \right)^{1/2},
 }
\]
which we want to test whether it is zero. 

Numerically, we use the symmetric part of $B$ in this
formula and retain its antisymmetric part as a diagnostic. We also compute the ordinary real Levi--Civita connection from all six real metric derivatives and report
$\tfrac12\|\mathrm{II}_{\mathbb R}\|$, using the tensor norm
in WP-orthonormal real frames. For an exactly K\"ahler metric
this equals $\varepsilon_{\mathrm{II}}$ under our conventions;
the comparison between $\epsilon_{\mathrm{II}}$ and $\tfrac12\|\mathrm{II}_{\mathbb R}\|$ therefore also detects numerical failure
of the K\"ahler identities.

\begin{comment}We performed these tests at three refinement levels, with bulk mesh parameter
$N$, metric-differentiation step $\delta$, and cusp cutoff
$R$ given by
\end{comment}
To approximate a derivative of the Weil--Petersson metric, we vary
one real coordinate of the marked torus $(A, P)$ by $+\delta$ and $-\delta$,
holding the other coordinates fixed, and take the difference in the Weil--Petersson metrics divided by $2\delta$. The following table gives the mesh parameter $N$, the step $\delta$
used to differentiate the metric, and the cusp cutoff $R$ at each stage of the experiment.
\[
\begin{array}{c|cc}
N&\delta&R\\
\hline
32&10^{-3}&10^{-4}\\
64&5\times10^{-4}&3\times10^{-5}\\
96&2.5\times10^{-4}&10^{-5}.
\end{array}
\]
%The cusp resolution and quadrature accuracy are increased
%alongside these parameters, so this is a joint refinement.
As we pass from one row of the table to the next, we also use a finer
mesh near each puncture and evaluate the integrals defining $G_{ij}$
more accurately. %At $x_A$ we additionally compare differentiation steps on the same mesh and use Richardson extrapolation to cancel the leading centered-difference error. The derivatives of $\Phi$ are checked separately by varying the parameters of their Cauchy-integral evaluation.

\subsection*{Controls} For controls, we replace the flex surface locally by a
holomorphic surface with the same basepoint and tangent
plane, but whose  Hessian is modified. We choose local coordinates $(\tau, w_2, w_3)$ on $\mscr T_{1,3}$ where $\tau$ as before gives the torus $\mb C/\mb Z+\tau \mb Z$, and $w_2, w_3\in \mb C$ are local lifts of the differences $P_2-P_1, P_3-P_1 \in A$ to $\mb C$.  Now choose local coordinates $(v_1, v_2)$ on $\widetilde F$ around $\tilde x$ so that the two tangent vectors $\partial_{v_1}\Phi_x(0)$, $\partial_{v_2}\Phi_x(0)$ are orthonormal for the Weil--Petersson metric, and set
\[
 \widetilde\Phi_x(v)
 =
 \Phi_x(v)+\frac12\nu\,v^TC_0v,
 \qquad\text{with} \quad
 C_0=
 \begin{pmatrix}
 0.12&0.07+0.03i\\
 0.07+0.03i&-0.09
 \end{pmatrix};
\]
this will be our \emph{control flex surface}.
It passes through $x$, and has the same tangent plane as the flex surface at $x$, while its second fundamental form differs from that of the flex
surface by $C_0$, whose Frobenius norm is
$\sqrt{0.0341}\simeq0.184662$.
Recovering this prescribed change in the second fundamental form is a check for consistency. % rather than independently validating the computed WP metric.

We also perform an additional check at $x_B$ as follows: starting at this point, we construct the Weil--Petersson geodesic to time $t$, and check whether the end point of this geodesic lies in $F$. Concretely, suppose the geodesic as $(\tau_t, w_2(t), w_3(t))$ in coordinates as in the previous paragraph. Locally, the flex locus is given as a graph $w_3=f(\tau, w_2)$. We then compute 
\[
r(t):= w_3(t)-f(\tau(t), w_2(t)),
\]
which measures how far the endpoint of this geodesic is from $F$. For the control flex surface, the same procedure gives a function $r_{\mathrm{ctrl}}(t)$. The results are recorded in \autoref{tab:wp-geodesic-test}.

Note that for the control,
\begin{equation}\label{eqn: expected-difference-geodesic-residuals}
 \lim_{t\to0}
 \frac{r_{\ctrl}(t)-r(t)}{t^2}
 =
 -\frac12 a^TC_0a
 =
 -0.0375-0.035i,
\end{equation}
where $a=\frac{1}{\sqrt2}\begin{pmatrix}1\\i\end{pmatrix}$ is our choice of initial tangent as above. This gives the predicted differences $r_{\mathrm{ctrl}}(t)-r(t)$: for example, for $t=0.02$  
\[
r_{\mathrm{ctrl}}(0.02)-r(0.02)\sim |-0.0375-0.035i|(0.02)^2\sim 2.05\times 10^{-5},
\]
which is indeed recovered by our test: see \autoref{tab:wp-geodesic-test} for the results on $r(t), r_{\ctrl}(t)$.

\subsubsection{Results}
Table~\ref{tab:wp-second-fundamental} reports the
second-fundamental-form defects at the three basepoints.
At each basepoint, each of the defects $\varepsilon_{\mathrm{II}}$ and
$\tfrac12\|\mathrm{II}_{\mathbb R}\|$ decreases under
refinement of the meshes.  At the finest mesh,
$\varepsilon_{\mathrm{II}}$ ranges from
$1.30\times10^{-7}$ to $6.00\times10^{-6}$.
The independently computed real tensor has larger residuals, particularly at $x_A$ and $x_B$, but these
also decrease under refinement.

\begin{table}[htbp]
\centering
\small
\begin{tabular}{@{}lrrrr@{}}
\toprule
Basepoint & $N$ & $\delta$
& $\varepsilon_{\mathrm{II}}$
& $\tfrac12\|\mathrm{II}_{\mathbb R}\|$\\
\midrule
$x_A$ & 32 & $1.00\times10^{-3}$
& $1.32\times10^{-4}$ & $2.71\times10^{-4}$\\
$x_A$ & 64 & $5.00\times10^{-4}$
& $2.47\times10^{-5}$ & $6.06\times10^{-5}$\\
$x_A$ & 96 & $2.50\times10^{-4}$
& $6.00\times10^{-6}$ & $1.46\times10^{-5}$\\
\midrule
$x_B$ & 32 & $1.00\times10^{-3}$
& $8.92\times10^{-6}$ & $2.51\times10^{-5}$\\
$x_B$ & 64 & $5.00\times10^{-4}$
& $2.21\times10^{-6}$ & $6.21\times10^{-6}$\\
$x_B$ & 96 & $2.50\times10^{-4}$
& $5.75\times10^{-7}$ & $1.58\times10^{-6}$\\
\midrule
$x_C$ & 32 & $1.00\times10^{-3}$
& $1.69\times10^{-6}$ & $1.90\times10^{-6}$\\
$x_C$ & 64 & $5.00\times10^{-4}$
& $4.56\times10^{-7}$ & $5.21\times10^{-7}$\\
$x_C$ & 96 & $2.50\times10^{-4}$
& $1.30\times10^{-7}$ & $1.46\times10^{-7}$\\
\bottomrule
\end{tabular}
\caption{WP second-fundamental-form defects.}
\label{tab:wp-second-fundamental}
\end{table}
In Table~\ref{tab:wp-coefficients}, we record the actual entries of the second fundamental form, also computed at the finest mesh. This gives more information than just values of the second fundamental form on chosen tangent vectors.

\begin{table}[htbp]
\centering
\small
\begin{tabular}{@{}lrrr@{}}
\toprule
Basepoint & $|B_{11}|$ & $|B_{12}|$ & $|B_{22}|$\\
\midrule
$x_A$ & $3.82\times10^{-6}$
      & $2.83\times10^{-6}$ & $2.33\times10^{-6}$\\
$x_B$ & $3.78\times10^{-7}$
      & $2.60\times10^{-7}$ & $2.28\times10^{-7}$\\
$x_C$ & $7.72\times10^{-8}$
      & $6.25\times10^{-8}$ & $5.54\times10^{-8}$\\
\bottomrule
\end{tabular}
\caption{Absolute values of the coefficients of the symmetric part of $B$ at $N=96$.}
\label{tab:wp-coefficients}
\end{table}

\begin{comment}
At $x_A$, which has the largest residuals, Richardson
extrapolation on the finest mesh reduces
$\varepsilon_{\mathrm{II}}$ from $6.00\times10^{-6}$ to
$1.13\times10^{-6}$, and reduces
$\tfrac12\|\mathrm{II}_{\mathbb R}\|$ from
$1.46\times10^{-5}$ to $1.57\times10^{-6}$.
This indicates that metric-differentiation error accounts
for a substantial part of the remaining defect.
\end{comment}
For the control flex surfaces, the  defects $\epsilon_{\Pi}$ remain
approximately $0.18466$, consistent with our choice of the  normal Hessian $C_0$ in the definition of the control flex surface (see the Controls section). The change in the second fundamental  $B$ is recovered
to within $6.4\times10^{-15}$ (in Frobenius norm) in each experiment. %This is a check of the prescribed bend and its normalization, not an error estimate for the ambient WP metric.

Table~\ref{tab:wp-geodesic-test} gives the supplementary
geodesic computation at $x_B$. 
%The flex residual is much smaller than the residual for the control surface. Halving the integration time approximately quarters the control residual, consistently with its prescribed nonzero quadratic term. Refining the integration step and then the ambient metric preserves this separation.

\begin{table}[htbp]
\centering
\small
\begin{tabular}{@{}rrcrr@{}}
\toprule
Metric $N$ & $t$ & Steps
& $|r(t)|$ & $| r_{\ctrl}(t)|$\\
\midrule
32 & $0.04$ & 1 & $2.04\times10^{-8}$ & $8.33\times10^{-5}$\\
32 & $0.04$ & 2 & $5.62\times10^{-9}$ & $8.33\times10^{-5}$\\
32 & $0.02$ & 1 & $1.60\times10^{-9}$ & $2.07\times10^{-5}$\\
32 & $0.02$ & 2 & $1.42\times10^{-9}$ & $2.07\times10^{-5}$\\
64 & $0.02$ & 1 & $1.18\times10^{-9}$ & $2.07\times10^{-5}$\\
\bottomrule
\end{tabular}
\caption{Test for whether an integrated geodesic at $x_B$ with initial tangent $(e_1+ie_2)/\sqrt 2$ lies on $F$, and the same experiment for the control flex surface. The values $r(t)$ measure the deviation of the endpoint of the geodesic from the flex locus, and similarly for $r_{\ctrl}(t)$. The theoretical expected difference $r_{\ctrl}(t)-r(t)$ is given in \eqref{eqn: expected-difference-geodesic-residuals} for $t=0.02$, and the one for $t=0.04$ can be similarly computed.
The column \enquote{Steps} records the number of integration steps used to reach $t$ from $0$.}
\label{tab:wp-geodesic-test}
\end{table}
\subsection*{Conclusion and limitations}
At each of the three points $x_A,x_B,x_C$, both
$\varepsilon_{\mathrm{II}}$ and $\tfrac12\|\mathrm{II}_{\mathbb R}\|$
decrease as we refine the mesh. For the control surfaces, the  defect $\epsilon_{II}$ stays close to $0.185$, as predicted by our choice of Hessian $C_0$.
Together with the geodesic calculation at $x_B$, this gives strong numerical evidence that the flex locus is indeed totally geodesic for the Weil--Petersson metric.

\subsection{Invariance under isomonodromy for non-Fuchsian representations}\label{section: non-fuchsian-exp}
This is the most delicate of the experiments. Suppose \autoref{conj: motivc-subvarieties-precise} holds. Then for $\tilde x\in \widetilde F$  a nearby point $\tilde y$,  with images $x, y\in F$ respectively, and $(\mscr E, \theta)\in \mc H_{\Dol, x}$, we must have 
\[
\mathrm{CS}^{-1}_y(\mathrm{CS}_x(\mscr E, \theta)) \inq \mc H_{\Dol, y}. 
\]
\subsubsection{Methodology}
We take $x$ to be either of the basepoints $x_A,x_B$ as in \autoref{section: exp-1-method}. 

\begin{enumerate}
    \item We take a $q_0\in W_x^{\reg}$ and consider the Higgs bundle $(\mscr E, \theta)$ corresponding to the following point of $\mc H_{\Dol, x}$:
    \[
    a_x:= \sigma_x(q_0)+b_0
    \]
    where $b_0\in B_{X_{q_0}}$ is a small point: recall that the  fiber of $\mc H_{\Dol, x}$ at $q_0$ is a torsor for the latter abelian surface $B_{X_0}$. Thus $a_x$ is a small deformation off the Hitchin section, and corresponds to a non-Fuchsian representation. 
    \item We then solve numerically the harmonic metric equations and find an approximate representation $\rho$ which is supposed to be $\mathrm{CS}_x(a_x)$. 
    \item We use the same parametrization $\Phi$ and directions
$a,b$ as in the previous experiment \autoref{section: exp-1-method}: the four nearby
flex points are
\[
 y=\Phi\bigl((\tau_x,s_x)
          +\alpha(\Delta\tau,\Delta s)\bigr),
 \qquad \alpha=1,2,
\]
in each of the two directions.
For every $y=(A_y,P_y)$ we compute the
$\rho$-equivariant harmonic map
\[
 f_{\rho,y}:
 \widetilde{A_y\setminus P_y}\longrightarrow\mathbb H^3,
\]
which determines $\mathrm{CS}_y^{-1}(\rho)$.
The calculation uses triangulated punctured tori with
small cusp discs removed. 
\item \textbf{Base condition:} There are two conditions cutting out
$\mathcal H_{\mathrm{Dol},y}$ in $\mscr M_{\Dol, y}$.
First, let $q_h$ be the reconstructed Hitchin
differential; we require $q_h\inq W_y$, i.e. has correct image in the base of the Hitchin fibration. As in the preceding experiment, we project onto the
full three-dimensional space $Q_y$ and record
\[
 \widehat q_h=\Pi_{Q_y}^{(R)}q_h,
 \qquad
 \varepsilon_h
 =
 \frac{\|\widehat q_h-\Pi_{W_y}^{(R)}
                    \widehat q_h\|_{\mathrm{WP},R}}
      {\|\widehat q_h\|_{\mathrm{WP},R}},
 \qquad
 \eta_h
 =
 \frac{\|q_h-\widehat q_h\|_{\mathrm{WP},R}}
      {\|q_h\|_{\mathrm{WP},R}}.
\]
Thus $\varepsilon_h$ measures departure from the pencil $W_y$,
while $\eta_h$ measures the error in fitting the numerical
differential by a holomorphic quadratic differential: we call these the \textbf{base defect} and \textbf{meromorphic defect} respectively. As usual, the WP norms are computed on the curve with cusp disks removed.
\item \textbf{Fiber condition:} Second, we test whether $\mathrm{CS}^{-1}_y(\rho)\in \mscr M_{\Dol, y}$ lies in the fiber of $\mc H_{\Dol, y}$. For the actual (as opposed to numerical) differential
$q_y=\Hitch(a_y)\in W_y$, let $L_y$ be the line bundle on $X_{q_y}$ corresponding to $a_y$. The additional fiber condition is
\[
 L_y\otimes L_{\sigma_y(q_y)}^{-1}\inq B_{X_{q_y}}.
\]
Locally in the chosen connected component, this is
tested by the vanishing of
\begin{equation}\label{eqn: vanishing-norm-line-bundle}
 \nu_y=
 \operatorname{Nm}_{r_{q_y}}
 \bigl(L_y\otimes L_{\sigma_y(q_y)}^{-1}\bigr)
 \eqq0 \in\operatorname{Jac}(E_{q_y}),
\end{equation}
for $E_{q_y}$ as in \eqref{eqn: flex-diagram}. To test \eqref{eqn: vanishing-norm-line-bundle}, we write the $\overline{\partial}$-operator on $b:=L_y\otimes L_{\sigma_y(q_y)}^{-1}$ as 
\[
\overline{\partial}+\alpha\]
for a $(0,1)$-form $\alpha$. We choose a holomorphic 1-form $\eta$ on $E_{q_y}$, and by adjunction \eqref{eqn: vanishing-norm-line-bundle} is zero if and only if 
\[
\int \alpha \wedge r_q^*\eta = 0.
\]
The form $r_q^*\eta$ is proportional to 
\[
\beta_h:=\frac{\psi_3(z)\,dz}{\sqrt{q(z)}}
\]
on each sheet of $X_q\to A$. Numerically, we use the algebraic splitting
$Q_y=W_y\oplus N^*_{F,y}$, with $N^*_{F,y}=\psi_3(z)dz^2$ for some function $\psi_3(z)$, \footnote{as recorded in \autoref{prop: conormal-flex-desboves} for the Desboves case, but the same proof goes through in the flex setting} to remove the small complementary
component of $\widehat q_h$ so that the result is a differential $q_h^W$ that lies in $W_y$, and record the component
removed. We then approximate $\alpha\sim \frac{i}{2}\theta_h^{0,1}$ for a 1-form $\theta_h$ constructed from $q_h^W$, and  report 
\[
\delta_{\nu,h}
=
\frac{\left|\int_{}\vartheta_h\wedge\beta_h\right|}
     {\|\beta_h\|_{L^2}}.
\]
with the integral taken over a truncated $A_y$; we call $\delta_{\nu, h}$ the \textbf{fiber defect}.
The quotient above is to get rid of the choice of scaling   when defining  $\beta_h$.
\end{enumerate}

We give our choices of $q_0$ and $b_0$ at the two sources in the
note linked in \autoref{sec:flex-programs-data}. The refinement stages for this experiment are
\[
\begin{array}{c|cc}
 \text{Stage}&N&R\\
 \hline
 \mathrm{M1}&24&10^{-3}\\
 \mathrm{M2}&48&10^{-3}\\
 \mathrm{C1}&48&2.5\times10^{-4}\\
 \mathrm{F}&64&6.25\times10^{-5}.
\end{array}
\]
As before, the mesh sizes are $1/N$, and the parameter $R$ is the  radius of the disks removed at the punctures $P_i$'s.

\noindent\textbf{Controls.}
At each of the sources $x_a, x_B$,  we keep $q_0$ fixed and change only the spectral line
bundle. Recall that $b_0$ was chosen in the abelian surface
$B_{X_{q_0}}$. To obtain the control, we add a component in the direction orthogonal to $B_{X_{q_0}}$, i.e. in the 
elliptic curve direction. Each candidate and control representation is held fixed
across the targets and inverse mesh stages.

\subsubsection{\textbf{Results.}}
\label{sec:nonfuchsian-results}
We record the results here. In the following,  ``candidate representation'', or simply \enquote{candidate}, refers to the numerical approximation to $\mathrm{CS}(a_x)$. 

\begin{table}[htbp]
\centering
\small
\setlength{\tabcolsep}{4pt}
\begin{tabular}{@{}llrrrr@{}}
\toprule
Source & Target
& $\varepsilon_h$ & $\delta_{\nu,h}$
& Control $\varepsilon_h$ & Control $\delta_{\nu,h}$\\
\midrule
$x_A$ & $x_A$ (undeformed)
& $1.01\times10^{-3}$ & $2.68\times10^{-4}$
& $2.74\times10^{-3}$ & $5.36\times10^{-2}$\\
$x_A$ & $(a,1)$
& $9.44\times10^{-4}$ & $2.65\times10^{-4}$
& $2.56\times10^{-3}$ & $5.34\times10^{-2}$\\
$x_A$ & $(a,2)$
& $8.08\times10^{-4}$ & $2.66\times10^{-4}$
& $2.47\times10^{-3}$ & $5.33\times10^{-2}$\\
$x_A$ & $(b,1)$
& $9.64\times10^{-4}$ & $2.84\times10^{-4}$
& $2.78\times10^{-3}$ & $5.47\times10^{-2}$\\
$x_A$ & $(b,2)$
& $9.52\times10^{-4}$ & $3.01\times10^{-4}$
& $2.84\times10^{-3}$ & $5.59\times10^{-2}$\\
\midrule
$x_B$ & $x_B$ (undeformed)
& $2.27\times10^{-3}$ & $2.79\times10^{-4}$
& $2.44\times10^{-3}$ & $3.67\times10^{-2}$\\
$x_B$ & $(a,1)$
& $2.33\times10^{-3}$ & $2.90\times10^{-4}$
& $2.85\times10^{-3}$ & $3.56\times10^{-2}$\\
$x_B$ & $(a,2)$
& $2.36\times10^{-3}$ & $2.96\times10^{-4}$
& $3.24\times10^{-3}$ & $3.48\times10^{-2}$\\
$x_B$ & $(b,1)$
& $2.37\times10^{-3}$ & $2.73\times10^{-4}$
& $2.74\times10^{-3}$ & $3.60\times10^{-2}$\\
$x_B$ & $(b,2)$
& $2.48\times10^{-3}$ & $2.70\times10^{-4}$
& $3.05\times10^{-3}$ & $3.54\times10^{-2}$\\
\bottomrule
\end{tabular}
\caption{Measurements at inverse stage F. The first two
numerical columns concern the original candidate
representation. The transverse control retains the same
initial $q_0$ and is evaluated at the same flex target. The \enquote{undeformed} rows record the errors present even when the complex structure is not deformed. For the controls we use, the base defect $\epsilon_h$ is expected to be zero, while the fiber defect is not.}
\label{tab:nonfuchsian-controls-F}
\end{table}

We first record, in \autoref{tab:nonfuchsian-controls-F},  the base and fiber defects for eight choices of source and targets at stage F (the most refined amongst those tested), along with the results on the controls.  The fiber defect $\delta_{\nu,h}$ ranges from $2.65\times10^{-4}$ to
$3.01\times10^{-4}$ for the candidate representations, and from
$3.48\times10^{-2}$ to $5.59\times10^{-2}$ for the transverse controls.
Even the smallest fiber defect for a control is about $177$ times the
largest one for a candidate at $x_A$, and about $118$ times as large
at $x_B$. The base defects for the controls, on the other hand, are of the same order of magnitude. 

For comparison, we can compute the fiber defect before deforming the
curve at all. We already find $2.68\times10^{-4}$ at $x_A$ and
$2.79\times10^{-4}$ at $x_B$, about the same size as the defects at
the nearby targets.

\begin{table}[htbp]
\centering
\small
\begin{tabular}{@{}llrrr@{}}
\toprule
Source & Stage
& $\max\varepsilon_h$
& $\max\delta_{\nu,h}$
& $\max\eta_h$\\
\midrule
$x_A$ & M1
& $1.35\times10^{-2}$ & $3.71\times10^{-4}$
& $2.02\times10^{-1}$\\
$x_A$ & M2
& $1.45\times10^{-3}$ & $3.56\times10^{-4}$
& $1.21\times10^{-1}$\\
$x_A$ & C1
& $6.21\times10^{-4}$ & $3.13\times10^{-4}$
& $1.30\times10^{-1}$\\
$x_A$ & F
& $9.64\times10^{-4}$ & $3.01\times10^{-4}$
& $1.12\times10^{-1}$\\
\midrule
$x_B$ & M1
& $4.72\times10^{-3}$ & $5.79\times10^{-4}$
& $8.39\times10^{-2}$\\
$x_B$ & M2
& $3.06\times10^{-3}$ & $3.59\times10^{-4}$
& $5.21\times10^{-2}$\\
$x_B$ & C1
& $2.71\times10^{-3}$ & $3.63\times10^{-4}$
& $4.78\times10^{-2}$\\
$x_B$ & F
& $2.48\times10^{-3}$ & $2.96\times10^{-4}$
& $4.06\times10^{-2}$\\
\bottomrule
\end{tabular}
\caption{Results as we progress through refinement stages: we record the biggest values over the four nearby flex targets. The base and meromorphic defects generally decrease as we refine, though this is not monotone. The fiber defects remain aorund $10^{-4}$.}
\label{tab:nonfuchsian-candidate-refinement}
\end{table}

\smallskip
\subsection*{Refining the representation itself.}

We explore another kind of refinement here. In \autoref{tab:nonfuchsian-candidate-refinement}, we fixed a numerical
approximation $\rho$ to $\mathrm{CS}_x(a_x)$ and refined the mesh used
to compute $\mathrm{CS}_y^{-1}(\rho)$. Any error in $\rho$ was
therefore present at every refinement of these meshes. To see how much this affects
the fiber defect, we now take the same initial Higgs bundle
$a_x=\sigma_x(q_0)+b_0$ and recompute $\mathrm{CS}_x(a_x)$ on a
finer mesh at the source, with
\[
 N_{\mathrm{source}}=128,
 \qquad
 R_{\mathrm{source}}=1.5625\times10^{-5},
\]

Write $\rho_{\mathrm{ref}}$ for this new approximation. We use the same $\rho_{\mathrm{ref}}$ at the source, at each of the four nearby targets, as well as for the return check. In each case we compute $\mathrm{CS}_y^{-1}(\rho_{\mathrm{ref}})$ on the stage-F mesh, taking $y=x$ when we return to the source. The results are given in \autoref{tab:nonfuchsian-refined-F}.

\begin{table}[htbp]
\centering
\small
\begin{tabular}{@{}llrrr@{}}
\toprule
Source & Target
& $\varepsilon_h$
& $\delta_{\nu,h}$
& $\eta_h$\\
\midrule
$x_A$ & $x_A$ (undeformed)
& $1.01\times10^{-3}$
& $1.26\times10^{-4}$
& $3.96\times10^{-2}$\\
$x_A$ & $(a,1)$
& $1.17\times10^{-3}$
& $1.25\times10^{-4}$
& $4.45\times10^{-2}$\\
$x_A$ & $(a,2)$
& $1.36\times10^{-3}$
& $1.26\times10^{-4}$
& $5.42\times10^{-2}$\\
$x_A$ & $(b,1)$
& $1.03\times10^{-3}$
& $1.34\times10^{-4}$
& $4.28\times10^{-2}$\\
$x_A$ & $(b,2)$
& $1.03\times10^{-3}$
& $1.43\times10^{-4}$
& $4.75\times10^{-2}$\\
\midrule
$x_B$ & $x_B$ (undeformed)
& $7.28\times10^{-4}$
& $9.13\times10^{-5}$
& $2.03\times10^{-2}$\\
$x_B$ & $(a,1)$
& $7.58\times10^{-4}$
& $1.01\times10^{-4}$
& $2.11\times10^{-2}$\\
$x_B$ & $(a,2)$
& $7.86\times10^{-4}$
& $1.04\times10^{-4}$
& $2.81\times10^{-2}$\\
$x_B$ & $(b,1)$
& $7.68\times10^{-4}$
& $8.72\times10^{-5}$
& $2.07\times10^{-2}$\\
$x_B$ & $(b,2)$
& $8.08\times10^{-4}$
& $8.83\times10^{-5}$
& $2.20\times10^{-2}$\\
\bottomrule
\end{tabular}
\caption{Source and target measurements for the refined
candidate representation $\rho_{\mathrm{ref}}$.
Every inverse calculation uses stage F.
The target labels have the same meaning as above.
No source baseline is subtracted from the target defects.}
\label{tab:nonfuchsian-refined-F}
\end{table}

Over the four nearby targets, the maximum fiber defect $\delta_{\nu, h}$
decreases from $3.01\times10^{-4}$ to
$1.43\times10^{-4}$ at $x_A$, and from
$2.96\times10^{-4}$ to $1.04\times10^{-4}$ at $x_B$, and, as before, these defects are  comparable to the \enquote{undeformed fiber defect},
$1.26\times10^{-4}$ and $9.13\times10^{-5}$, which are supposed to be zero. Somewhat interestingly, the improvement is not uniform across all computed defects. At $x_A$, the maximum  base defect increases
from $9.64\times10^{-4}$ to $1.36\times10^{-3}$, whereas at $x_B$ it decreases from $2.48\times10^{-3}$ to $8.08\times10^{-4}$. The maximum $\eta_h$ decreases from $0.112$ to $0.0542$ at $x_A$, and from $0.0406$ to $0.0281$ at $x_B$.

\subsection*{Conclusion and limitations}

We started with a point $a_x\in\mc H_{\Dol,x}$ away from the Hitchin
section and asked whether, upon deforming $x$ to a nearby point $y$ of
the flex locus while keeping the monodromy fixed (i.e. performing isomonodromic deformation), we obtain a point
of $\mc H_{\Dol,y}$. Recall that there are two conditions to check:
the resulting Hitchin differential should lie in the pencil $W_y$, and the resulting
spectral line bundle should lie in the translate of the abelian
surface over that differential.

For the four targets near each of $x_A$ and $x_B$, we find small
defects in both conditions. The transverse controls also have small
base defects, as one might expect since we chose them by changing
the spectral line bundle while keeping the initial differential
$q_0$ fixed. On the other hand, the behavior of  the fiber defects  is dramatically different between the targets and the controls: see \autoref{tab:nonfuchsian-controls-F}, especially the values of $\delta_{\nu, h}$ as well as the control values.
For another check, we also computed the fiber defects \emph{without deforming the complex structures}: these tell us the errors present in our numerical computations of the Corlette--Simpson correspondence. These fiber defects are recorded in the \enquote{undeformed} rows of \autoref{tab:nonfuchsian-controls-F}, and are $2.68\times10^{-4}$ at $x_A$ and $2.79\times10^{-4}$
at $x_B$ (in the ideal world, these would be zero!). Thus at each nearby target, the fiber defect is of the same
size as at the source. This gives numerical evidence for the predicted
inclusion
\[
\mathrm{CS}_y^{-1}\bigl(\mathrm{CS}_x(a_x)\bigr)
  \in \mc H_{\Dol,y}
\]
away from the Hitchin section.

One limitation is that the representation $\rho$ which we keep fixed
is itself a numerical approximation to $\mathrm{CS}_x(a_x)$.
Recomputing $\rho$ on a finer source mesh reduces the largest target
fiber defect from $3.01\times10^{-4}$ to $1.43\times10^{-4}$ at $x_A$,
and from $2.96\times10^{-4}$ to $1.04\times10^{-4}$ at $x_B$.
The corresponding defects at the undeformed sources also decrease,
to $1.26\times10^{-4}$ and $9.13\times10^{-5}$, respectively.
This suggests that the initial approximation to $\rho$ accounts for
part of the fiber defect.

\subsection{Programs and data}\label{sec:flex-programs-data}
We have collected the programs and data for the three experiments in this
section in \href{https://github.com/joshuayhlam/flex-locus-experiments/releases/tag/v1.0.0}{\texttt{flex-locus-experiments}}.
From the top level of the repository, \texttt{python3 tables.py --check}
reconstructs the eight tables from the saved numerical records and compares
their entries with those printed here. 

For the reader who would like to repeat the experiments, the README file gives the
command for each experiment. The directory \texttt{hopf} contains the scripts for the experiments in \autoref{section: exp-1} as well as coordinates of the target points and their controls
(with results recorded in Tables~\ref{tab:nearby-flex-targets} and~\ref{tab:nearby-flex-refinement}).
The directory \texttt{wp} contains scripts for the experiments in \autoref{section: wp-numerics} 
(results recorded in Tables~\ref{tab:wp-second-fundamental}--\ref{tab:wp-geodesic-test}).
Finally, the directory \texttt{isomonodromy/original} contains scripts for the experiments whose results are recorded  in
Tables~\ref{tab:nonfuchsian-controls-F} and~\ref{tab:nonfuchsian-candidate-refinement},
and \texttt{isomonodromy/refined} contains those for
Table~\ref{tab:nonfuchsian-refined-F}. For the experiments in \autoref{section: non-fuchsian-exp}, we also made a choice of 
the initial Higgs bundles at $x_A$ and $x_B$, together with their
transverse controls, which are recorded in the accompanying
\href{https://github.com/joshuayhlam/flex-locus-experiments/blob/86a50426ea923c56e3bf672d9392c6f8b9543a97/isomonodromy/initial-data.pdf}{note}. The documents also include the four original numerical connections.

\bibliographystyle{alpha}
\bibliography{bibliography-esbt}

\end{document}